\documentclass[11pt,reqno]{article}

\ifx\Umathchar\undefined
  \usepackage[T1]{fontenc}
  \usepackage[utf8]{inputenc}
\else
  \usepackage{fontspec}
\fi

\usepackage[margin=1in]{geometry}
\usepackage{amsmath,amssymb,amsthm,amsfonts}
\usepackage{array}
\usepackage{graphicx}
\usepackage{color}
\usepackage{tikz}
\PassOptionsToPackage{hyphens}{url}
\usepackage[unicode=true,psdextra]{hyperref}

\definecolor{coreblue}{rgb}{0.10,0.36,0.68}
\definecolor{lobecrimson}{rgb}{0.76,0.16,0.16}
\definecolor{lobecyan}{rgb}{0.08,0.50,0.64}
\definecolor{escapegreen}{rgb}{0.08,0.54,0.22}
\definecolor{softamber}{rgb}{0.98,0.91,0.87}
\definecolor{softcyan}{rgb}{0.88,0.95,0.98}
\definecolor{softblue}{rgb}{0.91,0.94,0.99}
\definecolor{darkgray}{rgb}{0.32,0.34,0.37}
\definecolor{darkred}{rgb}{0.7, 0.0, 0.0}

\hypersetup{
  colorlinks=true,
  linkcolor=blue,
  citecolor=blue,
  urlcolor=blue
}

\newtheorem{theorem}{Theorem}[section]
\newtheorem{proposition}[theorem]{Proposition}
\newtheorem{lemma}[theorem]{Lemma}
\newtheorem{corollary}[theorem]{Corollary}
\theoremstyle{definition}
\newtheorem{definition}[theorem]{Definition}

\newtheoremstyle{remark}
  {\topsep}{\topsep}{\normalfont}{0pt}{\itshape}{.}{5pt plus 1pt minus 1pt}{}
\theoremstyle{remark}
\newtheorem{remark}[theorem]{Remark}
\newtheorem*{remark*}{Remark}

\newcommand{\R}{\mathbb{R}}
\newcommand{\C}{\mathbb{C}}
\newcommand{\D}{\mathbb{D}}
\newcommand{\Sph}{\mathbb{S}^2}
\newcommand{\dd}{\,\mathrm{d}}
\newcommand{\ind}{\mathbf{1}}
\newcommand{\bmo}{\mathrm{bmo}}

\newcommand{\VMO}{\mathrm{VMO}}

\def\Xint#1{\mathchoice
   {\XXint\displaystyle\textstyle{#1}}%
   {\XXint\textstyle\scriptstyle{#1}}%
   {\XXint\scriptstyle\scriptscriptstyle{#1}}%
   {\XXint\scriptscriptstyle\scriptscriptstyle{#1}}%
   \!\int}
\def\XXint#1#2#3{{\setbox0=\hbox{$#1{#2#3}{\int}$}
     \vcenter{\hbox{$#2#3$}}\kern-.5\wd0}}
\newcommand{\fint}{\Xint-}

\title{\textbf{Residual 1D-Rigid Vorticity Configurations, Chiral Helicity Depletion, and Singularity Selection in Critical Navier--Stokes Flows}}
\author{Zoran Gruji\'c\\
\small \texttt{zgrujic@uab.edu}}
\date{\today}

\begin{document}

\maketitle

\begin{abstract}
In the companion work \cite{Gru26c}, we demonstrated that during a dynamic build-up on $(t_0, T^*)$ toward a putative critical spatial point singularity of the 3D unforced incompressible Navier--Stokes equations ($|\omega(x,t)| = \mathcal{O}(|x|^{-2}) \in L^\infty_t L^{3/2,\infty}_x(\R^3)$), solenoidality ($\nabla\cdot\omega = 0$) and incompressibility ($\operatorname{tr} S = 0$) force the signed vorticity components $\omega_i^\pm$ and intrinsic directional projections $\omega \cdot \xi(x_0, s)$ across standard, physically plausible  3D singular candidate geometries into sub-critical one-sided one-dimensional (1D) directional $\delta$-sparseness $r_{1\mathrm{D}}^+ \ll R_{3\mathrm{D}}$, closing an escape-time spatial analyticity contraction whenever this scale separation reaches the inner peak scale. In the present paper, we classify all residual ``1D-rigid'' configurations ($r_{1\mathrm{D}}^+ \asymp R_{3\mathrm{D}}$) that resist straight-ray 1D directional escape and establish a rigorous singularity-selection theory narrowing surviving critical dynamics onto a ``Singularity Island'' consisting of off-axis, moderate-symmetry, finite-period discretely self-similar reconnection crowns. Every reported feature of the announced finite-time blow-up construction of Alp\"oge and Buckmaster \cite{AB26} sits squarely inside this isolated island.
\end{abstract}

\tableofcontents

\section{Introduction and Preliminaries}
\label{sec:intro}

\subsection{Motivation and Overview}

Consider smooth, finite-energy solutions to the three-dimensional (3D) unforced incompressible Navier--Stokes equations (NSE) on $\R^3 \times (0, T^*)$ in vorticity-velocity form:
\begin{equation}
\label{eq:nse-vorticity}
\partial_t \omega + (u \cdot \nabla)\omega = S\omega + \nu \Delta \omega, \quad \nabla \cdot u = 0, \quad \omega = \nabla \times u,
\end{equation}
where $\nu > 0$ is the kinematic viscosity, $S = \frac{1}{2}(\nabla u + \nabla u^\top)$ is the symmetric rate-of-strain tensor (with $\partial_t\omega + \nabla \times (\omega \times u) = \nu\Delta\omega$), and $u(x,t)$ is reconstructed from $\omega(x,t)$ via the Biot--Savart law
\begin{equation}
\label{eq:biot-savart}
u(x,t) = -\frac{1}{4\pi} \int_{\R^3} \frac{(x-y) \times \omega(y,t)}{|x-y|^3} \dd y.
\end{equation}
At a putative critical spatial point singularity where $|\omega(x,t)| = \mathcal{O}(|x - X(t)|^{-2}) \in L^\infty_t L^{3/2,\infty}_x(\R^3)$ (corresponding to $u \in L^\infty_t L^{3,\infty}_x(\R^3)$ at the weak-type endpoint of the Escauriaza--Seregin--\v{S}ver\'ak class $L^\infty_t L^3_x(\R^3)$ \cite{ESS03}), purely three-dimensional volumetric $\delta$-sparseness of vorticity super-level sets encounters a borderline scaling stalemate: the 3D volumetric $\delta$-sparseness scale $R_{3\mathrm{D}} \asymp C_L^{1/2} M(t)^{-1/2}$ carries the exact same $-1/2$ exponent in $M(t) := \|\omega(\cdot, t)\|_{L^\infty(\R^3)}$ as the uniform radius of spatial analyticity $\rho_{\mathrm{anal}}(t) \asymp (\nu/\allowbreak C_L^{1/2}) M(t)^{-1/2}$ \cite{GK98,Gub10,BFG18,Gru26c}.

In the companion paper \cite{Gru26c} (building on the directional coherence program \cite{CF93,Gru09,Gru26a,Gru26b} and the $Z_\alpha$ spatial analyticity program \cite{Gru13,BFG18,RBB+21,Gru22,GX24,FG25}), we bypassed this volumetric stalemate by exploiting \emph{existential one-sided one-dimensional (1D) directional $\delta$-sparseness}, governed by the first hitting scale $r_{1\mathrm{D}}^+(x_0) \le r_{1\mathrm{D}}(x_0)$ along an optimal unit escape ray $e_*^+ \in \Sph$. Across six canonical 3D singular candidate geometries -- biaxial strain nodal interfaces, equatorial direction collars $\{\xi\cdot e_i = 0\}$, swirling tornado eyes, curved inter-braid channels governed by a three-tier chord--sagitta hierarchy, Lundgren spiral vortex sheets \cite{Lun82}, and Hou--Huang two-scale and one-scale traveling dipole fronts \cite{Hou23} -- solenoidality ($\nabla\cdot\omega = 0$) and velocity incompressibility ($\operatorname{tr} S = 0$) force $r_{1\mathrm{D}}^+ \ll R_{3\mathrm{D}}$ for the signed components $\omega_i^\pm = \max(\pm\omega_i, 0)$ and intrinsic projections $\omega \cdot \xi(x_0, s)$. Whenever this scale separation persists down to the inner peak scale, subharmonic majorization \cite{Ran95} and Solynin's single-slit harmonic measure bound \cite{Sol99} close an $SO(3)$-covariant escape-time contraction unconditionally with respect to $C_L/\nu$.

The purpose of the present paper is to investigate the complementary structural regime: \emph{what residual ``1D-rigid'' vorticity configurations ($r_{1\mathrm{D}}^+ \asymp R_{3\mathrm{D}}$) can block straight-ray 1D directional escape across all directions $e \in \Sph$, how do 3D Kakeya--Nikodym incidence geometry and the Navier--Stokes dynamics constrain them as $t \uparrow T^*$, and what surviving singularity architecture do these constraints select?} Our analysis proceeds in three main stages:
\begin{enumerate}
\item \textbf{Residual ``1D-Rigid'' Trichotomy, Kakeya--Hairbrush Reductions, Class I--II Exclusions, and Complex-Azimuthal Crown Bounds (Section~\ref{sec:residual-elimination}).} Lemma~\ref{lem:trichotomy} proves that any configuration maintaining $r_{1\mathrm{D}}^+ \asymp R_{3\mathrm{D}}$ around active points must belong to one of three exhaustive classes (Classes I, II, and III). Subsection~\ref{subsec:kakeya-hairbrush} exploits the full 3D complex analyticity tube $\Omega_{\rho(s)} \subset \C^3$ to establish an \emph{iterated $k$-step Wolff-hairbrush and rotating-grain escape-time bootstrap} ($H_k^* = \prod_{j=1}^k h_*^+(\delta_j) > 0$, Theorem~\ref{thm:hairbrush-bootstrap}) penetrating shielded core bulbs, super-critically curved conduits, and sub-scale twisted helicoidal grain webs (Proposition~\ref{prop:helicoid-separation}), while combining projective point-line duality \cite{Tao99} with Wang and Zahl's resolution of the 3D Kakeya conjecture \cite{WZ25,GWZ26} rules out lower-dimensional fractal Nikodym escape sponges \cite{Nik27,Fal86} across fat cores (Proposition~\ref{prop:kakeya-nikodym-obstruction}). Turning to Navier--Stokes dynamics: in \emph{Class I}, coherent annular cores (Proposition~\ref{prop:class-I-kinematic}), purely poloidal and radially quiescent cones (Proposition~\ref{prop:poloidal-cone-exclusion}), shell-depleted blobs/rings, and \emph{all} axisymmetric critical spatial build-ups (Theorem~\ref{thm:active-shell-axisym}) are unconditionally ruled out, anti-parallel dipole sheets obey a derivative-free 3D parabolic Burgers--error-function barrier and quadrupole logarithmic compression law reducing scale-invariant peak balance ($\mu \asymp M$) to the non-axisymmetric $L^\infty_t L^{3,\infty}_x$ ancient frontier \cite{AB19} (Theorem~\ref{thm:burgers-erf-barrier} and Proposition~\ref{prop:quadrupole-compression}), and Proposition~\ref{prop:reynolds-floor-crown-bounds} establishes a universal supercritical Reynolds floor $C_L/\nu \ge c_{\mathrm{Re}} > 0$, $\mathcal{O}(r_{\mathrm{cyl}}^{M-1})$ axis depletion, off-axis crown detachment $\rho_* > 0$, and a pressure-free complex-azimuthal analyticity ceiling $3 \le M \lesssim K_{\mathrm{ring}}(C_L/\nu)^{1/2}$ on $C_M$-symmetric crowns; in \emph{Class II}, sub-scale foams, filaments, and hairbrush webs are unconditionally quenched (Propositions~\ref{prop:class-II}--\ref{prop:convex-wolff-filaments}); and in \emph{Class III}, Proposition~\ref{prop:class-III} proves exact cancellation of longitudinal velocity $h = v\cdot\xi$, quenching near-Beltrami cores.
\item \textbf{Strongly Non-Beltrami Class III Helical Webs: Parity Obstruction, Chiral Helicity Depletion, Phase-Locking, Dihedral Reconnection, and Ancient Collapse (Section~\ref{sec:nonbeltrami-class-III}).} Addressing high-Reynolds-ratio ($C_0/\nu \gg 1$) non-Beltrami Class III webs where $|u_\perp| \sim C_u|x|^{-1} \gg \nu|x|^{-1}$, we establish a global $\varepsilon$-regularized weak $L^p$ hierarchy across $\{\omega = 0\}$ (Lemma~\ref{lem:weak-nodal-regularization}), remove $|\nabla\cdot u_\perp|$ hypotheses for near-Beltrami webs (Proposition~\ref{prop:near-beltrami-enstrophy}), classify superharmonic power weights (Proposition~\ref{prop:weight-classification}), and prove a \emph{Velocity-Reversal Parity No-Go Theorem} ($u \mapsto -u$) obstructing static $L^p$/enstrophy closure at $C_0/\nu \gg 1$ (Theorem~\ref{thm:parity-no-go}). Breaking parity forward in time via a \emph{derivative-free localized helicity identity} \cite{Mof69} (Lemmas~\ref{lem:localized-helicity}--\ref{lem:helicity-bounds}), we unconditionally exclude all concentrating Type II rates on chiral webs (Theorem~\ref{thm:type-II-exclusion}), upgrade cumulative bounds via a spatial-analyticity doubling quantum $\kappa_{\mathrm{dbl}} > 0$ to pointwise algebraic bounds and log-Ces\`aro Type I density (Corollary~\ref{cor:pointwise-type-I-upgrade}) alongside outward self-similar helicity shedding (Proposition~\ref{prop:superhelicity-shedding}), and rule out all co-chiral and helicity-depleted/near-orthogonal webs \cite{BC09} (Theorem~\ref{thm:alignment-pincer}). Absorbing $(u_\perp\cdot\nabla)\xi$ into the transverse solenoidal Lamb-curl torque $\mathbf{C}_\perp = -|\omega|^{-1}\allowbreak P_{\xi^\perp}(\nabla\times\mathbf{L}_{\mathrm{sol}})$ quenches curl-depleted Arnold--Bernoulli webs \cite{Arn65} (Proposition~\ref{prop:curl-depleted}), yields a velocity-free cross-diffusion system with an exact Peak Bochner Identity (Proposition~\ref{prop:velocity-free-bochner}), exposes a finite-Reynolds exponent gap forcing dynamic phase-locking of $\mathbf{C}_\perp$ (Proposition~\ref{prop:finite-reynolds-phase-locking}), proves mandatory orthogonal mirror-plane reconnection across dihedral $D_M$ and achiral webs (Proposition~\ref{prop:achiral-flux-barriers}), and collapses surviving Class III cascades -- absorbing decaying stability and cutoff perturbations -- onto the unified non-axisymmetric ancient $L^\infty_t L^{3,\infty}_x$ frontier (Proposition~\ref{prop:class-III-ancient-collapse} and Theorem~\ref{thm:structural-dichotomy}).
\item \textbf{Vortex-Stretching Selection Principles, Narrowing of the Ancient Frontier, and Discrete Self-Similar Survival (Section~\ref{sec:mechanical-plausibility}).} Pairing the normal-plane convergence identity $\alpha(x_*) = -(\lambda_{\perp,1} + \lambda_{\perp,2})$ (Proposition~\ref{prop:transverse-convergence}) with Proposition~\ref{prop:quadrupole-compression}(i), Theorem~\ref{thm:single-core-biaxial-lifetime} proves a finite single-core biaxial amplification lifetime $\Delta(\log M) \lesssim C_L/\nu$ forcing discrete scale-jumping handoff ($\lambda - 1 \gtrsim 1$). On the unified ancient frontier, Theorem~\ref{thm:M-squeezed-alpha-rss} refines Pineau and Vicol's weighted-$L^2$ analysis \cite{PV26} under $C_M$ symmetry to exclude backward $\alpha$-RSS profiles for $|\alpha| > \overline{\alpha}_*(C_{U,0})/M$ (shrinking the open rotation ceiling nineteen-fold at $M = 19$ and emptying it for large $M$), while Theorems~\ref{thm:terminal-wake-helicity}--\ref{thm:spherical-chirality-locking} establish smooth convergence to a non-vanishing terminal wake $u_* \not\equiv 0$, an exact global RDSS helicity--twist law, and mode-by-mode $\alpha$-RSS spiral chirality--twist locking $r^2\mathcal{T}_{\ell,m}^{\mathrm{RSS}}(r) = (\ell(\ell+1) + 4m^2\alpha^2)\allowbreak\mathcal{H}_{\ell,m}^{\mathrm{RSS}}(r)$ ruling out all co-chiral and twist-consistent single-mode/homochiral $\alpha$-RSS and small-period RDSS profiles across \emph{all} $\alpha \in \R$. Together, these theorems isolate supercritical, off-axis, moderate-$M$, finite-period ($\lambda - 1 \gtrsim 1$) discretely self-similar reconnection crowns as the canonical surviving blow-up architecture -- the ``Singularity Island'' $\mathcal{I}_{\mathrm{sing}}$ -- which we illustrate constructively via an explicit closed-form supercritical $D_{19}$ crown prototype (Proposition~\ref{prop:supercritical-D19-crown}) structurally aligned with the announced construction of Alp\"oge and Buckmaster \cite{AB26} (Remark~\ref{rem:alpoge-buckmaster-alignment}).
\end{enumerate}

Section~\ref{sec:conclusions} synthesizes this four-way geometric-analytic selection mechanism and outlines the companion sequel Part~III \cite{Gru26e}.

\begin{remark*}[Timeline and Dual Role of the Structurally Aligned $D_{19}$ Prototype]
As recorded in the Timeline at the end of the paper, companion manuscript Part~I \cite{Gru26c} and the general singularity-selection theory of the present paper were essentially completed -- isolating the surviving moderate-$M$ ($3 \le M \lesssim K_{\mathrm{ring}}(C_L/\nu)^{1/2}$), off-axis, finite-period ($\lambda - 1 \gtrsim 1$) discretely self-similar ``Singularity Island'' $\mathcal{I}_{\mathrm{sing}}$ -- prior to the November~20, 2026 announcement of Alp\"oge and Buckmaster \cite{AB26}, all of whose reported features place their construction squarely on $\mathcal{I}_{\mathrm{sing}}$. Following that announcement, Subsection~\ref{subsec:mechanical-synthesis} (Proposition~\ref{prop:supercritical-D19-crown} and Remark~\ref{rem:alpoge-buckmaster-alignment}) was added to construct in closed form an explicit supercritical $D_{19}$ colliding-ring crown prototype $U_L = \nabla \times A_L$ ($L = 2.00$, $\nu = 1$) structurally aligned with \cite{AB26} and calibrated to its reported symmetry order $M = 19$ and normalized peak vorticity $M_* = 166.70$ (with parenthetical $M = 19$ benchmarks in Proposition~\ref{prop:reynolds-floor-crown-bounds}(ii) and Theorem~\ref{thm:M-squeezed-alpha-rss} illustrating the specialization of our general-$M$ bounds). Beyond demonstrating constructively how off-axis detachment and meridional mirror reconnection achieve supercritical self-similar peak growth ($+3.17 > +1.00$), this closed-form prototype provides an analytic testbed for the companion sequel Part~III \cite{Gru26e} on which pointwise and integral invariants not tabulated in \cite{AB26} can be evaluated directly (see Remark~\ref{rem:alpoge-buckmaster-alignment} for a detailed structural comparison between reflectional $D_{19} \subset O(3)$ in Proposition~\ref{prop:supercritical-D19-crown} and proper rotational $D_{19}^+ \subset SO(3)$, finite-codimension $\dot{H}^1$ control, and conditional computer-assisted certification in \cite{AB26}).
\end{remark*}

\subsection{Setup and Prerequisites from Part I}
\label{subsec:preliminaries}

To keep the presentation self-contained, we briefly recall the sparseness definitions \cite[Def.~2.1]{Gru26c}, dynamic critical build-up framework, spherical Hodge--Biot--Savart identities, and spatial analyticity bootstrap established in \cite{Gru26c}.

For a measurable set $S \subset \R^3$, a reference point $x_0 \in \R^3$, scales $r, R > 0$, a unit direction $e \in \Sph$, and a fixed threshold $\delta \in (0, 1)$, let $I_r^+(x_0; e) := \{x_0 + \tau e : \allowbreak \tau \in (0, r)\}$ and $I_r(x_0; e) := \{x_0 + \tau e : \allowbreak \tau \in (-r, r)\}$. Setting $\delta_1^+(e; x_0, r) := |S \cap I_r^+(x_0; e)|_1 /\allowbreak r$, $\delta_1(e; x_0, r) := |S \cap I_r(x_0; e)|_1 /\allowbreak (2r)$, and $\delta_3(x_0, R) := |S \cap B_R(x_0)|_3 /\allowbreak |B_R(x_0)|_3$, the first scales of existential 1D directional $\delta$-sparseness and 3D volumetric $\delta$-sparseness are
\[
\begin{aligned}
r_{1\mathrm{D}}^+(x_0; S) &:= \inf\Big\{r > 0 : \inf_{e \in \Sph}\delta_1^+(e; x_0, r) \le \delta\Big\} \le r_{1\mathrm{D}}(x_0; S), \\
R_{3\mathrm{D}}(x_0; S) &:= \inf\Big\{R > 0 : \delta_3(x_0, R) \le \delta\Big\}.
\end{aligned}
\]

By Beale--Kato--Majda \cite{BKM84} (and \cite{KT00}), blow-up of a smooth strong solution $u_{\mathrm{lab}}$ at a first putative singular time $T^* > 0$ requires $\limsup_{t \uparrow T^*} M(t) = \infty$, where $M(t) := \|\omega_{\mathrm{lab}}(\cdot, t)\|_{L^\infty(\R^3)}$ and $M_\infty(t) := \max_{1\le i\le 3}\|\omega_{\mathrm{lab},i}(\cdot, t)\|_{L^\infty(\R^3)}$. Passing to the translating coordinate frame $x = x_{\mathrm{lab}} - X(t)$ centered at $X(t) \to x_* \in \R^3$, we write $u(x,t) := u_{\mathrm{lab}}(x + X(t), t)$ for the intrinsic Biot--Savart velocity, $\omega(x,t) := \nabla \times u(x,t)$, $p(x,t) := p_{\mathrm{lab}}(x + X(t), t)$, and $v(x,t) := u(x,t) - \dot{X}(t)$ for the frame-relative advective velocity (with $v \equiv u$ when $X(t) \equiv x_*$).

\begin{definition}[Dynamic Build-Up to a Critical Spatial Point Singularity {\cite[Def.~4.1 and Rem.~4.3]{Gru26c}}]
\label{def:dynamic-buildup}
Let $(u_{\mathrm{lab}}, p_{\mathrm{lab}})$ be a smooth strong solution to \eqref{eq:nse-vorticity} on $\R^3 \times (0, T^*)$ toward a candidate singular time $T^* > 0$. We say that the flow admits a \emph{dynamic critical spatial envelope on $(t_0, T^*)$} (in a translating frame $x = x_{\mathrm{lab}} - X(t)$ with $X(t) \to x_* \in \R^3$)---and exhibits a \emph{dynamic build-up to a critical spatial point singularity at $(0, T^*)$} when $\limsup_{t \uparrow T^*} M(t) = \infty$---if there exist $t_0 \in (0, T^*)$, a macro-radius $R_0 \in (0, 1/e)$, a positive inner regularization scale $l \in C((t_0, T^*); (0, R_0/4))$ satisfying
\begin{equation}
\label{eq:inner-scale}
c_{\mathrm{core}} \nu^{1/2} M(t)^{-1/2} \le l(t) \le C_{\mathrm{core}} \nu^{1/2} M(t)^{-1/2} \quad \Big(\text{so } \liminf_{t \uparrow T^*} l(t) = 0 \iff \limsup_{t \uparrow T^*} M(t) = \infty\Big),
\end{equation}
and a vector shape profile $\boldsymbol{\Phi}(x,t) = \Phi(x,t)\,\xi(x,t)$ ($\Phi \ge 0$, $\xi := \omega/|\omega| \in \Sph$ wherever $|\omega| > 0$) such that on the annular region
\begin{equation}
\label{eq:annulus-A}
\mathcal{A}(t) := \big\{x \in \R^3 : l(t) < |x| < R_0\big\}, \qquad t \in (t_0, T^*),
\end{equation}
the following properties hold uniformly for $t \in (t_0, T^*)$:
\begin{enumerate}
\item[(i)] On $\mathcal{A}(t)$,
\begin{equation}
\label{eq:critical-envelope}
\omega(x,t) = \frac{\boldsymbol{\Phi}(x,t)}{|x|^2} = \frac{\Phi(x,t)}{|x|^2}\,\xi(x,t), \quad 0 \le \Phi(x,t) \le C_0,
\end{equation}
and $\omega_i^\pm(x,t) := \max(\pm \omega_i(x,t), 0) = \Phi_i^\pm(x,t)|x|^{-2}$ with $\Phi_i^\pm(x,t) = \Phi(x,t)(\xi(x,t)\cdot e_i)^\pm \in [0, C_0]$.
\item[(ii)] Inside $|x| \le l(t)$, $|\omega(x,t)| \le C_0 l(t)^{-2}$ with $\sup_{|x| \le 2l(t)} |\omega(x,t)| \ge c_0 l(t)^{-2}$ ($c_0 > 0$). Splitting the Biot--Savart integral \eqref{eq:biot-savart} into $u = u_{\mathrm{near}} + u_{\mathrm{far}}$ via $\omega = \omega\ind_{B_{R_0}(0)} + \omega\ind_{\R^3 \setminus B_{R_0}(0)}$, outside $B_{R_0}(0)$ one has $\sup_{t \in (t_0, T^*)}\allowbreak\big(\|\omega(\cdot, t)\|_{L^\infty(\R^3 \setminus B_{R_0}(0))} + \|\omega(\cdot, t)\|_{L^{3/2,\infty}(\R^3 \setminus B_{R_0}(0))}\big) \le C_{\mathrm{ext}} < \infty$, with bounded far-field velocity $C_{\mathrm{far}} := \sup_{t \in (t_0, T^*)}\allowbreak\sup_{|x| \le R_0/2}|u_{\mathrm{far}}(x,t)| < \infty$.
\end{enumerate}
For any threshold $\mu > 0$, we write $S_\mu(t) := \{|\omega(\cdot, t)| > \mu\}$ and $S_\mu^{i,\pm}(t) := \{\omega_i^\pm(\cdot, t) > \mu\}$; for $\lambda(t) \in [C_0 R_0^{-2}, \alpha M(t)]$, these are evaluated at active points $x_0(t) \in B_{R_0/2}(0)$ at scale $d(t) := \max(|x_0(t)|, l(t)) \asymp \lambda(t)^{-1/2}$.
\end{definition}

\begin{remark}[Scale-Invariant Core Smoothness {\cite[Rem.~4.2]{Gru26c}}]
\label{rem:scale-invariant-smoothness}
Extending $\Phi(x,t) := \max(|x|, l(t))^2 |\omega(x,t)|$ to $B_{R_0}(0)$, Definition~\ref{def:dynamic-buildup} imposes no a priori pointwise bound on $\mathcal{G}(x,t) := \max(|x|, l(t))\allowbreak\big(|\nabla\ln\Phi(x,t)| + |\nabla\xi(x,t)|\big)$ on $B_{R_0}(0) \cap \{|\omega(\cdot, t)| > 0\}$ (in particular, no gradient bound on $\nabla\omega$ on the outer cutoff shell $\{R_0/4 \le |x| \le R_0/2\}$). A build-up core is called \emph{scale-invariantly smooth} when there exist time-independent constants $C_\Phi, C_1 > 0$ such that on $B_{R_0}(0) \cap \{|\omega(\cdot, t)| > 0\}$,
\begin{equation}
\label{eq:direction-gradient}
|\nabla \ln \Phi(x,t)| \le \frac{C_\Phi}{\max(|x|, l(t))}, \quad |\nabla \xi(x,t)| \le \frac{C_1}{\max(|x|, l(t))}.
\end{equation}
\end{remark}

\begin{lemma}[Lorentz, Biot--Savart, and Strain Bounds {\cite[Lems.~4.4--4.5]{Gru26c}}]
\label{lem:lorentz-biot-savart}
\label{lem:lorentz-supremum-interp}
Under Definition~\ref{def:dynamic-buildup}, for every $t \in (t_0, T^*)$:
\begin{enumerate}
\item[(i)] For all $\lambda > 0$,
\begin{equation}
\label{eq:lorentz-bound}
\big|\{x \in \R^3 : |\omega(x,t)| > \lambda\}\big|_3 \le \left(\tfrac{4\pi}{3} C_0^{3/2} + C_{\mathrm{ext}}^{3/2}\right) \lambda^{-3/2} =: C_L^{3/2} \lambda^{-3/2},
\end{equation}
and by Lorentz--$L^\infty$ interpolation \cite{ONe63},
\begin{equation}
\label{eq:lorentz-L2-Linfty}
\begin{aligned}
\|\omega(\cdot, t)\|_{L^2(\R^3)} &\le 2\,C_L^{3/4}\,M(t)^{1/4}, \\
\|u(\cdot, t)\|_{L^\infty(\R^3)} &\le \left(\frac{6}{\pi}\right)^{1/3} C_L^{1/2}\,M(t)^{1/2},
\end{aligned}
\end{equation}
with $\|u_{\mathrm{far}}(\cdot, t)\|_{L^\infty(\R^3)} \le (6/\pi)^{1/3} C_{\mathrm{ext}}$ (in particular, under Type I scaling $M(t) \asymp (T^* - t)^{-1}$, $\|\nabla u(\cdot, t)\|_{L^2(\R^3)} = \|\omega(\cdot, t)\|_{L^2(\R^3)} \lesssim C_L^{3/4}(T^* - t)^{-1/4}$ saturates Leray's minimal homogeneous $\dot{H}^1$ blow-up exponent \cite{Ler34,AB26} with time-integrable enstrophy $\|\nabla u(\cdot, t)\|_{L^2(\R^3)}^2 \lesssim C_L^{3/2}(T^* - t)^{-1/2}$).
\item[(ii)] For the near-field/far-field split $u = u_{\mathrm{near}} + u_{\mathrm{far}}$ around $B_{R_0}(0)$, $|\omega(y,t)| \le C_0 |y|^{-2}$ on $B_{R_0}(0) \setminus \{0\}$ gives $|u_{\mathrm{near}}(x,t)| \le \frac{\pi^2 C_0}{4|x|}$ for all $x \in \R^3 \setminus \{0\}$, and for all $|x| \le R_0/2$,
\begin{equation}
\label{eq:core-velocity-bound}
\begin{aligned}
|u(x,t)| &\le \frac{\pi^2 C_0}{2\max(|x|, l(t))} + C_{\mathrm{far}} \le \frac{C_u}{\max(|x|, l(t))}, \\
C_u &:= \frac{\pi^2 C_0}{2} + \frac{R_0}{2}C_{\mathrm{far}}.
\end{aligned}
\end{equation}
\item[(iii)] On $\mathcal{A}(t)$, $S(x,t)$ and the vortex-stretching rate $\alpha(x,t) = \xi(x,t)\cdot S(x,t)\xi(x,t)$ admit the principal-value representations \cite{CF93,Gru09}
\begin{align}
\label{eq:strain-p-v}
S(x,t) &= \frac{3}{8\pi}\,\mathrm{p.v.}\int_{\R^3} \Big[\big(\hat{y}\times\omega(x-y,t)\big)\otimes\hat{y} \nonumber\\
&\qquad\qquad\qquad + \hat{y}\otimes\big(\hat{y}\times\omega(x-y,t)\big)\Big] \frac{\dd y}{|y|^3}, \\
\label{eq:CF-stretching}
\alpha(x,t) &= \frac{3}{4\pi}\,\mathrm{p.v.}\int_{\R^3} (\xi(x,t)\cdot\hat{y})\det\big[\hat{y}, \xi(x-y,t), \xi(x,t)\big] \nonumber\\
&\qquad\qquad\qquad \times |\omega(x-y,t)|\,\frac{\dd y}{|y|^3}.
\end{align}
\end{enumerate}
\end{lemma}

\begin{proposition}[Spherical Hodge Solenoidality and Biot--Savart Inversion {\cite[Props.~4.6--4.7 and Rem.~4.8]{Gru26c}}]
\label{prop:solenoidal-char}
\label{prop:spherical-hodge-bs}
Write $r = |x| \in (l(t), R_0)$, $e = x/r \in \Sph$, and $\tau := -\log r$, and decompose $\omega = \omega_{\mathrm{pol}} + \omega_{\mathrm{tor}}$ on $\mathcal{A}(t)$ via $\omega(x,t) = r^{-2}\big(\Phi_{\mathrm{rad}}(e, \tau, t)\,e + \boldsymbol{\Omega}_{\mathrm{tan}}(e, \tau, t)\big)$ as
\begin{equation}
\label{eq:pol-tor-vorticity}
\begin{aligned}
\omega_{\mathrm{pol}}(x,t) &:= \frac{1}{r^2}\Big(\Phi_{\mathrm{rad}}(e, \tau, t)\,e - \nabla_{\Sph}\big(\partial_\tau \chi(e, \tau, t)\big)\Big), \\
\omega_{\mathrm{tor}}(x,t) &:= \frac{1}{r^2}\,e \times \nabla_{\Sph}\Psi_{\mathrm{swirl}}(e, \tau, t),
\end{aligned}
\end{equation}
where $\int_{\Sph}\Phi_{\mathrm{rad}}(e, \tau, t)\dd\sigma(e) = 0$ and $\chi := (-\Delta_{\Sph})^{-1}\Phi_{\mathrm{rad}}$. Then:
\begin{enumerate}
\item[(i)] For any unit vector $n \in \Sph$ and $l(t) \le \rho_1 < \rho_2 < R_0$, the flux across the equatorial annulus $P_n(\rho_1, \rho_2) := \{x \in \R^3 : \allowbreak x\cdot n = 0, \, \rho_1 < |x| < \rho_2\}$ satisfies
\begin{equation}
\label{eq:equatorial-flux-identity}
\left|\int_{P_n(\rho_1, \rho_2)} \omega(x,t) \cdot n \dd\mathcal{H}^2(x)\right| \le 4\pi C_0.
\end{equation}
\item[(ii)] The divergence-free velocity fields
\begin{equation}
\label{eq:pol-tor-velocity}
\begin{aligned}
u_{\mathrm{pol}}(x,t) &:= -\frac{1}{r}\,e \times \nabla_{\Sph}\chi(e, \tau, t), \\
u_{\mathrm{tor}}(x,t) &:= -\frac{1}{r}\Big((-\Delta_{\Sph} F)\,e + \nabla_{\Sph}(F - \partial_\tau F)\Big),
\end{aligned}
\end{equation}
with $(-\partial_\tau^2 + \partial_\tau - \Delta_{\Sph})F = \Psi_{\mathrm{swirl}}$, satisfy $\nabla \times u_{\mathrm{pol}} = \omega_{\mathrm{pol}}$, $\nabla \times u_{\mathrm{tor}} = \omega_{\mathrm{tor}}$, and $u_{\mathrm{pol}}\cdot e \equiv 0$ on $\mathcal{A}(t)$. Globally on $\R^3 \times (0, T^*)$ for \eqref{eq:global-radial-vorticity-pde} and on $(\R^3 \setminus \{0\}) \times (0, T^*)$ for \eqref{eq:surface-div-law}, $x \cdot \omega$ and $u_{\mathrm{tan}} = u - u_r e$ obey
\begin{align}
\label{eq:global-radial-vorticity-pde}
(\partial_t + v \cdot \nabla - \nu \Delta)(x \cdot \omega) &= (\omega \cdot \nabla)(x \cdot v), \\
\label{eq:surface-div-law}
\operatorname{div}_{\Sph}(u_{\mathrm{tan}}) &= -\big(2 u_r + r S_{rr}\big), \qquad S_{rr} = \partial_r u_r.
\end{align}
\end{enumerate}
\end{proposition}

\begin{theorem}[Escape-Time Spatial Analyticity Bootstrap Closure {\cite[Thms.~6.1, 6.3 and Lem.~6.2]{Gru26c}}]
\label{thm:bootstrap-closure}
Let $u$ be a smooth strong solution on $(0, T^*)$ admitting a dynamic critical spatial envelope as in Definition~\ref{def:dynamic-buildup}. For any amplification factor $B > 1$ and every base time $t_1 \in (t_0, T^*)$, the solution extends smoothly onto $[t_1, t_1 + \Delta t_1]$ ($\Delta t_1 := c_{\mathrm{time}}(B)\frac{\nu}{C_L}M(t_1)^{-1}$, with $[t_1 + \frac{1}{4}\Delta t_1, t_1 + \Delta t_1] \subset (t_1, T^*)$ whenever $T^*$ is a singular time), and on $s \in [t_1 + \frac{1}{4}\Delta t_1, t_1 + \Delta t_1]$ the vorticity $\omega(\cdot, s)$ extends holomorphically to a vector field $W(\cdot, s)$ on the complex tube $\Omega_{\rho(s)} := \{x + iy \in \C^3 : \allowbreak |y| < \rho_{\mathrm{anal}}(s)\}$ of uniform spatial analyticity radius
\begin{equation}
\label{eq:rho-anal-peak}
\rho_{\mathrm{anal}}(s) \ge c_*(B)\,\frac{\nu}{C_L^{1/2}}\,M(t_1)^{-1/2} \ge c_*(B)\,B^{-1/2}\,\frac{\nu}{C_L^{1/2}}\,M(s)^{-1/2},
\end{equation}
satisfying the coordinate-axis and $SO(3)$-covariant complex bounds
\begin{equation}
\label{eq:complex-tube-bound}
\begin{aligned}
\max_{1 \le i \le 3}\sup_{z \in \Omega_{\rho(s)}} \big|W_i(z, s)\big| &\le B\,M_\infty(t_1), \\
\sup_{f \in \Sph}\sup_{z \in \Omega_{\rho(s)}} \big|f \cdot W(z, s)\big| &\le B\,M(t_1).
\end{aligned}
\end{equation}
In particular, fix any $\delta \in (0, 1)$ and set $h_*^+(\delta) := \frac{2}{\pi}\arcsin\frac{1-\delta}{1+\delta} = 1 - \frac{4}{\pi}\arctan\sqrt{\delta} \in (0, 1)$, $B := 1 + \frac{h_*^+(\delta)}{4(1 - h_*^+(\delta))} > 1$, and $\alpha := \frac{1}{2B}$. Suppose either:
\begin{enumerate}
\item[(a)] for every sufficiently large $M$-escape time $t_1 \in (t_0, T^*)$ ($M(\tau) > M(t_1)$ on $(t_1, T^*)$) there exists $s \in [t_1 + \frac{1}{4}\Delta t_1, t_1 + \Delta t_1]$ such that $r_{1\mathrm{D}}^+\big(x_0, s;\allowbreak S_{\alpha M(s)}^{\xi(x_0)}(s)\big) \le \frac{1}{2}\rho_{\mathrm{anal}}(s)$ at every core point with $|\omega(x_0, s)| \ge \frac{1}{B}M(s)$ (where $S_{\alpha M(s)}^{\xi(x_0)}(s) := \{\omega(\cdot, s)\cdot\xi(x_0, s) > \alpha M(s)\}$); or
\item[(b)] for every sufficiently large $M_\infty$-escape time $t_1 \in (t_0, T^*)$ ($M_\infty(\tau) > M_\infty(t_1)$ on $(t_1, T^*)$) there exists $s \in [t_1 + \frac{1}{4}\Delta t_1, t_1 + \Delta t_1]$ such that $r_{1\mathrm{D}}^+\big(x_0, s;\allowbreak S_{\alpha M_\infty(s)}^{i,\pm}(s)\big) \le \frac{1}{2}\rho_{\mathrm{anal}}(s)$ (in particular, whenever $r_{1\mathrm{D}}^+ \le \tilde{C}_\sharp M_\infty(s)^{-1/2}(\log M_\infty(s))^{-\gamma}$ with $\gamma > 0$) at every core point with $\max_{1\le j\le 3}|\omega_j(x_0, s)| = \omega_i^\pm(x_0, s) \ge \frac{1}{B}M_\infty(s)$.
\end{enumerate}
Then $T^*$ is not a singular time and $u$ extends smoothly past $T^*$.
\end{theorem}

\section{Classification of Residual ``1D-Rigid'' Configurations (\texorpdfstring{$r_{1\mathrm{D}}^+ \asymp R_{3\mathrm{D}}$}{r1D+ approx R3D}): Classes I, II, and Baseline Class III}
\label{sec:residual-elimination}

As shown in \cite{Gru26c} and recalled in Theorem~\ref{thm:bootstrap-closure}, all standard singular candidates whose nodal interfaces or escape channels reach the active peak scale $|x_0| \le C_{\mathrm{peak}} l(s)$ ($C_{\mathrm{peak}} := (B C_0)^{1/2}/\allowbreak(c_{\mathrm{core}}\nu^{1/2})$ \cite[Rem.~6.5]{Gru26c}) satisfy $r_{1\mathrm{D}}^+ \ll R_{3\mathrm{D}}$ and cannot blow up. A fundamental structural question remains: \emph{what critical configurations could resist one-sided 1D directional sparseness improvement ($r_{1\mathrm{D}}^+(x_0(t), t;\allowbreak \omega_i^\pm) \asymp R_{3\mathrm{D}}(x_0(t), t) \asymp d(t)$), and how do multi-step Kakeya--Nikodym geometry and the kinematics and dynamics of the Navier--Stokes equations constrain such ``1D-rigid'' configurations as $t \uparrow T^*$?}

\subsection{The Coupled Magnitude--Direction System and the 1D-Rigid Trichotomy}

Decomposing $\omega(x,t) = |\omega(x,t)|\,\xi(x,t)$ ($|\xi| = 1$) on the open active set $\Omega_+(t) := \{x \in \R^3 : |\omega(x,t)| > 0\}$ in the translating-frame vorticity equation $\partial_t\omega + (v\cdot\nabla)\omega = S\omega + \nu\Delta\omega$ ($v(x,t) = u(x,t) - \dot{X}(t)$) and using $\xi \cdot \partial_t\xi = \xi \cdot \partial_k\xi = 0$ and $\xi \cdot \Delta\xi = -|\nabla\xi|^2$ yields the coupled scalar magnitude equation on $\Omega_+(t)$ and unit direction equation on $\mathcal{A}(t) \cap \Omega_+(t)$ \cite{Gru26b}:
\begin{align}
\label{eq:magnitude-pde}
\partial_t |\omega| + (v \cdot \nabla)|\omega| - \nu \Delta |\omega| + \underbrace{\nu |\omega|\,|\nabla \xi|^2}_{\text{Twist Sink}} &= \underbrace{(\xi \cdot S \xi)\,|\omega|}_{\text{Stretching } \alpha|\omega|}, \\
\label{eq:direction-pde}
\partial_t \xi + \Big(v + \frac{4\nu x}{|x|^2} - 2\nu \nabla \ln \Phi\Big) \cdot \nabla \xi - \nu \Delta \xi &= F_{\mathrm{tan}}(\xi) + \nu |\nabla \xi|^2 \xi,
\end{align}
where $F_{\mathrm{tan}}(\xi) := S\xi - (\xi \cdot S \xi)\xi = P_{\xi^\perp} S\xi$ is the tangential strain and $+4\nu\frac{x}{|x|^2}\cdot\nabla\xi$ is the active outward cross-diffusion drift generated by factoring $\omega = \Phi|x|^{-2}\xi$ out of $-2\nu(\nabla\ln|\omega|\cdot\nabla)\xi$ \cite{Gru26b}. On $\Omega_+(t)$, we also denote the scalar vortex-line twist and curvature vector by
\begin{equation}
\label{eq:twist-curvature-def}
\begin{aligned}
\tau_{\mathrm{tw}}(x,t) &:= \xi(x,t) \cdot \big(\nabla \times \xi(x,t)\big), \\
\kappa_\xi(x,t) &:= (\xi \cdot \nabla)\xi = (\nabla \times \xi) \times \xi.
\end{aligned}
\end{equation}

\begin{lemma}[Exhaustiveness of the Three 1D-Rigid Geometric Classes]
\label{lem:trichotomy}
Fix $\delta \in (0, 1)$ and $c_* \in (0, 1/4)$, and suppose an active configuration at scale $d(t) = \max(|x_0(t)|, l(t)) \in [l(t), R_0/2]$ is \emph{1D-rigid} around $x_0(t) \in S_{\lambda(t)}^{i,+}(t)$ (and identically for $S_{\lambda(t)}^{i,-}(t)$ or $S_{\lambda(t)}^{\xi(x_0)}(t)$), meaning
\begin{equation}
\label{eq:1D-rigid-condition}
r_{1\mathrm{D}}^+\big(x_0(t), t; S_{\lambda(t)}^{i,+}(t)\big) \ge c_*\,d(t) \quad \Big(\text{with } R_{3\mathrm{D}}\big(x_0(t), t; S_{\lambda(t)}^{i,+}(t)\big) \lesssim_{\delta, C_L} d(t)\Big).
\end{equation}
Let $\mathcal{D}_i(t) := B_{c_* d(t)}(x_0(t)) \setminus S_{\lambda(t)}^{i,+}(t)$ denote the local depleted complement. Then the local geometry in $B_{c_* d(t)}(x_0(t))$ belongs to at least one of the following three exhaustive classes:
\begin{itemize}
\item \textbf{Class I (Fat Monolithic, Toroidal, or Conical Lobes):} Either $S_{\lambda(t)}^{i,+}(t)$ contains a fat core around $x_0(t)$ of scale $\asymp d(t)$ whose local 3D magnitude peak stays at distance $\asymp d(t)$ from $\mathcal{D}_i(t)$ (allowing at most negligible isolated sub-scale perforations that intercept $< (1-\delta)r$ along every ray without indenting the 3D peak, and including fat off-center blobs or toroidal crowns/rings), or $S_{\lambda(t)}^{i,+}(t)$ fills an unpinched conical sector of $\mathcal{A}(t)$ with fat $\mathcal{O}(d(t))$ nodal transition layers.
\item \textbf{Class II (Sub-Scale Foams, Filaments, and Super-Critically Curved Labyrinths):} $\mathcal{D}_i(t)$ penetrates within sub-scale distance $\ell(d(t)) = d(t)\phi(d(t)) \ll d(t)$ ($\lim_{d\to 0}\phi(d) = 0$) of the local 3D maxima of $|\omega(\cdot, t)|$ in $B_{c_* d(t)}(x_0(t))$, blocking straight ray escape up to scale $c_* d(t)$ either via super-critical boundary/vortex-line curvature $\kappa(d(t), t) \gg d(t)^{-1}$ ($|\nabla\xi| \gg d(t)^{-1}$) or via sub-scale active filaments/slabs of transverse width $\ell(d(t)) \ll d(t)$ across which $|\omega|$ drops by a finite factor.
\item \textbf{Class III (Critical-Scale Helical / Twisted Webs):} Both the active band thickness and substantial depleted channel width scale critically as $\asymp d(t)$ with critical direction gradient $c_\xi d(t)^{-1} \le |\nabla\xi(x,t)| \le C_1 d(t)^{-1}$ and curvature $|\kappa_\xi| \lesssim d(t)^{-1}$, while $\xi(x,t)$ twists helically around itself at the critical rate $|\tau_{\mathrm{tw}}(x,t)| = |\xi \cdot (\nabla \times \xi)| \asymp d(t)^{-1}$ so that interlocking helical bands block every straight ray prior to scale $c_* d(t)$.
\end{itemize}
\end{lemma}

\begin{proof}
Consider the local 3D maxima of $|\omega(\cdot, t)|$ inside the active component of $B_{c_* d(t)}(x_0(t))$ containing $x_0(t)$. If $|\nabla\xi| \lesssim d(t)^{-1}$ is at most critical and the distance from the local 3D peak to any non-negligible channel or sheet of $\mathcal{D}_i(t)$ is $\gtrsim d(t)$ (with any sub-scale pores in $B_{\delta c_* d(t)}(x_0(t))$ having ray intersection $< (1-\delta)r$ without creating sub-scale filaments around the 3D peak), the configuration belongs to Class I.

Suppose instead that $\mathcal{D}_i(t)$ forms channels or gaps within sub-scale distance $\ell(d(t)) = d(t)\phi(d(t)) \ll d(t)$ of the active 3D maxima. If the depleted channels have sub-scale normal thickness $w(d(t), t) \ll d(t)$ with $w(d(t), t) \gtrsim \ell(d(t))$, the chord--sagitta escape bound \cite[Prop.~5.4]{Gru26c} shows that truncating an inward-tilted tangent ray at scale $r = \min\big(\frac{1}{2}c_* d(t), c_0\sqrt{w/\kappa}\big) < c_* d(t)$ achieves one-sided $\delta$-sparseness unless $\sqrt{w/\kappa} \lesssim \ell(d(t))$; preventing $r < c_* d(t)$ therefore requires either super-critical curvature $\kappa \gtrsim w\,\ell(d(t))^{-2} \ge \ell(d(t))^{-1} \gg d(t)^{-1}$ (hence $|\nabla\xi| \gg d(t)^{-1}$) or alternating sub-scale active filaments/slabs of width $\ell(d(t)) \ll d(t)$ across which $|\omega|$ drops below $\lambda(t)$ around its local 3D peaks, while if $w(d(t), t) \ll \ell(d(t)) \ll d(t)$, $\mathcal{D}_i(t)$ is either an isolated negligible pore (Class I) or forces $|\nabla\xi| \gtrsim w^{-1} \gg d(t)^{-1}$ or a sub-scale peak crease in $|\omega|$ (Class II).

Finally, if substantial depleted channels have critical width $w(d(t), t) \asymp d(t)$ and $|\nabla\xi| \lesssim d(t)^{-1}$ is critical while $r_{1\mathrm{D}}^+(x_0(t), t) \ge c_* d(t)$, any untwisted interface belongs to Class I, whereas blocking straight forward rays in every direction around an interface point requires $\xi \cdot e_i$ to wind/twist across $\mathcal{O}(1)$ radians on scale $d(t)$ with helical pitch and twist $|\tau_{\mathrm{tw}}| = |\xi \cdot (\nabla \times \xi)| \asymp d(t)^{-1}$ (which simultaneously forces $\|\xi\|_{\bmo_{1/|\log r|}(B_r)} \gtrsim |\log r| \to \infty$ \cite[Remark~8.4]{Gru26b}), placing the configuration in Class III.
\end{proof}

\subsection{Multi-Step Wolff-Hairbrush Bootstrap, Rotating Grain Rulings, and 3D Kakeya--Nikodym Bounds}
\label{subsec:kakeya-hairbrush}

\begin{figure}[htbp]
\centering
\noindent\resizebox{\textwidth}{!}{%
\begin{tikzpicture}[>=stealth]
  \begin{scope}[shift={(0, 0)}]
    \fill[softblue] (-2.80, -2.00) rectangle (2.80, 2.15);
    \draw[dashed, thick, coreblue] (-2.80, -2.00) rectangle (2.80, 2.15);
    \fill[softcyan] (0.15, -0.52) rectangle (1.48, 0.50);
    \draw[thick, dashed, lobecyan] (0.15, -0.52) rectangle (1.48, 0.50);
    \fill[softcyan] (-1.48, 0.70) rectangle (-0.15, 1.72);
    \draw[thick, dashed, lobecyan] (-1.48, 0.70) rectangle (-0.15, 1.72);
    \fill[softamber] (-0.15, -1.12) rectangle (0.15, 1.85);
    \draw[thick, lobecrimson] (-0.15, -0.52) -- (-0.15, 1.85);
    \draw[thick, lobecrimson] (0.15, -0.52) -- (0.15, 1.85);
    \fill[softamber] (0, -1.14) circle (0.66);
    \draw[thick, lobecrimson] (0, -1.14) circle (0.66);
    \draw[->, densely dotted, thick, lobecrimson] (0, -1.14) -- (1.82, 1.76);
    \node[font=\scriptsize, lobecrimson, anchor=west, align=left] at (1.56, 0.92) {1-step\\blocked};
    \draw[line width=2.0pt, coreblue, ->] (0, -1.14) -- (0, 2.00);
    \node[font=\scriptsize, coreblue, anchor=west] at (0.12, 1.94) {$e_0$};
    \draw[line width=2.0pt, escapegreen, ->] (0, -0.34) -- (1.30, -0.34);
    \draw[line width=2.0pt, escapegreen, ->] (0, 0.32) -- (1.30, 0.32);
    \draw[line width=2.0pt, escapegreen, ->] (0, 0.92) -- (-1.30, 0.92);
    \draw[line width=2.0pt, escapegreen, ->] (0, 1.50) -- (-1.30, 1.50);
    \fill[black] (0, -1.14) circle (2.2pt);
    \node[font=\scriptsize, anchor=north] at (0, -1.20) {$x_0$};
    \node[font=\scriptsize, lobecrimson] at (-1.78, -1.28) {$B_{R_b}(x_0)$};
    \draw[->, thin, lobecrimson] (-1.18, -1.24) -- (-0.70, -1.16);
    \node[font=\scriptsize, escapegreen, anchor=east] at (-1.54, 1.50) {$e_2(\tau)$};
    \node[font=\scriptsize, lobecyan] at (0.82, -0.01) {$E_{\mathrm{hel}}$};
    \node[font=\scriptsize, coreblue, anchor=south east] at (2.80, 2.19) {$R_* = \tfrac{1}{2}\rho_{\mathrm{anal}}$};
    \node[font=\footnotesize, anchor=north, align=center] at (0, -2.24) {\textbf{(a)} Rotating-grain hairbrush\\(Thm.~\ref{thm:hairbrush-bootstrap}, Prop.~\ref{prop:helicoid-separation})};
  \end{scope}

  \begin{scope}[shift={(6.25, 0)}]
    \fill[softcyan] (-2.65, -0.68) rectangle (-0.45, 1.62);
    \draw[dashed, lobecyan] (-2.65, -0.68) rectangle (-0.45, 1.62);
    \draw[line width=2.4pt, lobecrimson] (-2.50, -1.38) -- (-0.60, -1.38);
    \node[font=\scriptsize, lobecrimson, anchor=north, align=center] at (-1.55, -1.44) {$P_0 \subset P$\\($4\rho$-net)};
    \node[font=\scriptsize, lobecyan] at (-1.55, 1.88) {$E_w \cap \mathcal{S}_{\eta_0}$};
    \fill[black] (-2.25, -1.38) circle (1.8pt);
    \fill[black] (-1.55, -1.38) circle (1.8pt);
    \fill[black] (-0.85, -1.38) circle (1.8pt);
    \draw[line width=1.8pt, escapegreen, ->] (-2.25, -1.38) -- (-1.90, 1.44);
    \draw[line width=1.8pt, escapegreen, ->] (-1.55, -1.38) -- (-1.55, 1.44);
    \draw[line width=1.8pt, escapegreen, ->] (-0.85, -1.38) -- (-1.20, 1.44);
    \draw[->, thick, darkgray] (-0.28, 0.32) -- (0.48, 0.32) node[midway, above, font=\scriptsize] {$\Psi$};
    \node[font=\scriptsize, darkgray] at (0.10, -0.06) {\eqref{eq:projective-duality-map}};
    \fill[softblue] (2.05, 0.32) circle (1.38);
    \draw[dashed, thick, coreblue] (2.05, 0.32) circle (1.38);
    \draw[line width=3.4pt, softamber] (1.05, -0.46) -- (3.05, 1.10);
    \draw[line width=3.4pt, softamber] (2.05, -0.90) -- (2.05, 1.54);
    \draw[line width=3.4pt, softamber] (3.05, -0.46) -- (1.05, 1.10);
    \draw[line width=1.6pt, escapegreen, ->] (1.05, -0.46) -- (3.05, 1.10);
    \draw[line width=1.6pt, escapegreen, ->] (2.05, -0.90) -- (2.05, 1.54);
    \draw[line width=1.6pt, escapegreen, ->] (3.05, -0.46) -- (1.05, 1.10);
    \node[font=\scriptsize, coreblue] at (2.05, 1.94) {Kakeya $\delta'$-tubes};
    \node[font=\scriptsize, darkgray] at (2.05, -1.32) {$\angle(d_j, d_k) \gtrsim \delta'$};
    \node[font=\footnotesize, anchor=north, align=center] at (0.40, -2.24) {\textbf{(b)} Kakeya--Nikodym duality $\Psi$\\(Prop.~\ref{prop:kakeya-nikodym-obstruction})};
  \end{scope}
\end{tikzpicture}%
}
\caption{Kakeya--Nikodym and hairbrush mechanisms in 3D. \textbf{(a)} When a core bulb $B_{R_b}(x_0)$ and twisted helicoidal ribbon $E_{\mathrm{hel}}$ block every single straight ray out of $x_0$, a primary stem $e_0$ paired with rotating planar grain rulings $e_2(\tau)$ escapes inside $R_* = \frac{1}{2}\rho_{\mathrm{anal}}(s)$ with harmonic measure $H_2^* = h_*^+(\delta_1)h_*^+(\delta_2) > 0$. \textbf{(b)} Projective duality $\Psi(y_1, y_2, y_3) = (y_1/y_3, y_2/y_3, 1/y_3)$ transforms $4\rho$-separated Nikodym escape rays from $P_0 \subset P$ into $\delta'$-direction-separated Kakeya tubes, excluding lower-dimensional fractal escape sponges via Wang and Zahl \cite{WZ25}.}
\label{fig:hairbrush-nikodym}
\end{figure}
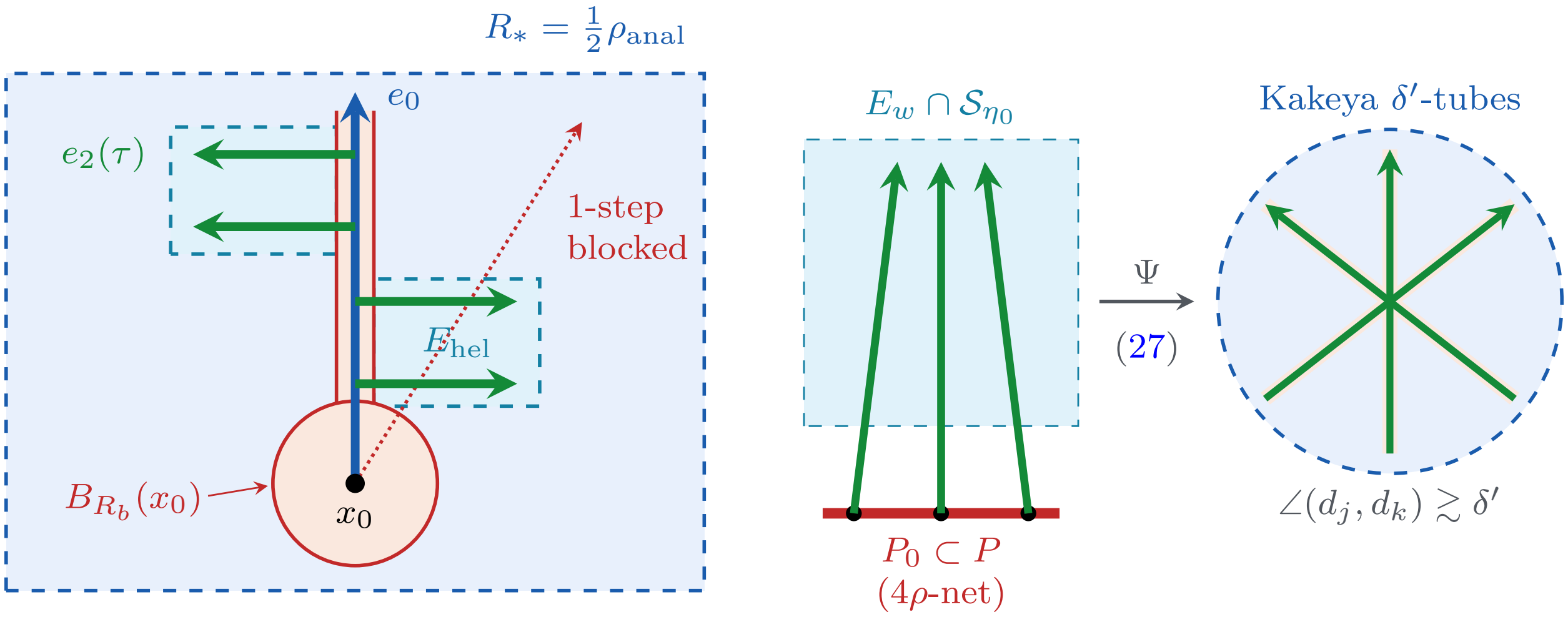

Before analyzing Classes I, II, and III via PDE evolution, we establish two geometric-analytic mechanisms connecting existential 1D directional sparseness to three-dimensional Kakeya and Nikodym incidence geometry (foreshadowed in \cite[Remark~6.4 and Section~7.2]{Gru26c}). First, because Theorem~\ref{thm:bootstrap-closure} complexifies $W(\cdot, s)$ holomorphically onto the \emph{entire} 3D complex tube $\Omega_{\rho(s)} \subset \C^3$ while every real stem point $y_\tau = x_0 + \tau e_0 \in \R^3$ has $\operatorname{Im} y_\tau = 0$, iterating single-slit subharmonic majorization along \emph{Wolff hairbrushes} \cite{Wol95} and \emph{rotating planar grain rulings} \cite{WZ25a,WZ25,GWZ26,Gut26} eliminates hybrid 1D-rigid configurations---including shielded core bulbs attached to thin nodal ridges, super-critically curved conduits, and sub-scale twisted helicoidal webs---without invoking velocity or strain bounds (Figure~\ref{fig:hairbrush-nikodym}a).

Given an open set $S \subset \R^3$, a scale bound $R_* > 0$, and thresholds $(\delta_1, \dots, \delta_k) \in (0, 1)^k$ ($k \ge 1$), we say recursively that a point $y \in \R^3$ admits \emph{$1$-step $\delta_1$-escape for $S$ inside $R_*$} if either $y \notin S$, or $y \in S$ and $\delta_1^+(e_1; y, r_1; S) \le \delta_1$ for some $e_1 \in \Sph$ and $0 < r_1 \le R_*$; for $j \ge 2$, $y$ admits \emph{$j$-step $(\delta_1, \dots, \delta_j)$-escape for $S$ inside $R_*$} if either $y \notin S$, or $y \in S$ and there exist a stem direction $e_1 \in \Sph$, a scale $0 < r_1 \le R_*$, and a compact attachment set $K_1^+ \subset [0, r_1] \setminus \{0\}$ with $|K_1^+|_1 \ge (1 - \delta_1)r_1$ such that every stem point $y + \tau e_1$ ($\tau \in K_1^+$) admits $(j-1)$-step $(\delta_2, \dots, \delta_j)$-escape for $S$ inside $R_*$.

\begin{theorem}[Iterated Multi-Step Wolff-Hairbrush Escape-Time Bootstrap]
\label{thm:hairbrush-bootstrap}
Let $u$ be a smooth strong solution on $(0, T^*)$ admitting a dynamic critical spatial envelope as in Definition~\ref{def:dynamic-buildup}. Fix an integer $k \ge 2$ and per-step sparseness thresholds $\delta_1, \dots, \delta_k \in (0, 1)$, and set
\begin{equation}
\label{eq:hairbrush-params}
\begin{aligned}
H_k^*(\delta_1, \dots, \delta_k) &:= \prod_{j=1}^k h_*^+(\delta_j) \in (0, 1), \\
B_k := 1 + \frac{H_k^*(\delta_1, \dots, \delta_k)}{4\big(1 - H_k^*(\delta_1, \dots, \delta_k)\big)} &> 1, \qquad
\alpha_k := \frac{1}{2B_k},
\end{aligned}
\end{equation}
letting $\Delta t_1$ and $\rho_{\mathrm{anal}}(s)$ in \eqref{eq:rho-anal-peak}--\eqref{eq:complex-tube-bound} be defined with $B = B_k$. Suppose either:
\begin{enumerate}
\item[(a)] for every sufficiently large $M$-escape time $t_1 \in (t_0, T^*)$ ($M(\tau) > M(t_1)$ on $(t_1, T^*)$) there exists $s \in [t_1 + \frac{1}{4}\Delta t_1, t_1 + \Delta t_1]$ such that every core point $x_0 \in \R^3$ with $|\omega(x_0, s)| \ge \frac{1}{B_k}M(s)$ admits $k$-step $(\delta_1, \dots, \delta_k)$-escape inside $R_* := \frac{1}{2}\rho_{\mathrm{anal}}(s)$ for the intrinsic set $S_{\alpha_k M(s)}^{\xi(x_0)}(s) = \{x \in \R^3 : \allowbreak \omega(x, s)\cdot\xi(x_0, s) > \alpha_k M(s)\}$; or
\item[(b)] for every sufficiently large $M_\infty$-escape time $t_1 \in (t_0, T^*)$ ($M_\infty(\tau) > M_\infty(t_1)$ on $(t_1, T^*)$) there exists $s \in [t_1 + \frac{1}{4}\Delta t_1, t_1 + \Delta t_1]$ such that every core point $x_0 \in \R^3$ with $\max_{1\le j\le 3}|\omega_j(x_0, s)| = \omega_i^\pm(x_0, s) \ge \frac{1}{B_k}M_\infty(s)$ admits $k$-step $(\delta_1, \dots, \delta_k)$-escape inside $R_* := \frac{1}{2}\rho_{\mathrm{anal}}(s)$ for $S_{\alpha_k M_\infty(s)}^{i,\pm}(s)$.
\end{enumerate}
Then $T^*$ is \emph{not} a singular time, and $u$ extends smoothly past $T^*$.
\end{theorem}

\begin{proof}
Assume toward a contradiction that $T^*$ is a singular time, and consider Case~(a) (Case~(b) is identical with $M_\infty$-escape times and $(M_\infty(t), \pm e_i)$ replacing $(M(t), \xi(x_0, s))$). Choose an $M$-escape time $t_1 \in (t_0, T^*)$ with $M(t_1) > \max(M(t_0), C_{\mathrm{ext}}, C_0 R_0^{-2})$ so that $M(\tau) > M(t_1)$ on $(t_1, T^*)$, and let $s \in [t_1 + \frac{1}{4}\Delta t_1, t_1 + \Delta t_1]$ be the supplied slice, where $M(t_1) < M(s) \le B_k M(t_1)$. Suppose $|\omega(x_0, s)| > M(t_1)$ at some $x_0 \in \R^3$, so $|\omega(x_0, s)| > \frac{1}{B_k}M(s)$. Freeze $f_0 := \xi(x_0, s) \in \Sph$, set $S := S_{\alpha_k M(s)}^{f_0}(s)$ and $v(x) := f_0 \cdot \omega(x, s)$, and define recursively $m_0 := \frac{1}{2}M(t_1)$ and $m_q := m_{q-1}h_*^+(\delta_{k-q+1}) + B_k M(t_1)(1 - h_*^+(\delta_{k-q+1}))$ for $q = 1, \dots, k$, noting $m_0 < m_1 < \dots < m_k < B_k M(t_1)$.

We verify by induction on $q \in \{1, \dots, k\}$ that every point $y \in \R^3$ admitting $q$-step $(\delta_{k-q+1}, \dots, \delta_k)$-escape for $S$ inside $R_* = \frac{1}{2}\rho_{\mathrm{anal}}(s)$ satisfies $v(y) \le m_q$. For $y \notin S$, $v(y) \le \alpha_k M(s) \le \frac{1}{2}M(t_1) = m_0 \le m_q$. For $y \in S$, there exist $e_1 \in \Sph$, $0 < r_1 \le R_*$, and a compact set $K_1^+ \subset [0, r_1] \setminus \{0\}$ of length $|K_1^+|_1 \ge (1 - \delta_{k-q+1})r_1$ along which $v(y + \tau e_1) \le m_{q-1}$ for every $\tau \in K_1^+$ (using $K_1^+ := \{\tau \in [0, r_1] : y + \tau e_1 \notin S\}$ at $q = 1$, which is compact in $[0, r_1] \setminus \{0\}$ since $S$ is open and $y \in S$, and using the induction hypothesis for $q \ge 2$). Because $\operatorname{Im} y = 0$, every $z_1 \in \overline{\D}_{r_1} \subset \C$ satisfies $|\operatorname{Im}(y + z_1 e_1)| = |\operatorname{Im} z_1| \le r_1 \le \frac{1}{2}\rho_{\mathrm{anal}}(s) < \rho_{\mathrm{anal}}(s)$. Hence $u_1(z_1) := \operatorname{Re}\big(f_0 \cdot W(y + z_1 e_1, s)\big)$ is harmonic on a neighborhood of $\overline{\D}_{r_1}$, coincides with $v(y + z_1 e_1)$ on $[-r_1, r_1]$ (so $u_1 \le m_{q-1}$ on $K_1^+$), and satisfies $u_1(z_1) \le |f_0 \cdot W(y + z_1 e_1, s)| \le B_k M(t_1)$ on $\overline{\D}_{r_1}$ by \eqref{eq:complex-tube-bound}. Subharmonic single-slit harmonic-measure majorization \cite[Lemma~6.2]{Gru26c} on $\D_{r_1} \setminus K_1^+$ yields $v(y) = u_1(0) \le m_{q-1}h_*^+(\delta_{k-q+1}) + B_k M(t_1)(1 - h_*^+(\delta_{k-q+1})) = m_q$. Evaluating at $q = k$ and $y = x_0$ using $m_q - B_k M(t_1) = (m_{q-1} - B_k M(t_1))h_*^+(\delta_{k-q+1})$ and \eqref{eq:hairbrush-params} gives
\[
\begin{aligned}
|\omega(x_0, s)| = v(x_0) \le m_k
&= \Big[\tfrac{1}{2}H_k^* + B_k\big(1 - H_k^*\big)\Big]M(t_1) \\
&= \Big(1 - \tfrac{1}{4}H_k^*\Big)M(t_1) < M(t_1),
\end{aligned}
\]
contradicting $|\omega(x_0, s)| > M(t_1)$. Thus $M(s) \le M(t_1)$, contradicting $M(s) > M(t_1)$.
\end{proof}

\begin{proposition}[Geometric Separation on Twisted Helicoidal Webs and Shielded Conduits]
\label{prop:helicoid-separation}
Fix $R_* > 0$, $0 < R_b < r_1 < R_*$, $a, w > 0$ with $a + 2w \le \sqrt{R_*^2 - r_1^2}$, and a helical twist rate $K > 0$, and define around $x_0 = 0$ the open active set $S_{\mathrm{hel}} := B_{R_*}(0) \setminus \overline{E}_{\mathrm{hel}}$, where
\begin{equation}
\label{eq:helicoid-ribbon}
\begin{aligned}
E_{\mathrm{hel}} := \Big\{x = (x_1, x_2, x_3) \in B_{R_*}(0) :\;
& R_b \le x_3 \le r_1 \;\;\text{and} \\
& a < x_1\cos(K x_3) + x_2\sin(K x_3) < a + 2w\Big\}.
\end{aligned}
\end{equation}
\begin{enumerate}
\item[(i)] \emph{(1-Step Straight-Ray Rigidity vs.~2-Step Rotating-Grain Escape.)} For \emph{every} direction $e \in \Sph$, \emph{every} scale $r \in (0, R_*]$, and \emph{every} $a, w > 0$, $S_{\mathrm{hel}}$ obeys the uniform 1-step lower bound
\begin{equation}
\label{eq:helicoid-1step-lower}
\delta_1^+\big(e; 0, r; S_{\mathrm{hel}}\big) \ge \frac{1}{2}\left(1 + \frac{R_b}{R_*}\right) - \frac{\pi}{K R_b},
\end{equation}
which approaches $1$ as $R_b \uparrow R_*$ and $K R_b \to \infty$ (blocking 1-step $\delta$-sparseness across nearly all $\delta \in (0, 1)$). Conversely, firing the primary stem along $e_0 = e_3$ to scale $r_1$ ($K_1^+ := [R_b, r_1]$, $\delta_1 := R_b / r_1 < 1$) and attaching at each $y_\tau = (0, 0, \tau)$ ($\tau \in K_1^+$) the rotating planar grain ruling $e_2(\tau) := (\cos(K\tau),\allowbreak \sin(K\tau),\allowbreak 0) \in \Sph$ at scale $r_2 := a + 2w \le R_*$ yields $2$-step $(\delta_1, \delta_2)$-escape for $S_{\mathrm{hel}}$ inside $R_*$ with $\delta_2 = \frac{a}{a + 2w}$ arbitrarily small, \emph{independently} of $K$.
\item[(ii)] \emph{(Undulating Curtains and Polygonal Chains Along Curved Conduits.)} Likewise, if $x_0 = 0$ sits inside an active bulb $B_{R_b}(0)$ flanked on $R_b \le x_3 \le r_1$ by an undulating depleted curtain $\{c(x_3) < x_1 < c(x_3) + 2w\} \subset S^c$ ($c(\tau) := 2w(1 + \sin\omega\tau)$, $6w \le \sqrt{R_*^2 - r_1^2}$, curvature $\kappa \asymp w\omega^2$ with $\omega R_b \sim R_b\sqrt{\kappa/w} \gg 1$), every single straight ray from $0$ is blocked as $R_b \uparrow R_*$ and $R_b\sqrt{\kappa/w} \to \infty$, whereas a $2$-step hairbrush along $e_0 = e_3$ ($K_1^+ = [R_b, r_1]$, $\delta_1 = R_b/r_1 < 1$) with transverse bristles $e_2 = e_1$ at $r_2(\tau) = c(\tau) + 2w \le R_*$ achieves uniform $2$-step escape ($\delta_2 \le 2/3$) independently of $w$ and $\kappa$ (and similarly a $k$-step inscribed polygonal chain of step length $\asymp \sqrt{w/\kappa}$ tracks a curved conduit $\mathcal{W} = \{\operatorname{dist}(\cdot, \Gamma) < w\}$ at $\sqrt{w/\kappa} \gtrsim_k R_b$ into an opposing lobe inside $R_*$).
\end{enumerate}
\end{proposition}

\begin{proof}
Write $e = (\sin\phi\cos\theta,\allowbreak \sin\phi\sin\theta,\allowbreak \cos\phi) \in \Sph$ and $r \in (0, R_*]$. If $r\cos\phi \le R_b$, then $I_r^+(0; e) \cap \overline{E}_{\mathrm{hel}} \subset \{x_3 = R_b\}$ has 1D measure zero and $\delta_1^+(e; 0, r; S_{\mathrm{hel}}) = 1$. If $r\cos\phi > R_b$, then $t e \notin \overline{E}_{\mathrm{hel}}$ for $t \in (0, R_b/\cos\phi)$, while for $t \in [R_b/\cos\phi, r]$ membership $t e \in \overline{E}_{\mathrm{hel}}$ requires $t\sin\phi\cos(\theta - K t\cos\phi) \ge a > 0$, hence $\cos(\theta - K t \cos\phi) > 0$. On an interval of length $L = r - R_b/\cos\phi$, a cosine of angular frequency $\omega_1 = K\cos\phi$ is positive on a set of 1D measure at most $\frac{1}{2}L + \frac{\pi}{\omega_1}$; since $\frac{R_b}{r\cos\phi} \in [\frac{R_b}{R_*}, 1]$ and $r\cos\phi > R_b$, dividing by $r$ gives $|\overline{E}_{\mathrm{hel}} \cap I_r^+(0; e)|_1 /\allowbreak r \le \frac{1}{2}(1 - \frac{R_b}{R_*}) + \frac{\pi}{K R_b}$, proving \eqref{eq:helicoid-1step-lower}. Along each rotating bristle $y_\tau + \sigma e_2(\tau) = (\sigma\cos K\tau,\allowbreak \sigma\sin K\tau,\allowbreak \tau)$ ($\tau \in [R_b, r_1]$, $\sigma \in (0, a+2w)$), $x_3 = \tau$ is constant and $x_1\cos(K x_3) + x_2\sin(K x_3) = \sigma \in (a, a + 2w)$ for all $\sigma \in (a, r_2)$, while $|y_\tau + \sigma e_2(\tau)|^2 = \tau^2 + \sigma^2 < r_1^2 + (a+2w)^2 \le R_*^2$, so $y_\tau + \sigma e_2(\tau) \in E_{\mathrm{hel}} \subset S_{\mathrm{hel}}^c$ on $(a, r_2)$ and $\delta_1^+(e_2(\tau); y_\tau, r_2; S_{\mathrm{hel}}) \le \frac{a}{a + 2w} = \delta_2$. Part~(ii) follows by the same 1D period estimate on $\sin(\omega x_3)$ ($c(\tau)/(c(\tau)+2w) \le 4w/(6w) = 2/3$) and the chord--sagitta bound \cite[Prop.~5.4]{Gru26c}.
\end{proof}

Complementing Theorem~\ref{thm:hairbrush-bootstrap}, requiring 1D $\delta$-sparseness \emph{simultaneously across every point $x \in P$} of an active core $P \subset B_R(0)$ defines a three-dimensional \emph{Nikodym accessibility configuration} \cite{Nik27,Fal86}. At zero thickness ($w = 0$), Falconer \cite{Fal86} constructed 3D Nikodym sets whose depleted complement $E$ has $|E|_3 = 0$. At any positive viscous or analyticity thickness $w > 0$, however, combining projective point-line duality \cite{Tao99} with Wang and Zahl's resolution of the 3D Kakeya set conjecture \cite{WZ25} (see also \cite{GWZ26,Gut26}) rules out lower-dimensional fractal ``Nikodym sponges'' (Figure~\ref{fig:hairbrush-nikodym}b).

\begin{proposition}[3D Kakeya--Nikodym Volumetric Bound and Sponge Exclusion]
\label{prop:kakeya-nikodym-obstruction}
Fix $\delta \in (0, 1)$ and scales $0 < 2w \le r_* \le R/3$. Let $P \subset B_R(0) \subset \R^3$ and $E \subset \R^3$ be measurable sets such that for every $x \in P$, there exist $e(x) \in \Sph$ and $r(x) \in [2w, r_*]$ satisfying $|E \cap I_{r(x)}^+(x; e(x))|_1 \ge (1 - \delta)r(x)$. Denoting the open $w$-neighborhood $E_w := \{y \in \R^3 : \operatorname{dist}(y, E) < w\}$, for every $\varepsilon > 0$ there exists a constant $c(\varepsilon, \delta) > 0$ depending only on $\varepsilon$ and $\delta$ such that
\begin{equation}
\label{eq:nikodym-volume-bound}
|E_w \cap B_{2R}(0)|_3 \ge c(\varepsilon, \delta)\left(\frac{w}{r_*}\right)^\varepsilon |P|_3.
\end{equation}
In particular, across any fat active core ($|P|_3 \asymp R^3$), uniform 1D $\delta$-escape cannot be absorbed by a polynomially thin or lower-dimensional fractal sponge ($|E_w \cap B_{2R}(0)|_3 \lesssim (w/R)^\beta R^3$, $\beta > 0$), whereas both logarithmic collar/sheet depletion ($|\log(R/w)|^{-\gamma} R^3 \gg (w/R)^\varepsilon R^3$) and signed opposing lobes ($\{\omega_i^\pm \le \alpha M_\infty\}$ of macroscopic volume $\mathcal{O}(R^3)$) remain admissible.
\end{proposition}

\begin{proof}
For each $x \in P$, lengthening $r(x) \in [2w, r_*]$ to the next dyadic scale $r_m := 2^{-m} r_* \in [r(x), 2r(x))$ ($m := \lfloor\log_2(r_*/r(x))\rfloor \in \{0, \dots, M_*\}$, $M_* := \lfloor\log_2(r_*/(2w))\rfloor$) yields $|E_{w/4} \cap I_{r_m}^+(x; e(x))|_1 > \frac{1-\delta}{2}r_m =: \eta_* r_m$. Because $E_{w/4}$ is open, $(x, e) \mapsto |E_{w/4} \cap I_{r_m}^+(x; e)|_1$ is lower semicontinuous on $\R^3 \times \Sph$, so $U_m := \{x \in \R^3 : \allowbreak \sup_{e\in\Sph}\allowbreak|E_{w/4}\cap I_{r_m}^+(x; e)|_1 > \eta_* r_m\}$ is open. Pigeonholing $m \in \{0, \dots, M_*\}$ selects $P_m := P \cap U_m$ with $|P_m|_3 \ge \frac{1}{\log_2(r_*/w)}|P|_3$. Partitioning $\R^3$ into disjoint half-open cubes $Q_\alpha$ of side length $r_m / 2$ (whose $2r_m$-balls overlap with universal multiplicity $< 905$ and satisfy $B_{2r_m}(x_\alpha) \subset B_{2R}(0)$ whenever $Q_\alpha \cap B_R(0) \ne \emptyset$ since $R + (2 + \frac{\sqrt{3}}{4})r_m < 2R$ for $r_m \le r_* \le R/3$) and rescaling each active cube around its center $x_\alpha$ by $r_m^{-1}$ reduces to $\tilde{P} \subset [-1/4, 1/4)^3 \subset B_{1/2}(0)$ at unit scale $r = 1$ with $\rho := \frac{3w}{4 r_m} \in (0, \frac{3}{8}]$ and an open set $\tilde{E}$ satisfying $\sup_{e\in\Sph}|\tilde{E}\cap I_1^+(z; e)|_1 > \eta_*$ on $\tilde{P}$.

Partitioning $\Sph$ into the six coordinate caps $\{\pm e_i \ge 1/\sqrt{3}\}$ selects a measurable subset $\tilde{P}^+ \subset \tilde{P}$ of measure $\ge \frac{1}{6}|\tilde{P}|_3$ with $e_3 \ge 1/\sqrt{3}$, and Fubini's theorem selects a horizontal slice (translated to $\{y_3 = 0\}$) of 2D measure $|P_0|_2 \ge \frac{1}{6}|\tilde{P}|_3$. Choose a maximal $4\rho$-separated net $\{p_j\}_{j=1}^N \subset P_0 \subset B_{1/2}^{2\mathrm{D}}(0)$ of cardinality $N \ge \frac{|\tilde{P}|_3}{96\pi\rho^2}$, and for each $j$ pick $e^{(j)} = (v_j, e_{3,j}) \in \Sph$ ($e_{3,j} \ge 1/\sqrt{3}$) with $|\tilde{E} \cap I_1^+((p_j, 0); e^{(j)})|_1 > \eta_*$. Set $\eta_0 := \frac{\eta_*}{4\sqrt{3}} = \frac{1-\delta}{8\sqrt{3}} > 0$; assuming $\rho \le \eta_0/2$ (as $\rho > \eta_0/2$ is immediate from a single $\rho$-tube), every normal $\rho$-disc around $\ell_j(\tau) = (p_j + \tau v_j,\allowbreak \tau e_{3,j}) \in \tilde{E}$ for $\tau \in [\frac{3}{8}\eta_*, 1]$ lies inside $\tilde{E}_\rho \cap \mathcal{S}_{\eta_0}$, where $\mathcal{S}_{\eta_0} := \{\eta_0 \le y_3 \le 2,\allowbreak |y'| \le 2\}$, retaining 3D shading fraction $\ge \frac{5}{8}\eta_*$ of its $\rho$-cylinder. Applying the projective transformation \cite{Tao99}
\begin{equation}
\label{eq:projective-duality-map}
\begin{aligned}
\Psi(y_1, y_2, y_3) &:= \left(\frac{y_1}{y_3}, \, \frac{y_2}{y_3}, \, \frac{1}{y_3}\right), \\
|\det D\Psi(y)| &= \frac{1}{y_3^4} \in \big[2^{-4}, \, \eta_0^{-4}\big],
\end{aligned}
\end{equation}
which is bi-Lipschitz on $\mathcal{S}_{\eta_0}$ with constants depending only on $\delta$, maps $\ell_j$ under $s = 1/y_3 \in [1, \frac{8\sqrt{3}}{3}\eta_*^{-1}]$ (of span $\ge \frac{8}{3}\eta_*^{-1} - 1 > 4$) to the straight line $(v_j/e_{3,j} + s p_j, s)$ pointing in direction $d_j := (p_j, 1)/\allowbreak\sqrt{1 + |p_j|^2}$ with $\sin\angle(d_j, d_k) \ge \frac{4}{5}|p_j - p_k| \ge \frac{16}{5}\rho$ for $j \ne k$. Rescaling $\Psi(\mathcal{S}_{\eta_0})$ into $B_1(0)$ and pigeonholing each mapped cylinder into $\mathcal{O}_\delta(1)$ parallel $\delta'$-tubes ($\delta' = c_1(\delta)\rho$) yields $N$ direction-separated $\delta'$-tubes $\{\tilde{T}_j^*\}_{j=1}^N$ shaded at density $\lambda(\delta) > 0$. Applying Theorem~1.2 of Wang and Zahl \cite{WZ25} (see also \cite{GWZ26}) at exponent $\varepsilon/2$ bounds the shaded union volume below by $c_2(\varepsilon, \delta)(\delta')^{\varepsilon/2} N (\delta')^2 \ge c_3(\varepsilon, \delta)\rho^{\varepsilon/2}|\tilde{P}|_3$; pulling back by $\Psi^{-1}$, undoing the $r_m$-dilation, summing over $Q_\alpha$, and absorbing $\log_2(r_*/w)$ into $(w/r_*)^{\varepsilon/2}$ yields \eqref{eq:nikodym-volume-bound}.
\end{proof}

\subsection{Analysis of Class I: Unconditional Exclusions, Burgers Frontogenesis, Ancient Reduction, and Complex-Azimuthal Crown Bounds}

We next record the unconditional elimination of coherent single-sign Class I annular cores, systematically analyze multi-sector conical, rotational-collar, dipole-sheet, shell-depleted, and axisymmetric configurations, and establish universal Reynolds-floor and complex-azimuthal analyticity bounds on off-axis $C_M$-symmetric vortex crowns.

\begin{proposition}[Flux Obstruction and $L^\infty_t L^3_x$ Regularity of Coherent Class I Cores {\cite{ESS03,Gru26b}}]
\label{prop:class-I-kinematic}
Suppose a Class I core keeps $|\omega(x,t)| \ge c_0 |x|^{-2}$ on a spherical sub-annulus $\{\rho_1 < |x| < \rho_2\} \subset \mathcal{A}(t)$.
\begin{enumerate}
\item[(i)] \emph{(Hemispherical Span Bound and Non-$\VMO$ Oscillation.)} If $\xi(x,t) \cdot n \ge \gamma > 0$ on $\{\rho_1 < |x| < \rho_2\}$ for some unit vector $n \in \Sph$ (in particular, if $\omega_i^+(x,t) \ge c_0 |x|^{-2}$, taking $n = e_i$ and $\gamma = c_0/C_0$), then
\begin{equation}
\label{eq:flux-obstruction}
\log\frac{\rho_2}{\rho_1} \le \frac{2 C_0}{\gamma c_0}.
\end{equation}
Furthermore, if $\rho_2 / \rho_1 \ge K := e^{8 C_0 / c_0}$, then for every unit vector $\bar{\xi} \in \Sph$, the $L^1$ mean oscillation of $\xi(\cdot, t)$ on $\{\rho_2/K < |x| < \rho_2\}$ is bounded uniformly below:
\begin{equation}
\label{eq:coarea-oscillation-lower}
\frac{1}{|B_{\rho_2}(0)|_3} \int_{\rho_2/K < |x| < \rho_2} |\xi(x,t) - \bar{\xi}| \dd x \ge \frac{3}{2} e^{-24 C_0 / c_0}.
\end{equation}
\item[(ii)] \emph{(Algebraic Sub-Criticalization and Unconditional Blow-Up Exclusion.)} Contrapositively, suppose the core is non-vanishing ($\Phi > 0$), scale-invariantly smooth ($|\nabla \ln \Phi(x,t)| \le C_\Phi |x|^{-1}$ as in \eqref{eq:direction-gradient}), and satisfies $\xi(\cdot, t) \cdot e_*(t) \ge \frac{7}{8}$ across $\{2l(t) \le |x| \le \rho_1\} \subset \mathcal{A}(t)$ for all $t \in (t_0, T^*)$ and some fixed $\rho_1 \in (0, R_0)$. Then $\nabla \cdot \omega = 0$ forces $\Phi(x,t)$ to decay \emph{algebraically} away from $l(t)$ and $\rho_1$:
\begin{equation}
\label{eq:algebraic-subcrit}
\begin{aligned}
\Phi(x,t) &\le 2^6 A C_0 \left[ \left(\frac{l(t)}{|x|}\right)^{\delta_*} + \left(\frac{|x|}{\rho_1}\right)^{\delta_*} \right], \\
A &:= \frac{8 e^{(2\pi+1)C_\Phi}}{7\log 2}, \qquad \delta_* := \frac{1}{5 A^2}.
\end{aligned}
\end{equation}
Consequently, $\sup_{t \in (t_0, T^*)} \|\omega(\cdot, t)\|_{L^{3/2}(B_{\rho_1}(0))} \le C(A, C_0) < \infty$, which implies $u \in L^\infty((t_0, T^*);\allowbreak L^3(B_{\rho_1/2}(0)))$ (hence $u_{\mathrm{lab}} \in L^\infty((t_1, T^*);\allowbreak L^3(B_{\rho_1/4}(x_*)))$ once $|X(t) - x_*| < \rho_1/4$) and unconditionally rules out a singularity at $(x_*, T^*)$ by the Escauriaza--Seregin--\v{S}ver\'ak regularity theorem \cite{ESS03} (matching the viscous sub-criticalization of Moffatt--Kimura profiles \cite{MK19a,MK19b,Gru25}).
\end{enumerate}
\end{proposition}

\begin{proof}
(i) On $P_n(\rho_1, \rho_2) = \{x\cdot n = 0, \, \rho_1 < |x| < \rho_2\}$, $\xi\cdot n \ge \gamma$ and $|\omega| \ge c_0|x|^{-2}$ give $\int_{P_n(\rho_1,\rho_2)} \omega\cdot n\dd\mathcal{H}^2 \ge \gamma c_0 \int_{\rho_1}^{\rho_2} r^{-2}(2\pi r)\dd r = 2\pi \gamma c_0 \log(\rho_2/\rho_1)$. Comparing this with the hemispherical cap bound \eqref{eq:equatorial-flux-identity} ($\le 4\pi C_0$) yields \eqref{eq:flux-obstruction}. For \eqref{eq:coarea-oscillation-lower}, integrate $4\pi C_0 \ge \pi c_0 \log K - C_0 \int_{P_n(\rho_2/K, \rho_2)} |x|^{-2}|\xi - \bar{\xi}|\dd\mathcal{H}^2$ over the spherical cap $N := \{n \in \Sph : n \cdot \bar{\xi} \ge 1/2\}$ of area $\pi$ and apply the co-area identity $\int_{\Sph}\int_{n^\perp} g\dd\mathcal{H}^2\dd\sigma(n) = 2\pi\int_{\R^3} g(x)|x|^{-1}\dd x$ as in Proposition~3.3(ii) of \cite{Gru26b}.

(ii) Partition $\{2l(t) \le |x| < \rho_1\}$ into dyadic shells $A_j = \{2^{j+1}l(t) \le |x| < 2^{j+2}l(t)\}$. By $|\nabla\ln\Phi| \le C_\Phi |x|^{-1}$ and \eqref{eq:equatorial-flux-identity} with $n = e_*(t)$, the shell maxima $\Phi_j^+$ satisfy $\sum_{m=j}^{j'} \Phi_m^+ \le A(\Phi_j^+ + \Phi_{j'}^+)$. Grouping shells into blocks $I_q$ of $N = \lceil 8A^2\rceil$ shells yields block maxima $m_q = \max_{I_q}\Phi^+$ satisfying the discrete subharmonic inequality $m_{q+1} \le \frac{1}{4}(m_q + m_{q+2})$, whose discrete maximum principle barrier $\lambda^q + \lambda^{L-q}$ ($\lambda = 2 - \sqrt{3}$) yields \eqref{eq:algebraic-subcrit} (Proposition~5.11 of \cite{Gru26b}). Integrating $|\omega(x,t)|^{3/2}$ over $|x| \le 2l(t)$ (where $|\omega| \le C_0 l(t)^{-2}$ gives $\int_{|x|\le 2l(t)}|\omega|^{3/2}\dd x \le \frac{32\pi}{3}C_0^{3/2}$) and over $2l(t) < |x| < \rho_1$ via \eqref{eq:algebraic-subcrit} gives
\[
\begin{aligned}
\int_{2l(t) < |x| < \rho_1} |\omega(x,t)|^{3/2}\dd x
&\le 4\pi\sqrt{2}\,(2^6 A C_0)^{3/2} \int_{2l(t)}^{\rho_1} \left[\left(\frac{l(t)}{r}\right)^{\frac{3}{2}\delta_*} + \left(\frac{r}{\rho_1}\right)^{\frac{3}{2}\delta_*}\right]\frac{\dd r}{r} \\
&\le \frac{2^{13}\sqrt{2}\pi}{3\delta_*}(A C_0)^{3/2},
\end{aligned}
\]
uniformly for all $t \in (t_0, T^*)$. By Hardy--Littlewood--Sobolev on $B_{\rho_1}(0)$ and harmonicity of the exterior Biot--Savart velocity on $B_{\rho_1/2}(0)$, $u \in L^\infty((t_0, T^*);\allowbreak L^3(B_{\rho_1/2}(0)))$, which precludes blow-up at $(x_*, T^*)$ by local $L^\infty_t L^3_x$ regularity \cite{ESS03}.
\end{proof}

When a Class I configuration instead partitions $\Sph$ into balanced positive and negative conical sectors ($\int_{\Sph}\Phi_{\mathrm{rad}}\dd\sigma = 0$) or forms off-center vortex blobs/rings so that net hemispherical flux cancels, Proposition~\ref{prop:spherical-hodge-bs} immediately rules out purely poloidal and radially quiescent multi-sector cones.

\begin{proposition}[Exclusion of Radially Quiescent and Purely Poloidal Cones]
\label{prop:poloidal-cone-exclusion}
Under Definition~\ref{def:dynamic-buildup} and the Hodge--Biot--Savart decomposition \eqref{eq:pol-tor-vorticity}--\eqref{eq:surface-div-law} on $\mathcal{A}(t)$:
\begin{enumerate}
\item[(i)] \emph{(Algebraic Sub-Criticalization of Radially Quiescent Cores.)} If the translating-frame radial velocity vanishes on $B_{R_0}(0) \times [t_0, T^*)$ ($x \cdot v \equiv 0$), the parabolic maximum principle applied to \eqref{eq:global-radial-vorticity-pde} on $B_{R_0}(0) \times [t_0, t]$ yields $|x \cdot \omega(x,t)| \le \max\big(\|x\cdot\omega(\cdot, t_0)\|_{L^\infty(B_{R_0})},\allowbreak C_0 R_0^{-1}\big) =: M_{\mathrm{rad}}$, forcing
\begin{equation}
\label{eq:radially-quiescent-decay}
|\Phi_{\mathrm{rad}}(e, -\log r, t)| = r\,|x \cdot \omega(x,t)| \le M_{\mathrm{rad}}\,r \longrightarrow 0 \quad \text{as } r \to 0^+,
\end{equation}
which is sub-critical by a full algebraic power of $r$.
\item[(ii)] \emph{(Zero Radial Stretching and Viscous Poincar\'e Damping of Purely Poloidal Profiles.)} For \emph{arbitrary} $\tau$-dependence on $\mathcal{A}(t)$, the self-interaction of $\omega_{\mathrm{pol}}$ with $u_{\mathrm{pol}} = -\frac{1}{r}e \times \nabla_{\Sph}\chi$ satisfies $r^4\,e \cdot \big[(S_{\mathrm{pol}}\omega_{\mathrm{pol}}) - (u_{\mathrm{pol}}\cdot\nabla)\omega_{\mathrm{pol}}\big] = +\{\chi, \Phi_{\mathrm{rad}}\}_{\Sph}$, where $\{\chi, \Phi_{\mathrm{rad}}\}_{\Sph} := (e \times \nabla_{\Sph}\chi)\cdot\nabla_{\Sph}\Phi_{\mathrm{rad}}$, and $r^4\,e \cdot \Delta\omega_{\mathrm{pol}} = (\partial_\tau^2 + \partial_\tau + \Delta_{\Sph})\Phi_{\mathrm{rad}}$. Thus any purely poloidal critical core ($\Psi_{\mathrm{swirl}} \equiv 0$, $v = u_{\mathrm{pol}}$) reduces to the 2D spherical Euler--diffusion equation
\begin{equation}
\label{eq:poloidal-euler-diffusion}
\partial_t \Phi_{\mathrm{rad}} - \frac{1}{r^2}(e \times \nabla_{\Sph}\chi)\cdot\nabla_{\Sph}\Phi_{\mathrm{rad}} = \frac{\nu}{r^2}\big(\partial_\tau^2 + \partial_\tau + \Delta_{\Sph}\big)\Phi_{\mathrm{rad}},
\end{equation}
which experiences zero radial vortex stretching and strict spherical Poincar\'e damping ($-\Delta_{\Sph} \ge 2$ on zero-mean profiles).
\item[(iii)] \emph{(Toroidal Swirl Requirement and Converging Nodal Flux.)} Conversely, sustaining radial vorticity against viscosity requires active toroidal swirl $\Psi_{\mathrm{swirl}} \not\equiv 0$. On $\tau$-independent sectors ($\Psi_{\mathrm{swirl}} = (-\Delta_{\Sph})\psi$ with $\psi := F$, $u_{0,\mathrm{tan}} = -\frac{1}{r}(e \times \nabla_{\Sph}\chi + \nabla_{\Sph}\psi)$, $v = u_0$), radial vorticity obeys the spherical conservation law $\partial_t\Phi_{\mathrm{rad}} + \frac{1}{r}\operatorname{div}_{\Sph}(\Phi_{\mathrm{rad}}\,u_{0,\mathrm{tan}}) = \frac{\nu}{r^2}\Delta_{\Sph}\Phi_{\mathrm{rad}}$, while by \eqref{eq:surface-div-law} any radially stretched outflow sector $\Omega_a \subset \Sph$ ($2u_r + r S_{rr} > 0$) must expel converging tangential flux $\int_{\partial\Omega_a} u_{\mathrm{tan}}\cdot\nu_{\Sph}\dd s_{\Sph} = -\int_{\Omega_a}(2u_r + r S_{rr})\dd\sigma < 0$ across its nodal boundary $\partial\Omega_a$.
\end{enumerate}
\end{proposition}

\begin{proof}
(i) When $x \cdot v \equiv 0$, the right-hand side of \eqref{eq:global-radial-vorticity-pde} vanishes identically; since $|x\cdot\omega| = |\Phi_{\mathrm{rad}}|/r \le C_0/R_0$ on $\partial B_{R_0}(0)$, the parabolic maximum principle yields \eqref{eq:radially-quiescent-decay}.

(ii)--(iii) Using $(S\omega) - (u\cdot\nabla)\omega = +\nabla \times (u \times \omega)$ and $u_{\mathrm{pol}}\cdot e = 0$, the radial component of $u_{\mathrm{pol}} \times \omega_{\mathrm{pol}}$ is $e \cdot \big[(-\frac{1}{r}e\times\nabla_{\Sph}\chi) \allowbreak\times\allowbreak (-\frac{1}{r^2}\nabla_{\Sph}\partial_\tau\chi)\big]$, while its tangential component is $u_{\mathrm{pol}}\times(\frac{\Phi_{\mathrm{rad}}}{r^2}\,e) = -\frac{\Phi_{\mathrm{rad}}}{r^3}\nabla_{\Sph}\chi$. Applying $e \cdot \nabla \times (\mathbf{W}_{\mathrm{tan}}) = -\frac{1}{r}\operatorname{div}_{\Sph}(e \times \mathbf{W}_{\mathrm{tan}})$ cancels the $\partial_\tau\chi$ contribution completely and yields $+e\cdot\nabla\times(u_{\mathrm{pol}}\times\omega_{\mathrm{pol}}) = \frac{1}{r^4}\operatorname{div}_{\Sph}\big(\Phi_{\mathrm{rad}}\,e\times\nabla_{\Sph}\chi\big) = \frac{1}{r^4}\{\chi, \Phi_{\mathrm{rad}}\}_{\Sph}$. Similarly, $-\Delta\omega_{\mathrm{pol}} = \nabla\times\nabla\times\omega_{\mathrm{pol}}$ has radial component $-\frac{1}{r^4}(\partial_\tau^2 + \partial_\tau + \Delta_{\Sph})\Phi_{\mathrm{rad}}$, giving \eqref{eq:poloidal-euler-diffusion}. Adding $u_{\mathrm{tor}} = -\frac{1}{r}(\Psi_{\mathrm{swirl}}\,e + \nabla_{\Sph}\psi)$ on $\tau$-independent profiles produces the radial-velocity/tangential-vorticity cross term $(u_{0,r}e)\times\omega_{0,\mathrm{tan}} = \frac{1}{2r^3}\nabla_{\Sph}(\Psi_{\mathrm{swirl}}^2)$, which vanishes under $\operatorname{div}_{\Sph}(e\times\cdot) \equiv 0$, leaving $+e\cdot\nabla\times(u_0\times\omega_0) = -\frac{1}{r^3}\operatorname{div}_{\Sph}(\Phi_{\mathrm{rad}}\,u_{0,\mathrm{tan}})$; integrating \eqref{eq:surface-div-law} over $\Omega_a \subset \Sph$ via the spherical divergence theorem proves (iii).
\end{proof}

We next examine how opposing multi-sector lobes interact across an active nodal hypersurface $\mathcal{N}_{f_0}(t) := \{x \in \R^3 : \omega(x,t)\cdot f_0 = 0\}$ ($f_0 \in \Sph$). Differentiating $\partial_t\omega_i + (v\cdot\nabla)\omega_i = (S\omega)_i + \nu\Delta\omega_i$ along the unit normal $N_i = \nabla\omega_i/|\nabla\omega_i|$ on $\mathcal{N}_i(t)$ gives the pointwise nodal-gradient identity
\begin{equation}
\label{eq:nodal-frontogenesis}
\begin{aligned}
(\partial_t + v \cdot \nabla)|\nabla \omega_i|
&= \big(e_i \cdot S e_i - N_i \cdot S N_i\big)|\nabla \omega_i| \\
&\quad + \sum_{j \ne i}\Big[S_{ij}(N_i \cdot \nabla\omega_j) + (N_i \cdot \nabla S_{ij})\omega_j\Big]
+ \nu N_i \cdot \nabla\Delta\omega_i,
\end{aligned}
\end{equation}
which exhibits principal Lagrangian amplification $e_i\cdot S e_i - N_i\cdot S N_i > 0$ under biaxial stretching and normal compression, but contains the nonlocal strain-gradient term $(N_i\cdot\nabla S_{ij})\omega_j$ and the sign-indefinite third-order term $\nu N_i\cdot\nabla\Delta\omega_i$. To obtain rigorous a priori bounds \emph{without} bounding $\nabla S$ or $\nabla\Delta\omega$, we decompose $\omega = \omega_{f_0} f_0 + \omega_\perp$ ($\omega_\perp \perp f_0$) near $\mathcal{N}_{f_0}(t)$ into non-degenerate rotational collars and anti-parallel dipole sheets, and construct an explicit 3D classical parabolic Burgers--error-function subsolution for the odd normal vorticity difference.

\begin{theorem}[Rotational Collars and the 3D Parabolic Burgers Barrier]
\label{thm:burgers-erf-barrier}
Fix $f_0 \in \Sph$ and let $\mathcal{N}_{f_0}(t) = \{\omega(\cdot, t)\cdot f_0 = 0\}$ separate opposing lobes at scale $d \in [2l(t), R_0/4]$.
\begin{enumerate}
\item[(i)] \emph{(Non-Degenerate Rotational Collar Damping.)} Wherever $|\omega_\perp(x,t)| \ge \eta_0 d^{-2} > 0$ across $\mathcal{N}_{f_0}(t)$ in a rotational collar of normal thickness $w_{\mathrm{rot}}(d, t) \ll d$, $\xi = \omega/|\omega|$ is smooth and turns by $\pi/2$ across the collar: at any active wall point $x_0$ with $\xi(x_0, t) = f_0$, firing a one-sided ray across the collar into $\{\omega\cdot f_0 \le 0\}$ yields $r_{1\mathrm{D}}^+\big(x_0, t;\allowbreak S_{\alpha M}^{\xi(x_0)}\big) \le \delta^{-1}w_{\mathrm{rot}}(d, t) \ll R_{3\mathrm{D}}$ (Theorem~\ref{thm:bootstrap-closure}(a)), while simultaneously $|\nabla\xi| \ge \frac{\pi}{2}w_{\mathrm{rot}}(d, t)^{-1} \gg d^{-1}$ activates the undifferentiated viscous twist sink $\nu|\omega||\nabla\xi|^2 \gtrsim \nu|\omega|w_{\mathrm{rot}}(d, t)^{-2} \gg |S||\omega|$ in \eqref{eq:magnitude-pde}.
\item[(ii)] \emph{(Derivative-Free 3D Parabolic Burgers--Error-Function Subsolution.)} Across an anti-parallel dipole slab centered in a translating tangent-normal frame $(y', z) \in B_{\rho(t)}'(0) \times [-L, L]$ at $X_{\mathcal{N}}(t) \in \mathcal{N}_{f_0}(t)$ ($v(y', z, t) = u(X_{\mathcal{N}}(t) + y' + z N, t) - \dot{X}_{\mathcal{N}}(t)$), define the odd normal difference
\begin{equation}
\label{eq:odd-vorticity-diff}
\begin{aligned}
D(y', z, t) &:= \frac{\omega_{f_0}(y', +z, t) - \omega_{f_0}(y', -z, t)}{2}, \\
(y', z) &\in B_{\rho(t)}'(0) \times [0, L],
\end{aligned}
\end{equation}
which satisfies $D(y', 0, t) \equiv 0$ identically without symmetry assumptions. Suppose on $[t_a, t_b]$ across a reflection-antisymmetric dipole slab ($\omega_{f_0}$ and $v_z$ odd in $z$, $v_{y'}$ even in $z$) that $v_{\mathrm{odd}}(y', z, t) := \frac{1}{2}\big(v_z(y', +z, t) - v_z(y', -z, t)\big) \le -\mu(t)z$ ($\mu(t) > 0$), $|v_{y'}(y', \pm z, t)| \le V_{\mathrm{tan}}(t)$, $\frac{1}{2}\big((S\omega)_{f_0}(y', +z, t) - (S\omega)_{f_0}(y', -z, t)\big) \ge \underline{\gamma}(t) D(y', z, t)$, $\rho(t) := \rho_a - \int_{t_a}^t V_{\mathrm{tan}}(\tau)\dd\tau \ge \rho_{\min} > 0$, $D \ge 0$ on the slab, and $D(y', L, t) \ge \Lambda_{\mathrm{lobe}}(t)$. Let $w(t) > 0$ solve $\frac{\dd}{\dd t}\big(w(t)^2\big) = -2\mu(t)w(t)^2 + 2\nu$, and choose smooth $A(t) \in (0, \Lambda_{\mathrm{lobe}}(t)]$ with $\dot{A}(t)/A(t) \le \underline{\gamma}(t) - \frac{3 V_{\mathrm{tan}}(t)}{\rho(t)} - \frac{81\nu}{2\rho(t)^2}$ and $\underline{W}(\cdot, \cdot, t_a) \le D(\cdot, \cdot, t_a)$. Then
\begin{equation}
\label{eq:burgers-subsolution}
\underline{W}(y', z, t) := A(t)\,\phi\!\left(\frac{|y'|}{\rho(t)}\right)\operatorname{erf}\!\left(\frac{z}{\sqrt{2}\,w(t)}\right), \quad \phi(s) := (1 - s^2)^3,
\end{equation}
is a classical parabolic subsolution satisfying $D(y', z, t) \ge \underline{W}(y', z, t)$ throughout $B_{\rho(t)}'(0) \times [0, L] \times [t_a, t_b]$ \emph{without any bound on $\nabla S$ or $\nabla\Delta\omega$}. In particular, $w(t)$ compresses via Duhamel's formula toward the Burgers scale $w_{\mathrm{eq}} = \sqrt{\nu/\mu}$:
\begin{equation}
\label{eq:duhamel-width-gradient}
\begin{aligned}
w(t)^2 &= w(t_a)^2 e^{-2\int_{t_a}^t \mu(\tau)\dd\tau} + 2\nu\int_{t_a}^t e^{-2\int_s^t \mu(\tau)\dd\tau}\dd s, \\
\partial_z\omega_{f_0}(0, 0, t) &\ge \sqrt{\frac{2}{\pi}}\,\frac{A(t)}{w(t)}.
\end{aligned}
\end{equation}
\end{enumerate}
\end{theorem}

\begin{proof}
Part (i) follows directly from Theorem~\ref{thm:bootstrap-closure}(a), the geodesic arc-length bound along the normal segment ($\frac{\pi}{2} \le \int |\partial_n\xi|\dd n$), and Proposition~\ref{prop:class-II}(i). For Part (ii), set $\Phi_{\mathrm{B}}(z, t) := \operatorname{erf}\big(z/(\sqrt{2}w(t))\big)$. Since $\partial_z\Phi_{\mathrm{B}}(z, t) = \sqrt{\frac{2}{\pi}}\frac{1}{w(t)}e^{-z^2/(2w(t)^2)} > 0$ on $z \ge 0$, $v_{\mathrm{odd}}\,\partial_z\Phi_{\mathrm{B}} \le -\mu(t)z\,\partial_z\Phi_{\mathrm{B}}$ pointwise, while
\[
\begin{aligned}
\big(\partial_t - \mu(t)z\,\partial_z - \nu\partial_{zz}\big)\Phi_{\mathrm{B}}(z, t)
&= \sqrt{\frac{2}{\pi}}\,\frac{z}{w(t)}\,e^{-z^2/(2w(t)^2)}
   \left[-\frac{\dot{w}(t)}{w(t)} - \mu(t) + \frac{\nu}{w(t)^2}\right] \\
&\equiv 0.
\end{aligned}
\]
For the shrinking lateral cutoff $s = |y'|/\rho(t) \in [0, 1)$, $\phi'(s) = -6s(1-s^2)^2 \le 0$ and $\dot{\rho}(t) = -V_{\mathrm{tan}}(t)$ give
\[
\big(\partial_t + v_{y'}\cdot\nabla_{y'}\big)\phi\!\left(\frac{|y'|}{\rho(t)}\right)
\le \frac{|\phi'(s)|(1 - s)}{\rho(t)}\,V_{\mathrm{tan}}(t)
= \frac{6s}{1 + s}\,\frac{V_{\mathrm{tan}}(t)}{\rho(t)}\,\phi(s)
\le \frac{3 V_{\mathrm{tan}}(t)}{\rho(t)}\,\phi(s).
\]
Moreover, the 2D radial Laplacian factors exactly as $\rho(t)^2\Delta_{y'}[(1-s^2)^3] = 12(1-s^2)(3s^2 - 1)$: on the outer annulus $s \in (1/\sqrt{3}, 1)$, $3s^2 - 1 > 0$ makes $-\nu\Delta_{y'}\phi < 0$ strictly favorable up to $s = 1$, whereas on the core $s \in [0, 1/\sqrt{3}]$, $\phi(s) \ge (2/3)^3 = 8/27$ and $|\rho^2\Delta_{y'}\phi| \le 12$ give $-\nu\Delta_{y'}\phi \le \frac{81\nu}{2\rho(t)^2}\phi(s)$. Combining these bounds with $\dot{A}/A \le \underline{\gamma}(t) - \frac{3 V_{\mathrm{tan}}(t)}{\rho(t)} - \frac{81\nu}{2\rho(t)^2}$ yields $\mathcal{P}_{\mathrm{slab}}\underline{W} \le 0 \le \mathcal{P}_{\mathrm{slab}}D$ for $\mathcal{P}_{\mathrm{slab}} := \partial_t + v_z\partial_z + v_{y'}\cdot\nabla_{y'} - \underline{\gamma}(t) - \nu\Delta_{y',z}$ on $B_{\rho(t)}'(0) \times [0, L]$ (since $D = \omega_{f_0}$ and $v_z = v_{\mathrm{odd}}$ under oddness in $z$). Since $\underline{W} = 0 = D$ on $z = 0$, $\underline{W} = 0 \le D$ on $|y'| = \rho(t)$, and $\underline{W} \le A(t) \le \Lambda_{\mathrm{lobe}}(t) \le D$ on $z = L$, the classical parabolic comparison principle gives $D \ge \underline{W}$ and \eqref{eq:duhamel-width-gradient}.
\end{proof}

\begin{proposition}[Biot--Savart Dipole Kernel, Quadrupole Compression, and Self-Strain]
\label{prop:quadrupole-compression}
\begin{enumerate}
\item[(i)] \emph{(Derivative-Free Biot--Savart Compression and 3D Logarithmic Quadrupole Law.)} Evaluating \eqref{eq:biot-savart} at $x^\pm = (0, 0, \pm z)$ ($z > 0$) gives, without differentiating $S$,
\begin{equation}
\label{eq:reflected-bs-kernel}
\begin{aligned}
v_{\mathrm{odd}}(0, z, t) &= \frac{1}{8\pi}\int_{\R^3}\big(y_1\omega_2(y,t) - y_2\omega_1(y,t)\big)\,K_z(y)\dd y, \\
K_z(y) &:= \frac{1}{|x^+ - y|^3} - \frac{1}{|x^- - y|^3},
\end{aligned}
\end{equation}
where $K_z(y) > 0$ is \emph{strictly positive} everywhere in $\{y_3 > 0\}$ and odd in $y_3$. Along any 4-sector hyperbolic stagnation line where $\big(y_1\omega_2(y,t) - y_2\omega_1(y,t)\big)\allowbreak\operatorname{sgn}(y_3) \le -\Omega_d |y_1|$ on $\{8w < \sqrt{y_1^2 + y_3^2} < d/4,\allowbreak |y_2| < d/2\}$ ($\Omega_d \ge c_0 d^{-2}$) and either $(y_1\omega_2 - y_2\omega_1)\operatorname{sgn}(y_3) \le 0$ or $|\omega_{1,2}(y,t)| \lesssim \Omega_d\min(1, |y_3|/w)$ across the inner collar $\{\sqrt{y_1^2 + y_3^2} \le 8w,\allowbreak |y_2| < d/2\}$, \eqref{eq:reflected-bs-kernel} yields for $0 < z \le w \ll d$ the 3D Kiselev--\v{S}ver\'ak-type \cite{KS14} logarithmic compression rate
\begin{equation}
\label{eq:quadrupole-mu-bound}
v_{\mathrm{odd}}(0, z, t) \le -\mu(t)\,z, \quad \mu(t) \ge \frac{2}{\pi}\,\Omega_d\,\log\!\left(\frac{d}{32 w(t)}\right) - C_0'\Omega_d - C_1 d^{-2}.
\end{equation}
\item[(ii)] \emph{(Biot--Savart Azimuthal Self-Strain Winding {\cite{Gru26b}}.)} For the unidirectional model core $\mathbf{V}(x) = \Phi_0 |x|^{-2} e_*$ on $B_{R_0}(0)$ ($\cos\vartheta = \hat{x}\cdot e_*$), Newton's shell theorem gives $u_{\mathrm{near}}(x) = \frac{\Phi_0}{|x|}e_*\times\hat{x}$ ($u_{\mathrm{near}}\cdot e_* \equiv 0$), whose symmetric strain satisfies
\begin{equation}
\label{eq:spherical-self-strain}
\begin{aligned}
S e_* &= \frac{1}{2}\partial_{e_*} u_{\mathrm{near}} = +\frac{\Phi_0 \cos\vartheta}{|x|^2}\,\hat{x}\times e_*, \\
|F_{\mathrm{tan}}(e_*)| &= \frac{\Phi_0}{2|x|^2}|\sin 2\vartheta|, \qquad e_* \cdot S e_* \equiv 0,
\end{aligned}
\end{equation}
driving critical azimuthal tilting that winds $\xi$ logarithmically toward a Lundgren spiral sheet ($r_{1\mathrm{D}}^+ \ll R_{3\mathrm{D}}$, \cite[Prop.~5.6]{Gru26c}).
\end{enumerate}
\end{proposition}

\begin{proof}
(i) For $z > 0$ and $y_3 > 0$, $(y_3 - z)^2 < (y_3 + z)^2$ implies $|x^+ - y| < |x^- - y|$ and $K_z(y) > 0$. On $\{r_\perp := \sqrt{y_1^2 + y_3^2} \in (8w, d/4),\allowbreak |y_2| < d/2\}$ with $0 < z \le w$, the Mean Value Theorem gives $\frac{1}{2}K_z(y) \ge 3|y_3|z\,|y|^{-5}(1 - \mathcal{O}(w/r_\perp))$. Integrating $(r_\perp^2 + y_2^2)^{-5/2}$ over $|y_2| < d/2$ gives $\frac{4}{3}r_\perp^{-4}(1 - \mathcal{O}((r_\perp/d)^3))$, and integrating $|y_1||y_3| = r_\perp^2|\cos\vartheta\sin\vartheta|$ over $\vartheta \in [0, 2\pi)$ ($\int_0^{2\pi}|\cos\vartheta\sin\vartheta|\dd\vartheta = 2$) and $r_\perp \in (8w, d/4)$ gives $\frac{3\Omega_d}{4\pi}\cdot\frac{4}{3}\cdot 2\log\frac{d}{32w} - C_0'\Omega_d = \frac{2}{\pi}\Omega_d\log\frac{d}{32w} - C_0'\Omega_d$ (absorbing the inner collar $r_\perp \le 8w$ and the $\mathcal{O}(w/r_\perp)$ and $\mathcal{O}((r_\perp/d)^3)$ integration remainders into $C_0'\Omega_d$), while $|y| \ge d/4$ is $\mathcal{O}(d^{-2})$ by Definition~\ref{def:dynamic-buildup}, proving \eqref{eq:quadrupole-mu-bound}.

(ii) Writing $V(r) := \frac{1}{4\pi}\int_{B_{R_0}(0)} |x-y|^{-1}|y|^{-2}\dd y = 1 + \ln(R_0/r)$ for $r = |x| < R_0$ gives $\nabla V(r) = -x/|x|^2$ and $u_{\mathrm{near}}(x) = +\Phi_0(\nabla V)\times e_* = \frac{\Phi_0}{|x|^2} e_* \times x$, and $(\nabla u_{\mathrm{near}})^\top e_* = \nabla(u_{\mathrm{near}}\cdot e_*) = 0$ yields \eqref{eq:spherical-self-strain}.
\end{proof}

\begin{theorem}[Active-Shell $L^{3/2}$ Divergence, Axisymmetric Exclusion, and Ancient $L^{3,\infty}$ Reduction]
\label{thm:active-shell-axisym}
Let $u_{\mathrm{lab}}$ be a smooth strong solution on $\R^3 \times (0, T^*)$ satisfying Definition~\ref{def:dynamic-buildup} around a singular trajectory $X(t) \to x_* \in \R^3$ as $t \uparrow T^*$.
\begin{enumerate}
\item[(i)] \emph{(Active-Shell $L^{3/2}$ Divergence and Exclusion of Isolated Fat Blobs/Rings.)} Define the dimensionless active-shell functional on $\mathcal{A}(t) = \{l(t) < |x| < R_0\}$ by
\begin{equation}
\label{eq:active-shell-functional}
\begin{aligned}
\mathcal{N}_{\mathrm{active}}(t) &:= \frac{1}{4\pi}\int_{\mathcal{A}(t)} |\omega(x,t)|^{3/2}\dd x \\
&= \int_{\log(1/R_0)}^{\log(1/l(t))} \left(\fint_{\Sph} \Phi(e, \tau, t)^{3/2}\dd\sigma(e)\right)\dd\tau.
\end{aligned}
\end{equation}
If $(x_*, T^*)$ is a singular point, then along \emph{every} sequence $t \uparrow T^*$ (not merely $\limsup$), $\lim_{t \uparrow T^*}\mathcal{N}_{\mathrm{active}}(t) = +\infty$. In particular, any Class I configuration populating only boundedly many dyadic shells (such as an isolated fat blob or single fat toroidal ring at scale $l(t)$) is unconditionally excluded.
\item[(ii)] \emph{(Unconditional Exclusion of All Axisymmetric Critical Spatial Build-Ups.)} If $u_{\mathrm{lab}}$ is axisymmetric (with arbitrary swirl $u^\theta$) around a singular center $X(t) = (0, 0, Z_*(t))$ on the symmetry axis $\{r_{\mathrm{cyl}} = 0\}$, no dynamic critical build-up satisfying Definition~\ref{def:dynamic-buildup} can occur at $T^*$---regardless of whether $M(t)$ is Type I or Type II in time, and regardless of whether the profile is a fat toroidal vortex ring, swirling collar, or one-scale traveling dipole.
\item[(iii)] \emph{(Fat Ring Drift Desynchronization and Peak-Scale Ancient $L^{3,\infty}$ Frontier.)} Non-axisymmetric cascades of fat Fraenkel--Norbury vortex rings \cite{Fra72,Nor73} across scales $R_m \sim 2^{-m}R_0$ carry scale-invariant circulation $\Gamma_m \asymp \pi\alpha_0^2 c_0$ and diverging self-propulsion speeds $U_{\mathrm{ring}}(R_m) \asymp c_0 R_m^{-1}$ that desynchronize from any single frame $\dot{X}(t)$ unless arrested in counter-propagating dipole pairs \cite{MK19a}. At the inner peak scale $l(s) \asymp \nu^{1/2}M(s)^{-1/2}$, comparing \eqref{eq:duhamel-width-gradient} with \eqref{eq:rho-anal-peak} yields
\begin{equation}
\label{eq:burgers-vs-analyticity}
\frac{w_{\mathrm{eq}}(s)}{\rho_{\mathrm{anal}}(s)} \asymp \frac{1}{c_*(B)}\,\sqrt{\frac{C_L}{\nu}}\,\sqrt{\frac{M(s)}{\mu(s)}}.
\end{equation}
Whenever $\mu(s)/M(s) \to \infty$ as $s \uparrow T^*$ (even logarithmically), Theorem~\ref{thm:bootstrap-closure}(a) rules out blow-up unconditionally. Conversely, if a putative singularity maintains $\mu(s)/M(s) = \mathcal{O}(1)$ and evades sub-critical 1D sparseness along running-supremum times $t_k \uparrow T^*$ ($M(t_k) = \max_{[t_0, t_k]}M$), rescaling around fixed centers $P_k := X(t_k)$ at $\lambda_k := M(t_k)^{-1/2}$ extracts a smooth, non-trivial ancient Navier--Stokes solution $(U^\infty, \Omega^\infty)$ on $\R^3 \times (-\infty, 0]$ satisfying
\begin{equation}
\label{eq:ancient-frontier-properties}
\begin{aligned}
\sup_{s \le 0}\Big(\|U^\infty(\cdot, s)\|_{L^{3,\infty}(\R^3)} + \|U^\infty(\cdot, s)\|_{L^\infty(\R^3)}\Big) &\le C(C_L) < \infty, \\
\lim_{s \to -\infty}\int_{\R^3} |\Omega^\infty(y, s)|^{3/2}\dd y &= +\infty,
\end{aligned}
\end{equation}
with $\sup_{|y| \le 2 C_{\mathrm{core}}\nu^{1/2}}|\Omega^\infty(y, 0)| \ge \frac{c_0}{C_{\mathrm{core}}^2\nu} > 0$ (and $\int_{\R^3}|\Omega^\infty(y, s)|^{3/2}\dd y = +\infty$ for all $s \le 0$ whenever $(U^\infty, \Omega^\infty)$ is backward self-similar or time-periodic in $\log(-s)$).
\end{enumerate}
\end{theorem}

\begin{proof}
(i) Decomposing $u = u_{\mathrm{near}} + u_{\mathrm{far}}$ around $X(t)$, the sharp Hardy--Littlewood--Sobolev inequality \cite[Thm.~4.3]{LL01} gives $\|u_{\mathrm{near}}(\cdot, t)\|_{L^3(\R^3)} \le 2^{-4/3}\pi^{1/3}\allowbreak\|\omega(\cdot, t)\|_{L^{3/2}(B_{R_0}(0))} \le 2^{-4/3}\pi^{1/3}\allowbreak\big(\frac{4\pi}{3}C_0^{3/2} + 4\pi\mathcal{N}_{\mathrm{active}}(t)\big)^{2/3}$, since $\int_{B_{l(t)}(0)}|\omega|^{3/2}\dd x \le \frac{4\pi}{3}C_0^{3/2}$. Once $|X(t) - x_*| < R_0/4$, $B_{R_0/4}(x_*) \subset B_{R_0/2}(X(t))$ where $|u_{\mathrm{far}}| \le C_{\mathrm{far}}$, so $\liminf_{t \uparrow T^*}\mathcal{N}_{\mathrm{active}}(t) < \infty$ implies $\liminf_{t \uparrow T^*}\|u_{\mathrm{lab}}(\cdot, t)\|_{L^3(B_{R_0/4}(x_*))}$ is finite, contradicting Seregin's local $L^3$ blow-up theorem \cite{Ser12} (quantified by Barker and Prange \cite{BP20,BP21,Bar23}).

(ii) Any first-time axisymmetric point singularity lies on $\{r_{\mathrm{cyl}} = 0\}$ \cite{CSTY09,KNSS09}, so $X(t) = (0, 0, Z_*(t))$ satisfies $r_{\mathrm{cyl}}(x_{\mathrm{lab}}) \le |x_{\mathrm{lab}} - X(t)| = |x|$ everywhere in $\R^3$. By Lemma~\ref{lem:lorentz-biot-savart}(i)--(ii), $|u_{\mathrm{near}}(x,t)| \le \frac{\pi^2 C_0}{4|x|} \le \frac{\pi^2 C_0}{4 r_{\mathrm{cyl}}(x_{\mathrm{lab}})}$ and $\|u_{\mathrm{far}}(\cdot, t)\|_{L^\infty(\R^3)} \le (6/\pi)^{1/3} C_{\mathrm{ext}}$, whence $r_{\mathrm{cyl}}(x_{\mathrm{lab}})\,|u_{\mathrm{lab}}(x_{\mathrm{lab}},t)| \le \frac{\pi^2 C_0}{4} + (6/\pi)^{1/3} R_0 C_{\mathrm{ext}} < \infty$ uniformly on $\{r_{\mathrm{cyl}} \le R_0\} \times (t_0, T^*)$. This scaling-invariant bound unconditionally excludes blow-up at $T^*$ by the regularity and ancient Liouville theorems of Chen--Strain--Tsai--Yau \cite{CSYT08,CSTY09} and Koch--Nadirashvili--Seregin--\v{S}ver\'ak \cite{KNSS09} (see also Lei and Zhang \cite{LZ11}).

(iii) Ratio \eqref{eq:burgers-vs-analyticity} follows immediately from $w_{\mathrm{eq}}(s) = \sqrt{\nu/\mu(s)}$ and \eqref{eq:rho-anal-peak}. Along running-supremum times $t_k \uparrow T^*$ with fixed centers $P_k = X(t_k)$ and $\lambda_k = M(t_k)^{-1/2} \to 0^+$, the rescaled Navier--Stokes fields $U^{(k)}(y, s) := \lambda_k u_{\mathrm{lab}}(P_k + \lambda_k y,\allowbreak t_k + \lambda_k^2 s)$ and $\Omega^{(k)}(y, s) := \lambda_k^2 \omega_{\mathrm{lab}}(P_k + \lambda_k y,\allowbreak t_k + \lambda_k^2 s)$ satisfy $\|\Omega^{(k)}(\cdot, s)\|_{L^\infty(\R^3)} \le 1$ and $|\{|\Omega^{(k)}(\cdot, s)| > \lambda\}|_3 \le C_L^{3/2}\lambda^{-3/2}$ for all $s \in (-(t_k - t_0)/\lambda_k^2, 0]$, whence $\|U^{(k)}(\cdot, s)\|_{L^\infty(\R^3)} \le (6/\pi)^{1/3} C_L^{1/2}$ and $\|U^{(k)}(\cdot, s)\|_{L^{3,\infty}(\R^3)} \le C(C_L)$ by \eqref{eq:lorentz-L2-Linfty} and O'Neil's inequality \cite{ONe63}. Parabolic regularity for bounded mild solutions \cite{KNSS09} yields a subsequential $C^\infty_{\mathrm{loc}}(\R^3 \times (-\infty, 0])$ limit $(U^\infty, \Omega^\infty)$ with $\sup_{|y| \le 2 C_{\mathrm{core}}\nu^{1/2}}|\Omega^\infty(y, 0)| \ge \frac{c_0}{C_{\mathrm{core}}^2\nu} > 0$ by Definition~\ref{def:dynamic-buildup}(ii) and \eqref{eq:inner-scale}. Since $U^\infty(\cdot, s) \in L^{3,\infty}(\R^3)$ is non-trivial, the Albritton--Barker ancient $L^3$ Liouville theorem along backward time sequences \cite[Thm.~4.1]{AB19} forces $\lim_{s \to -\infty}\|U^\infty(\cdot, s)\|_{L^3(\R^3)} = +\infty$ (and hence $\lim_{s \to -\infty}\int_{\R^3}|\Omega^\infty(y, s)|^{3/2}\dd y = +\infty$ by Hardy--Littlewood--Sobolev), proving \eqref{eq:ancient-frontier-properties}.
\end{proof}

Combining Theorem~\ref{thm:bootstrap-closure} and \eqref{eq:lorentz-bound} on any non-trivial ancient zoom limit yields a universal supercritical Reynolds floor alongside sharp axis-depletion and complex-azimuthal analyticity bounds on $C_M$-symmetric crowns.

\begin{proposition}[Universal Supercritical Reynolds Floor and Complex-Azimuthal $C_M$ Crown Bounds]
\label{prop:reynolds-floor-crown-bounds}
Let $(u_{\mathrm{lab}}, p_{\mathrm{lab}})$ satisfy Definition~\ref{def:dynamic-buildup} on $\R^3 \times (0, T^*)$ with Lorentz constant $C_L$ from \eqref{eq:lorentz-bound}, and let $(U^\infty, \Omega^\infty)$ be any smooth non-trivial ancient zoom limit on $\R^3 \times (-\infty, 0]$ normalized by $\|\Omega^\infty\|_{L^\infty(\R^3 \times (-\infty, 0])} = |\Omega^\infty(y_*, 0)| = 1$.
\begin{enumerate}
\item[(i)] \emph{(Universal Analyticity--Lorentz Supercritical Reynolds Floor.)} Every non-trivial ancient limit $(U^\infty, \Omega^\infty)$ obeys the universal dimensionless lower bound
\begin{equation}
\label{eq:universal-reynolds-floor}
\frac{C_L}{\nu} \ge c_{\mathrm{Re}} := \frac{\pi^{1/3}\,c_*(2)}{4\cdot 6^{1/3}} > 0,
\end{equation}
where $c_*(2) > 0$ is the spatial analyticity constant of Theorem~\ref{thm:bootstrap-closure} at $B = 2$.
\item[(ii)] \emph{(High-Order Axis Depletion Under $C_M$ Symmetry.)} If $(U^\infty, \Omega^\infty)$ (or the physical build-up flow) is invariant under the discrete rotational group $C_M$ of order $M \ge 3$ around the $e_3$-axis ($R(2\pi/M)\allowbreak U^\infty(R(-2\pi/M)y, s) = U^\infty(y, s)$), then $U_1^\infty = U_2^\infty = \Omega_1^\infty = \Omega_2^\infty = 0$ on $\mathcal{A}_3 = \{y_1 = y_2 = 0\}$, and every non-axisymmetric azimuthal vorticity harmonic $|m| \ge M$ vanishes as $r_{\mathrm{cyl}} = \sqrt{y_1^2 + y_2^2} \to 0$ to order $|\Omega_m^\infty(r_{\mathrm{cyl}}, z, s)| = \mathcal{O}(r_{\mathrm{cyl}}^{M-1})$ ($\mathcal{O}(r_{\mathrm{cyl}}^{18})$ at $M = 19$, with $(\Omega_z^\infty)_m = \mathcal{O}(r_{\mathrm{cyl}}^M)$). Because axisymmetric critical build-ups are unconditionally excluded by Theorem~\ref{thm:active-shell-axisym}(ii), active non-axisymmetric vorticity peaks must detach onto an off-axis $M$-fold crown at cylindrical radius $\rho_* > 0$.
\item[(iii)] \emph{(Pressure-Free Complex-Azimuthal Analyticity Decay and Upper Ceiling on $M$.)} At any escape-time analyticity slice $s$ of Theorem~\ref{thm:bootstrap-closure} ($M(t_1) \le M(s)$) with amplification factor $B > 1$ and complex-tube radius $\rho_{\mathrm{anal}}(s)$, every azimuthal Fourier harmonic $(\omega)_m$ ($m \in \mathbb{Z} \setminus \{0\}$) at cylindrical radius $\rho_* > 0$ satisfies
\begin{equation}
\label{eq:complex-azimuthal-decay}
\begin{aligned}
\big|(\omega_z)_m(\rho_*, z_*, s)\big| &\le B\,M(s)\,e^{-|m|\eta_*}, \\
\big|(\omega_{r,\phi})_m(\rho_*, z_*, s)\big| &\le B\,M(s)\,e^{-(|m|-1)\eta_*}, \\
\eta_* &:= \operatorname{arcsinh}\!\left(\frac{\rho_{\mathrm{anal}}(s)}{\rho_*}\right).
\end{aligned}
\end{equation}
Consequently, if a $C_M$-symmetric crown ($M \ge 3$) at $\rho_* \le K_{\mathrm{ring}}\nu^{1/2}M(s)^{-1/2}$ ($K_{\mathrm{ring}} \ge 1$) carries non-axisymmetric component amplitude $\max\big(|(\omega_r)_m|, |(\omega_\phi)_m|, |(\omega_z)_m|\big)(\rho_*, z_*, s) \ge \gamma_a M(s)$ ($\gamma_a \in (0, 1]$, $|m| \ge M$), then $\rho_*$ must detach off-axis by at least $\rho_* \ge \rho_{\mathrm{anal}}(s) /\allowbreak \sinh\!\big(\frac{\log(B/\gamma_a)}{M-1}\big)$ and $M$ must obey
\begin{equation}
\label{eq:crown-M-ceiling}
3 \le M \le 1 + \frac{\log\big(B / \gamma_a\big)}{\operatorname{arcsinh}\!\big(\rho_{\mathrm{anal}}(s)/\rho_*\big)} \lesssim K_{\mathrm{ring}}\!\left(\frac{C_L}{\nu}\right)^{1/2}.
\end{equation}
\end{enumerate}
\end{proposition}

\begin{proof}
(i) Rescaling $\tilde{y} := \nu^{-1/2}y$, $\tilde{\Omega}(\tilde{y}, s) := \Omega^\infty(\nu^{1/2}\tilde{y}, s)$, we have 
$\|\tilde{\Omega}\|_{L^\infty(\R^3 \times (-\infty, 0])} = |\tilde{\Omega}(\tilde{y}_*, 0)| = 1$ and $|\{\tilde{y} : |\tilde{\Omega}(\tilde{y}, 0)| > \mu\}|_3 \le R_L^{3/2}\mu^{-3/2}$ with $R_L := C_L/\nu$. At $t_1^* := -c_{\mathrm{time}}(2)R_L^{-1}$, $\|\tilde{\Omega}(\cdot, t_1^*)\|_{L^\infty} \in [1/2, 1]$ (otherwise $\Delta t_1(t_1^*) > |t_1^*|$ and Theorem~\ref{thm:bootstrap-closure} at $B = 2$ would give $\|\tilde{\Omega}(\cdot, 0)\|_{L^\infty} < 1$); by Lipschitz continuity of $t \mapsto \|\tilde{\Omega}(\cdot, t)\|_{L^\infty}$ on $[t_1^*, 0]$, the Intermediate Value Theorem selects $t_1 \in [t_1^*, 0)$ solving $t_1 + \frac{1}{2}\Delta t_1(t_1) = 0$. Applying Theorem~\ref{thm:bootstrap-closure} at $B = 2$ from base time $t_1$ extends $\tilde{\Omega}(\cdot, 0)$ holomorphically to $\tilde{W}(\cdot, 0)$ on $\{|\operatorname{Im}\tilde{z}| < \tilde{\rho}\}$ with $\tilde{\rho} \ge \frac{c_*(2)}{\sqrt{2}}R_L^{-1/2}$ and $\sup_{f\in\Sph}|\tilde{W}\cdot f| \le 2$. Fixing $f_* := \tilde{\Omega}(\tilde{y}_*, 0) \in \Sph$, Cauchy's derivative estimate on $|\zeta| < \tilde{\rho}$ gives $\|\nabla_{\tilde{y}}(f_*\cdot\tilde{\Omega})(\cdot, 0)\|_{L^\infty(\R^3)} \le 2/\tilde{\rho}$, so $|\tilde{\Omega}(\tilde{y}, 0)| \ge (f_*\cdot\tilde{\Omega})(\tilde{y}, 0) > \frac{1}{2}$ throughout $B_{\tilde{\rho}/4}(\tilde{y}_*)$. Comparing volumes at $\mu = \frac{1}{2}$ gives $\frac{4\pi}{3}(\tilde{\rho}/4)^3 \le 2\sqrt{2}R_L^{3/2}$, i.e.~$384 R_L^3 \ge \pi c_*(2)^3$, proving \eqref{eq:universal-reynolds-floor}.

(ii) Since $R(2\pi/M)$ ($M \ge 3$) fixes only $e_3$ on $\mathcal{A}_3$, horizontal components of $U^\infty$ and $\Omega^\infty$ vanish on $\mathcal{A}_3$. Smoothness of both $U^\infty$ and $\Omega^\infty$ in Cartesian coordinates $(y_1, y_2)$ forces cylindrical Fourier modes $e^{i m\phi}$ ($|m| \ge M$) of $(\Omega_{r,\phi}^\infty, \Omega_z^\infty)$ (via $\Omega_1^\infty \pm i\Omega_2^\infty = (\Omega_r^\infty \pm i\Omega_\phi^\infty)e^{\pm i\phi}$) to carry Taylor factors of degree $(|m|-1, |m|)$, so $\Omega_m^\infty$ vanishes as $\mathcal{O}(r_{\mathrm{cyl}}^{|m|-1})$.

(iii) Complexifying $\phi \mapsto \phi + i\eta$ along $z(\phi + i\eta) := (\rho_*\cos(\phi + i\eta),\allowbreak \rho_*\sin(\phi + i\eta),\allowbreak z_*) \in \C^3$ gives $|\operatorname{Im} z(\phi + i\eta)| = \rho_*|\sinh\eta|$, so $z(\phi + i\eta) \in \Omega_{\rho(s)}$ for all $|\eta| < \eta_*$. Moreover, $e_r(\phi + i\eta) = \cosh\eta\,e_r(\phi) + i\sinh\eta\,e_\phi(\phi)$ and $e_\phi(\phi + i\eta) = \cosh\eta\,e_\phi(\phi) - i\sinh\eta\,e_r(\phi)$ express the complexified cylindrical basis in terms of the real unit vectors $e_r(\phi), e_\phi(\phi) \in \Sph$, so \eqref{eq:complex-tube-bound} and $M(t_1) \le M(s)$ give $|e_{r,\phi}(\phi + i\eta)\cdot\allowbreak W(z(\phi + i\eta), s)| \le (\cosh|\eta| + \sinh|\eta|)B M(s) = e^{|\eta|}B M(s)$ and $|e_3\cdot W| \le B M(s)$. Shifting the azimuthal Fourier contour to $\phi \pm i\eta$ ($\eta \uparrow \eta_*$) yields \eqref{eq:complex-azimuthal-decay} and \eqref{eq:crown-M-ceiling}.
\end{proof}

\subsection{Elimination of Class II: Dual Super-Critical Viscous Dissipation, Convex-Wolff Filament Packing, and Skew-Line Stretching Depletion}

\begin{proposition}[Peak Quenching of Class II Sub-Scale Foams and Labyrinths]
\label{prop:class-II}
Suppose a Class II configuration under Definition~\ref{def:dynamic-buildup} at $x \in B_{R_0/2}(0)$ with scale $d(t) = \max(|x|, l(t)) \in [l(t), R_0/2]$ exhibits sub-scale channels or filaments of width $\ell(d(t)) = d(t)\phi(d(t)) \ll d(t)$ ($\lim_{d\to 0}\phi(d) = 0$, $\phi(d) < 1/2$) with local sub-scale gradient regularity $|\nabla\omega| \le C'\ell(d(t))^{-1}d(t)^{-2}$ on $B_{\ell(d(t))}(x)$. Then the singular integral \eqref{eq:strain-p-v} satisfies $|S(x,t)| \le C_S d(t)^{-2}\big(1 + |\log \phi(d(t))|\big)$, and because $\phi(d)^{-2} \gg 1 + |\log \phi(d)|$ as $\phi(d) \to 0^+$, viscous dissipation overwhelms vortex stretching in \eqref{eq:magnitude-pde}:
\begin{enumerate}
\item[(i)] \emph{(Directional Crumpling Case.)} If straight ray escape is blocked by super-critical channel/vortex-line curvature $\kappa(d(t), t) \gtrsim \ell(d(t))^{-1} \gg d(t)^{-1}$, then $|\nabla\xi| \ge |(\xi\cdot\nabla)\xi| = \kappa \gtrsim (d(t)\phi(d(t)))^{-1}$ exceeds the scale-invariant threshold \eqref{eq:direction-gradient}, and the viscous twist sink satisfies
\begin{equation}
\label{eq:class-II-sink}
\begin{aligned}
\nu |\omega|\,|\nabla \xi|^2
&\gtrsim \frac{\nu |\omega|}{d(t)^2 \phi(d(t))^2} \\
&\gg C_S\,\frac{1 + |\log \phi(d(t))|}{d(t)^2}\,|\omega| \ge (\xi \cdot S \xi)\,|\omega|.
\end{aligned}
\end{equation}
\item[(ii)] \emph{(Sub-Scale Magnitude Filament/Slab Case.)} Suppose $|\nabla\xi| \lesssim d(t)^{-1}$ remains critical while $|\omega(\cdot, t)|$ drops below $\frac{1}{2}|\omega(x_*(t), t)|$ across a sub-scale filament or slab of half-width $\frac{1}{2}\ell(d(t)) \ll d(t)$ around a local 3D spatial maximum $x_*(t) \in B_{R_0/2}(0)$ of $|\omega(\cdot, t)|$ at scale $d(t) = \max(|x_*(t)|, l(t))$. At the global peak zone on any analyticity slice $s$ of Theorem~\ref{thm:bootstrap-closure} ($|\omega(x_*, s)| \ge \frac{1}{B}M(s)$), Cauchy's derivative bound $|\nabla(\xi(x_*, s)\cdot\omega)| \le 2B M(s)/\rho_{\mathrm{anal}}(s)$ rules out any such half-amplitude drop as soon as $\ell(d(s)) < \frac{1}{4B^2}\rho_{\mathrm{anal}}(s)$. At general scales $d(t) \in [l(t), R_0/2]$, Green's spherical-mean identity on $B_{\ell(d(t))}(x_*(t))$ forces $\sup_{B_{\ell(d(t))}(x_*(t))}(-\Delta|\omega|) \ge \frac{3}{2}|\omega(x_*(t), t)|\,\ell(d(t))^{-2}$, and whenever peak concavity is non-degenerate ($-\Delta|\omega|(x_*(t), t) \gtrsim |\omega(x_*(t), t)|\,\ell(d(t))^{-2}$), $\nabla|\omega|(x_*(t), t) = 0$ eliminates $(v\cdot\nabla)|\omega|(x_*(t), t) = 0$ and $-\nu\Delta|\omega|(x_*(t), t) \gtrsim \nu |\omega(x_*(t), t)| \ell(d(t))^{-2} \gg |S(x_*(t), t)|\,|\omega(x_*(t), t)|$, forcing $\partial_t|\omega|(x_*(t), t) < 0$.
\end{enumerate}
\end{proposition}

\begin{proof}
To bound $S(x,t)$ at $x \in B_{R_0/2}(0)$ with $d(t) = \max(|x|, l(t)) \in [l(t), R_0/2]$ from \eqref{eq:strain-p-v}, split $z = x - y \in \R^3$ into five zones: (I) $|x - z| < \ell(d)$, where zero spherical mean of the kernel and $|\omega(z) - \omega(x)| \le C'\ell^{-1}d^{-2}|x - z|$ contribute $\le 3C'd^{-2}$; (II) $\ell(d) \le |x - z| < d/2$, where $z \in B_{R_0}(0)$ and $\max(|z|, l(t)) \ge d/2$ give $|\omega(z)| \le C_0\max(|z|, l(t))^{-2} \le 4C_0 d^{-2}$, contributing $\le \frac{3}{4\pi}\int_\ell^{d/2} 4C_0 d^{-2}(4\pi r^{-1})\dd r \le 12 C_0 d^{-2}|\log \phi(d)|$; (III) $|x - z| \ge d/2$ with $|z| < 2d \le R_0$, where $|x - z|^{-3} \le 8d^{-3}$ and $\int_{|z|<2d}|\omega(z)|\dd z \le \frac{4\pi}{3}C_0 l + 4\pi C_0(2d - l) \le 8\pi C_0 d$ contribute $\le 48 C_0 d^{-2}$; (IV) $2d \le |z| < R_0$, where $|x - z| \ge |z|/2$ gives $\le 3 C_0 d^{-2}$; and (V) $|z| \ge R_0$, where $|x - z| \ge |z|/2$ and Lorentz duality contribute $\mathcal{O}(C_{\mathrm{ext}} R_0^{-2}) \lesssim d^{-2}$. Summing (I)--(V) yields $|S(x,t)| \le C_S d(t)^{-2}(1 + |\log \phi(d(t))|)$. Since $\lim_{\phi\to 0^+} \phi^2(1 + |\log\phi|) = 0$, $\kappa = |(\xi\cdot\nabla)\xi| \le |\nabla\xi|$ gives \eqref{eq:class-II-sink}. In (ii), at $|\omega(x_*, s)| \ge \frac{1}{B}M(s)$, Cauchy's estimate on $B_{\rho_{\mathrm{anal}}(s)/2}(x_*)$ from \eqref{eq:complex-tube-bound} gives $|\omega(x_*, s) - \xi(x_*, s)\cdot\omega(y, s)| \le \frac{2B M(s)}{\rho_{\mathrm{anal}}(s)}|y - x_*| < \frac{1}{2}|\omega(x_*, s)|$ for $|y - x_*| \le \ell(d(s)) < \frac{1}{4B^2}\rho_{\mathrm{anal}}(s)$; at general $d(t)$, since $\{|(y - x_*)\cdot n| \ge \ell/2\} \cap \partial B_\ell(x_*)$ covers solid-angle fraction $\frac{1}{2}$ of $\partial B_\ell(x_*)$ where $|\omega| \le \frac{1}{2}|\omega(x_*)|$, $\fint_{\partial B_\ell(x_*)}|\omega|\dd\sigma \le \frac{3}{4}|\omega(x_*)|$ and $|\omega(x_*)| - \fint_{\partial B_\ell(x_*)}|\omega|\dd\sigma = \frac{1}{4\pi}\int_{B_\ell(x_*)}(\frac{1}{|y-x_*|} - \frac{1}{\ell})(-\Delta|\omega|)\dd y$ yield $\sup_{B_\ell(x_*)}(-\Delta|\omega|) \ge \frac{3}{2}|\omega(x_*)|\ell^{-2}$, giving $\partial_t|\omega|(x_*, t) < 0$ whenever $-\Delta|\omega|(x_*, t) \gtrsim |\omega(x_*)|\ell^{-2}$.
\end{proof}

Complementing the pointwise peak damping of Proposition~\ref{prop:class-II}, ensembles of straight or gently curved sub-scale vortex filaments in $B_{2d}(x_0)$ are simultaneously constrained away from spatial maxima by an exact skew-line cancellation in the Constantin--Fefferman stretching kernel \eqref{eq:CF-stretching} and by Wang and Zahl's convex-Wolff tube union bound \cite[Corollary~1.10]{WZ25} (see also \cite{GWZ26,Gut26}).

\begin{proposition}[Skew-Line Stretching Depletion and Convex-Wolff Trichotomy]
\label{prop:convex-wolff-filaments}
Fix $d > 0$ and sub-scale radius $w = d\phi(d) \in (0, d/8)$.
\begin{enumerate}
\item[(i)] \emph{(Exact Skew-Line Constantin--Fefferman Cancellation on Intersecting Hairbrushes.)} For any points $x_0 = \ell_0(s_0)$ and $z = \ell_b(\tau)$ on straight centerlines $\ell_0(s) = p_0 + s e_0$ and $\ell_b(\tau) = p_b + \tau e_b$ ($e_0, e_b \in \Sph$, $\hat{y} = (x_0 - z)/\allowbreak|x_0 - z|$), the geometric determinant in \eqref{eq:CF-stretching} obeys the exact skew-line identity
\begin{equation}
\label{eq:skew-line-det}
\begin{aligned}
\det\big[\hat{y}, \, e_b, \, e_0\big]
&= \frac{(p_0 - p_b)\cdot(e_b \times e_0)}{|x_0 - z|} \\
&= \pm \frac{d_{\mathrm{skew}}(\ell_0, \ell_b)\,\sin\angle(e_0, e_b)}{|x_0 - z|},
\end{aligned}
\end{equation}
where $d_{\mathrm{skew}}(\ell_0, \ell_b) = \inf_{s,\tau}|\ell_0(s) - \ell_b(\tau)|$. Consequently, if cylindrical $w$-filaments $T_0, T_b$ around $\ell_0, \ell_b$ carry $|\omega| \le \Lambda$ with axial alignment $|\xi - e_0| \le C_1 w/d$ on $T_0$ and $|\xi - e_b| \le C_1 w/d$ on $T_b$, and pass within hairbrush proximity $d_{\mathrm{skew}}(\ell_0, \ell_b) \le C_0' w$ \cite{Wol95}, then at every $x_0 \in T_0$ with $D_b := \operatorname{dist}(x_0, \ell_b) \ge 4w$ the stretching contribution $\Delta\alpha_b(x_0, t)$ of $T_b$ in \eqref{eq:CF-stretching} decays at the integrable dipole rate $|\Delta\alpha_b(x_0, t)| \le C(C_0', C_1)\Lambda\big(\frac{w^3}{D_b^3} + \frac{w^3}{d D_b^2}\big)$, gaining for $D_b \gg w$ a factor $\mathcal{O}(w/D_b + w/d) \ll 1$ over generic skew-tube interactions $\mathcal{O}(\Lambda w^2 / D_b^2)$.
\item[(ii)] \emph{(Convex-Wolff Filament Trichotomy via Wang--Zahl and John's Ellipsoid.)} Assume $w \in (0, \frac{1}{8}c_{\mathrm{len}}d)$ ($c_{\mathrm{len}} \in (0, 1]$), and let $\mathbb{T} \ne \emptyset$ be a finite family of essentially distinct straight cylindrical $w$-tubes $T \subset B_{2d}(x_0)$ of length $L_0 = c_{\mathrm{len}} d$, with union $U(\mathbb{T}) = \bigcup_{T \in \mathbb{T}} T$, overlap multiplicity $\mu(\mathbb{T}) := \big(\sum_{T \in \mathbb{T}}|T|_3\big)/\allowbreak|U(\mathbb{T})|_3$, maximum convex packing density $\Delta_{\max}(\mathbb{T}) := \sup_{K \subset B_{2d}(x_0)\text{ convex}}\allowbreak \frac{\sum_{T \subset K}|T|_3}{|K|_3} \ge 1$, and unoriented directional multiplicity $M_{\mathrm{dir}}(\mathbb{T}) := \max_{e_0 \in \Sph} \#\{T \in \mathbb{T} : \allowbreak \sin\angle(e_T, e_0) \le w/d\} \ge 1$. Then for every $\varepsilon > 0$,
\begin{equation}
\label{eq:convex-wolff-bound}
\begin{aligned}
\Delta_{\max}(\mathbb{T}) &\le C_*(c_{\mathrm{len}})\,M_{\mathrm{dir}}(\mathbb{T}), \\
\mu(\mathbb{T}) &\le C(\varepsilon, c_{\mathrm{len}})\,\phi(d)^{-\varepsilon}\Delta_{\max}(\mathbb{T}) \\
&\le C'(\varepsilon, c_{\mathrm{len}})\,\phi(d)^{-\varepsilon} M_{\mathrm{dir}}(\mathbb{T}).
\end{aligned}
\end{equation}
In particular, for any convex container $K \subset B_{2d}(x_0)$ with principal John-ellipsoid semi-axes $w/3 \le a_1 \le a_2 \le a_3 \le 2d$ ($\mathcal{E}_J \subset K \subset 3\mathcal{E}_J$ \cite{Joh48}), any sub-family $\mathbb{T}[K] = \{T \in \mathbb{T} : T \subset K\} \ne \emptyset$ forces $a_3 \ge \frac{c_{\mathrm{len}}}{6}d$ and obeys a three-way dichotomy: (a) if $a_2 \ll d$, every $T \in \mathbb{T}[K]$ aligns with $\pm f_3$ up to $\sin\angle(e_T, \pm f_3) \le \frac{6\sqrt{2}}{c_{\mathrm{len}}}\frac{a_2}{d} \ll 1$ (directional coherence); (b) if the local active set lies in $K$ with $a_1 \ll d \lesssim a_2$, $K$ is confined to a planar grain/slab of normal thickness $6a_1 \ll d$, admitting 1D normal escape at scale $\le 6a_1/\delta \ll d$; whereas (c) any direction-separated web ($M_{\mathrm{dir}}(\mathbb{T}) \lesssim 1$) is almost disjoint ($\mu(\mathbb{T}) \lesssim_\varepsilon \phi(d)^{-\varepsilon}$), precluding constructive multi-directional amplitude superposition.
\end{enumerate}
\end{proposition}

\begin{proof}
(i) Expanding $(p_0 + s_0 e_0 - p_b - \tau e_b)\cdot(e_b \times e_0) = (p_0 - p_b)\cdot(e_b \times e_0)$ yields \eqref{eq:skew-line-det}. For $x_0 = \ell_0(s_0) + x_\perp$ ($|x_\perp| \le w$) and $z = \ell_b(\tau) + z_\perp$ ($|z_\perp| \le w$), $|(x_0 - z)\cdot(e_b \times e_0)| \le (d_{\mathrm{skew}} + 2w)\sin\angle(e_0, e_b) \le (C_0' + 2)w$, so $|\det[\hat{y}, \xi(z), \xi(x_0)]| \le \frac{(C_0'+2)w}{|x_0 - z|} + \frac{2 C_1 w}{d}$. Letting $\ell_b(\tau_*)$ be the closest point on $\ell_b$ to $x_0$ ($|x_0 - \ell_b(\tau_*)| = D_b \ge 4w$), $|x_0 - z| \ge \frac{3}{4}\sqrt{D_b^2 + (\tau - \tau_*)^2}$; integrating over $\pi w^2$ and $\tau \in \R$ via $\int_{\R}(D_b^2 + u^2)^{-2}\dd u = \frac{\pi}{2 D_b^3}$ and $\int_{\R}(D_b^2 + u^2)^{-3/2}\dd u = \frac{2}{D_b^2}$ proves the dipole decay bound.

(ii) By John's theorem \cite{Joh48}, any compact convex body $K \subset B_{2d}(x_0)$ with $\mathbb{T}[K] \ne \emptyset$ satisfies $\mathcal{E}_J \subset K \subset 3\mathcal{E}_J$ for an ellipsoid $\mathcal{E}_J$ centered at $c_K \in K$ with semi-axes $w/3 \le a_1 \le a_2 \le a_3 \le 2d$ (since $B_w(p_T) \subset T \subset K \subset 3\mathcal{E}_J$ for $L_0 > 8w$) and orthonormal frame $(f_1, f_2, f_3)$. For any $T \in \mathbb{T}[K]$, both core endpoints $p_T \pm \frac{1}{2}L_0 e_T$ lie in $3\mathcal{E}_J$, so $L_0 e_T \in 6(\mathcal{E}_J - c_K)$, forcing $a_3 \ge \frac{c_{\mathrm{len}}}{6}d$ and $|e_T \cdot f_j| \le \frac{6 a_j}{c_{\mathrm{len}} d}$ ($j = 1, 2$), which immediately gives (a) when $a_2 \ll d$ and (b) when $a_1 \ll d$. Moreover, because $a_2 \ge a_1 \ge w/3$, the antipodal direction patch $\{e \in \Sph : \allowbreak |e\cdot f_j| \le \frac{6 a_j}{c_{\mathrm{len}}d},\allowbreak j=1,2\}$ is covered by at most $C(c_{\mathrm{len}})\frac{a_1 a_2}{w^2}$ antipodal pairs of spherical caps of radius $w/d$, so $\#\mathbb{T}[K] \le C(c_{\mathrm{len}})\frac{a_1 a_2}{w^2}M_{\mathrm{dir}}(\mathbb{T})$. Dividing $\#\mathbb{T}[K]\cdot\pi w^2 c_{\mathrm{len}}d$ by $|K|_3 \ge |\mathcal{E}_J|_3 = \frac{4\pi}{3}a_1 a_2 a_3 \ge \frac{2\pi c_{\mathrm{len}}}{9}a_1 a_2 d$ proves $\Delta(\mathbb{T}, K) \le C_*(c_{\mathrm{len}})M_{\mathrm{dir}}(\mathbb{T})$ (while $K = T \in \mathbb{T}$ gives $\Delta_{\max}(\mathbb{T}) \ge 1$), and rescaling $B_{2d}(x_0)$ by $L_0^{-1}$ to apply Corollary~1.10 of Wang and Zahl \cite{WZ25} (see also \cite{GWZ26,Gut26}) yields \eqref{eq:convex-wolff-bound} and (c).
\end{proof}

\subsection{Baseline Analysis of Class III: Pure-\texorpdfstring{$u_\perp$}{u\_perp} Coupled System and Near-Beltrami Twist Quenching}

We now turn to Class III critical-scale helical/twisted webs (cf.~\cite{CM88,BC09,FG19,Gru26b}). Globally stationary or self-similar exact Beltrami profiles ($\nabla \times u = \lambda u$) with critical decay $u \in L^{3,\infty}$ or $o(|x|^{-1})$ are already ruled out by the Liouville theorems of Nadirashvili \cite{Nad14} and Chae and Constantin \cite{CC15}. Locally on $\Omega_+(t) = \{|\omega(\cdot, t)| > 0\}$ for fully time-dependent Navier--Stokes flows, our starting structural observation is that the longitudinal velocity $h = v \cdot \xi$ cancels identically out of \emph{both} the vorticity magnitude equation and the vorticity direction equation, while solenoidality locks $\nabla \cdot u_\perp$ and $\tau_{\mathrm{tw}}$ through exact kinematic identities.

\begin{remark}[Frame Invariance of Vorticity Advection Versus Intrinsic Helicity]
\label{rem:frame-invariance}
Because $\dot{X}(t)$ is spatially uniform, $\nabla \cdot v = \nabla \cdot u = 0$ and $\nabla \times v = \nabla \times u = \omega$, while the chain rule $\partial_t|_x \omega = \partial_t|_{x_{\mathrm{lab}}}\omega_{\mathrm{lab}} + (\dot{X}(t)\cdot\nabla)\omega$ gives the exact moving-frame vorticity equation $\partial_t \omega + \nabla \times (\omega \times v) = \nu \Delta \omega$. In Proposition~\ref{prop:class-III} and Subsections~\ref{subsec:weak-Lp-hierarchy}--\ref{subsec:parity-nogo} and \ref{subsec:hodge-bernoulli}, we decompose the frame-relative advective velocity $v = h\xi + u_\perp$ ($h := v\cdot\xi$, $u_\perp := P_{\xi^\perp} v$, which coincides with $u = h\xi + u_\perp$ whenever $X(t) \equiv x_*$), whereas in Subsections~\ref{subsec:localized-helicity}--\ref{subsec:alignment-pincer} and \ref{subsec:achiral-flux} the localized helicity $\mathcal{H} := u \cdot \omega = h_{\mathrm{BS}}|\omega|$ is formed directly with the \emph{intrinsic} Biot--Savart velocity $u = h_{\mathrm{BS}}\xi + u_{\mathrm{BS},\perp}$, avoiding $\ddot{X}(t)$ altogether.
\end{remark}

\begin{proposition}[Pure-$u_\perp$ Vorticity System and Pointwise Near-Beltrami Quenching]
\label{prop:class-III}
Let $\omega$ be a smooth solution to $\partial_t\omega + \nabla \times (\omega \times v) = \nu\Delta\omega$ with $\nabla \cdot v = \nabla \cdot \omega = 0$, and decompose $v = h\xi + u_\perp$ ($h := v\cdot\xi$, $u_\perp := v - h\xi$, $P_{\xi^\perp} := I - \xi\otimes\xi$) on $\Omega_+(t) = \{|\omega(\cdot, t)| > 0\}$.
\begin{enumerate}
\item[(i)] \emph{(Pure-$u_\perp$ Vector, Magnitude, and Direction PDEs.)} On $\Omega_+(t)$, writing $\partial_\xi := \xi \cdot \nabla$ yields
\begin{equation}
\label{eq:beltrami-identities}
\alpha = \xi \cdot S \xi = \partial_\xi h - u_\perp \cdot \kappa_\xi, \quad h\,\partial_\xi |\omega| - |\omega|\,\partial_\xi h = |\omega|\,(\nabla \cdot u_\perp),
\end{equation}
and consequently $h$ drops out identically from the full coupled vorticity system:
\begin{align}
\label{eq:vec-uperp-pde}
\partial_t \omega + (u_\perp \cdot \nabla)\omega + (\nabla \cdot u_\perp)\omega - (\omega \cdot \nabla)u_\perp &= \nu \Delta \omega, \\
\label{eq:lamb-magnitude-pde}
\partial_t |\omega| + (u_\perp \cdot \nabla)|\omega| - \nu \Delta |\omega| + \nu |\omega|\,|\nabla \xi|^2 &= -|\omega|\Big(\nabla \cdot u_\perp + u_\perp \cdot \kappa_\xi\Big), \\
\label{eq:mag-curl-pde}
\partial_t |\omega| - \nu \Delta |\omega| + \nu |\omega|\,|\nabla\xi|^2 &= -\xi \cdot \Big(\nabla \times (\omega \times u_\perp)\Big), \\
\label{eq:dir-uperp-pde}
\partial_t \xi + \big(u_\perp - 2\nu \nabla \ln |\omega|\big)\cdot\nabla\xi - \nu \Delta \xi &= P_{\xi^\perp}\big((\xi \cdot \nabla)u_\perp\big) + \nu |\nabla\xi|^2 \xi,
\end{align}
where $(u_\perp\cdot\nabla)|\omega| + |\omega|(\nabla\cdot u_\perp) = \nabla\cdot(|\omega|u_\perp)$ in \eqref{eq:lamb-magnitude-pde}. In particular, on any exact Beltrami region ($u_\perp \equiv 0$, even when $\partial_\xi h \ne 0$), $(v \cdot \nabla)|\omega| - \alpha|\omega| \equiv 0$ vanishes identically and \eqref{eq:lamb-magnitude-pde} reduces to $\partial_t|\omega| - \nu\Delta|\omega| + \nu|\omega||\nabla\xi|^2 = 0$.
\item[(ii)] \emph{(Kinematic Vortex-Line and Curl Identities.)} Writing $\nabla_\perp := P_{\xi^\perp}\nabla$, solenoidality $\nabla \cdot v = \nabla \cdot \omega = 0$ and $\nabla \times v = \omega$ yield the pointwise identities
\begin{align}
\label{eq:kinematic-div-uperp}
\nabla \cdot u_\perp &= -|\omega|\,\partial_\xi\!\left(\frac{h}{|\omega|}\right), \\
\label{eq:kinematic-curl-proj}
|\omega| = h\,\tau_{\mathrm{tw}} &+ \xi \cdot (\nabla \times u_\perp), \quad \nabla_\perp h - h\,\kappa_\xi = (\nabla \times u_\perp) \times \xi,
\end{align}
and identically for the intrinsic Biot--Savart decomposition $u = h_{\mathrm{BS}}\xi + u_{\mathrm{BS},\perp}$.
\item[(iii)] \emph{(Pointwise Twist-Sink Quenching of Near-Beltrami Cores.)} Suppose on $\mathcal{A}(t) \cap B_{R_0/2}(0) = \{l(t) < |x| \le R_0/2\}$ that $|\omega(x,t)| \ge c_0 |x|^{-2}$ and $|\nabla \times u_{\mathrm{BS},\perp}| \le \frac{1}{2}|\omega|$ (noting $|h_{\mathrm{BS}}(x,t)| \le |u(x,t)| \le C_u |x|^{-1}$ on $B_{R_0/2}(0) \cap \mathcal{A}(t)$ by \eqref{eq:core-velocity-bound}). Then \eqref{eq:kinematic-curl-proj} forces the strict lower bounds \cite{Gru26b}
\begin{equation}
\label{eq:beltrami-twist-lower}
|\tau_{\mathrm{tw}}(x,t)| \ge \frac{c_0}{2 C_u |x|}, \quad |\nabla \xi(x,t)|^2 \ge \frac{c_0^2}{8 C_u^2 |x|^2} \quad \text{on } \mathcal{A}(t) \cap B_{R_0/2}(0),
\end{equation}
and absorbing $-|\omega|u_\perp \cdot \kappa_\xi$ into half of the viscous twist sink in \eqref{eq:lamb-magnitude-pde} yields on $\mathcal{A}(t) \cap B_{R_0/2}(0)$
\begin{equation}
\label{eq:near-beltrami-dissipation}
\begin{aligned}
\partial_t |\omega| + (u_\perp \cdot \nabla)|\omega| &- \nu \Delta |\omega| \\
&+ \left(\frac{\nu c_0^2}{16 C_u^2 |x|^2} - |\nabla \cdot u_\perp| - \frac{|u_\perp|^2}{2\nu}\right)|\omega| \le 0,
\end{aligned}
\end{equation}
which is strictly dissipative whenever $|\nabla\cdot u_\perp| + \frac{|u_\perp|^2}{2\nu} < \frac{\nu c_0^2}{16 C_u^2 |x|^2}$.
\end{enumerate}
\end{proposition}

\begin{proof}
(i) Since $\omega = |\omega|\xi$, we have $\omega \times v = |\omega|\xi \times (h\xi + u_\perp) = \omega \times u_\perp$, so $\partial_t\omega + \nabla \times (\omega \times u_\perp) = \nu\Delta\omega$. Expanding $\nabla \times (\omega \times u_\perp) = (u_\perp\cdot\nabla)\omega + (\nabla\cdot u_\perp)\omega - (\omega\cdot\nabla)u_\perp - (\nabla\cdot\omega)u_\perp$ with $\nabla\cdot\omega = 0$ gives \eqref{eq:vec-uperp-pde}. Dotting $\partial_t\omega + \nabla\times(\omega\times u_\perp) = \nu\Delta\omega$ with $\xi$ and using $\xi\cdot\Delta(|\omega|\xi) = \Delta|\omega| - |\omega||\nabla\xi|^2$ yields \eqref{eq:mag-curl-pde}. Likewise, since $((\nabla v)^\top - \nabla v)\xi = \omega \times \xi = 0$, expanding $S\xi = (\xi\cdot\nabla)(h\xi + u_\perp) = (\partial_\xi h)\xi + h\kappa_\xi + (\xi\cdot\nabla)u_\perp$ and using $\xi\cdot(\xi\cdot\nabla)u_\perp = -u_\perp\cdot\kappa_\xi$ alongside $\nabla\cdot\xi = -|\omega|^{-1}\partial_\xi|\omega|$ in $\nabla\cdot v = 0$ yields \eqref{eq:beltrami-identities} and \eqref{eq:lamb-magnitude-pde}. Applying $P_{\xi^\perp}$ to \eqref{eq:vec-uperp-pde}, using $P_{\xi^\perp}\Delta(|\omega|\xi) = |\omega|(\Delta\xi + |\nabla\xi|^2\xi) + 2(\nabla|\omega|\cdot\nabla)\xi$, and dividing by $|\omega|$ yields \eqref{eq:dir-uperp-pde}.

(ii) Substituting $\nabla\cdot\xi = -|\omega|^{-1}\partial_\xi|\omega|$ into $0 = \nabla\cdot v = \partial_\xi h + h(\nabla\cdot\xi) + \nabla\cdot u_\perp$ gives \eqref{eq:kinematic-div-uperp}. Expanding $|\omega|\xi = \nabla\times(h\xi + u_\perp) = \nabla h \times \xi + h(\nabla\times\xi) + \nabla\times u_\perp$, taking the inner product with $\xi$ gives the first identity in \eqref{eq:kinematic-curl-proj}, and taking the cross product with $\xi$ (using $(\nabla h \times \xi)\times\xi = -\nabla_\perp h$ and $(\nabla\times\xi)\times\xi = \kappa_\xi$) gives the second.

(iii) From $|\omega| = h_{\mathrm{BS}}\tau_{\mathrm{tw}} + \xi\cdot(\nabla\times u_{\mathrm{BS},\perp})$, $|\nabla\times u_{\mathrm{BS},\perp}| \le \frac{1}{2}|\omega|$ gives $|h_{\mathrm{BS}}\tau_{\mathrm{tw}}| \ge \frac{1}{2}|\omega| \ge \frac{c_0}{2|x|^2}$, and $|\nabla\times\xi|^2 \le 2|\nabla\xi|^2$ establishes \eqref{eq:beltrami-twist-lower} on $\mathcal{A}(t) \cap B_{R_0/2}(0)$. Applying $|\kappa_\xi| \le |\nabla\xi|$ and Young's inequality $||\omega|u_\perp\cdot\kappa_\xi| \le \frac{\nu}{2}|\omega||\nabla\xi|^2 + \frac{|u_\perp|^2}{2\nu}|\omega|$ in \eqref{eq:lamb-magnitude-pde} yields \eqref{eq:near-beltrami-dissipation}.
\end{proof}

\section{Strongly Non-Beltrami Class III Helical Webs: Parity Obstruction, Chiral Helicity Depletion, Phase-Locking, and Ancient Collapse}
\label{sec:nonbeltrami-class-III}

Proposition~\ref{prop:class-III}(iii) leaves open strongly non-Beltrami Class III helical webs at high core Reynolds ratio $C_0/\nu \gg 1$, where transverse advection is critical ($|u_\perp| \sim C_u |x|^{-1} \gg \nu |x|^{-1}$). In this section, we determine the exact reach of localized weighted $L^p$/enstrophy functionals, prove a velocity-reversal parity no-go theorem explaining why static energy inequalities cannot close at $C_0/\nu \gg 1$, break parity forward in time via derivative-free localized helicity integration and spatial-analyticity doubling quanta, establish velocity-free cross-diffusion phase-locking and internal achiral/dihedral helicity-flux barriers, and finally collapse any surviving Class III cascade onto the non-axisymmetric ancient $L^\infty_t L^{3,\infty}_x$ frontier.

\subsection{Global Weak \texorpdfstring{$L^p$}{Lp} Hierarchy Across \texorpdfstring{$\{\omega = 0\}$}{\{omega = 0\}}, Derivative-Free Enstrophy, and Superharmonic Weight Classification}
\label{subsec:weak-Lp-hierarchy}

\begin{lemma}[Global Weak $L^p$ Hierarchy Across Arbitrary Nodal Sets $\{\omega = 0\}$]
\label{lem:weak-nodal-regularization}
Let $\omega$ be a smooth solution to $\partial_t\omega + \nabla \times (\omega \times v) = \nu\Delta\omega$ on $\R^3 \times (t_0, T^*)$.
\begin{enumerate}
\item[(i)] On $\Omega_+(t) = \{|\omega(\cdot, t)| > 0\}$, for every $p \ge 1$, $|\omega|^p$ satisfies the pointwise divergence-form identity
\begin{equation}
\label{eq:pointwise-Lp-hierarchy}
\begin{aligned}
\frac{1}{p}\partial_t |\omega|^p + \frac{1}{p}\nabla \cdot \big(|\omega|^p u_\perp\big) - \frac{\nu}{p}\Delta\big(|\omega|^p\big)
&+ \nu(p-1)|\omega|^{p-2}\big|\nabla|\omega|\big|^2 + \nu|\omega|^p|\nabla\xi|^2 \\
&= -\left(1 - \frac{1}{p}\right)|\omega|^p(\nabla \cdot u_\perp) - |\omega|^p(u_\perp \cdot \kappa_\xi).
\end{aligned}
\end{equation}
\item[(ii)] Globally on $\R^3$ (across arbitrary nodal sets $\{\omega = 0\}$), for every nonnegative weight $\phi \in C^\infty((t_0, T^*); C_c^\infty(\R^3))$, the exact $p = 2$ weighted enstrophy identity holds without approximation:
\begin{equation}
\label{eq:global-p2-identity}
\begin{aligned}
\frac{1}{2}\frac{\dd}{\dd t}\int_{\R^3} \phi |\omega|^2 \dd x + \nu \int_{\R^3} \phi |\nabla\omega|^2 \dd x
&= \int_{\R^3} |\omega|^2\!\left(\frac{1}{2}\partial_t\phi + \frac{\nu}{2}\Delta\phi\right)\!\dd x \\
&\quad + \int_{\Omega_+(t)} |\omega|^2(u_\perp \cdot \nabla\phi)\dd x \\
&\quad - \int_{\Omega_+(t)} \phi\,(\omega \times u_\perp) \cdot (\nabla \times \omega)\dd x,
\end{aligned}
\end{equation}
and at $p = 1$, the global Kato--twist inequality holds in $\mathcal{D}'(t_0, T^*)$ and for a.e.~$t \in (t_0, T^*)$ (equivalently, integrated over every $[t_1, t_2] \subset (t_0, T^*)$):
\begin{equation}
\label{eq:global-p1-inequality}
\begin{aligned}
\frac{\dd}{\dd t}\int_{\R^3} \phi |\omega| \dd x + \nu \int_{\Omega_+(t)} \phi |\omega|\,|\nabla\xi|^2 \dd x &\le \int_{\R^3} |\omega|\big(\partial_t\phi + \nu\Delta\phi\big)\dd x \\
&\quad + \int_{\Omega_+(t)} |\omega|\Big(u_\perp \cdot \nabla\phi - \phi\,(u_\perp \cdot \kappa_\xi)\Big)\dd x.
\end{aligned}
\end{equation}
\end{enumerate}
\end{lemma}

\begin{proof}
Multiplying \eqref{eq:lamb-magnitude-pde} by $|\omega|^{p-1}$ on $\Omega_+(t)$ and using $|\omega|^{p-1}\nabla\cdot(|\omega|u_\perp) = \frac{1}{p}\nabla\cdot(|\omega|^p u_\perp) + (1 - \frac{1}{p})|\omega|^p(\nabla\cdot u_\perp)$ and $|\omega|^{p-1}\Delta|\omega| = \frac{1}{p}\Delta(|\omega|^p) - (p-1)|\omega|^{p-2}|\nabla|\omega||^2$ gives \eqref{eq:pointwise-Lp-hierarchy}.

For (ii), at $p = 2$, taking the inner product of $\partial_t\omega + \nabla\times(\omega\times v) = \nu\Delta\omega$ with $\phi\omega$ and integrating by parts on $\R^3$ gives $\int \phi\omega\cdot\nabla\times(\omega\times v)\dd x = \int (\omega\times v)\cdot(\nabla\phi\times\omega + \phi\nabla\times\omega)\dd x$. Since $\omega\times v = 0$ on $\{\omega = 0\}$ and $\omega\times v = \omega\times u_\perp$ with $(\omega\times u_\perp)\cdot\allowbreak(\nabla\phi\times\omega) = -|\omega|^2(u_\perp\cdot\nabla\phi)$ on $\Omega_+(t)$, \eqref{eq:global-p2-identity} follows immediately.

At $p = 1$, set $\omega_\varepsilon := \sqrt{|\omega|^2 + \varepsilon^2}$ and $\xi_\varepsilon := \omega / \omega_\varepsilon$ ($\varepsilon > 0$). Testing $\partial_t\omega + \nabla\times(\omega\times v) = \nu\Delta\omega$ against $\phi\xi_\varepsilon$ and using $\xi_\varepsilon\cdot\Delta\omega = \Delta\omega_\varepsilon - \omega_\varepsilon^{-1}(|\nabla\omega|^2 - |\nabla\omega_\varepsilon|^2)$ gives
\begin{equation}
\label{eq:eps-p1-step}
\begin{aligned}
\frac{\dd}{\dd t}\int_{\R^3}\phi\omega_\varepsilon\dd x
&+ \nu\int_{\R^3}\phi\omega_\varepsilon^{-1}\big(|\nabla\omega|^2 - |\nabla\omega_\varepsilon|^2\big)\dd x \\
&= \int_{\R^3}\omega_\varepsilon(\partial_t\phi + \nu\Delta\phi)\dd x
- \int_{\R^3}(\omega\times v)\cdot\nabla\times(\phi\xi_\varepsilon)\dd x.
\end{aligned}
\end{equation}
Since $|\nabla\omega_\varepsilon| \le |\nabla\omega|$ everywhere and $\omega_\varepsilon^{-1}(|\nabla\omega|^2 - |\nabla\omega_\varepsilon|^2) = \omega_\varepsilon^{-3}\varepsilon^2\big|\nabla|\omega|\big|^2 + \omega_\varepsilon^{-1}|\omega|^2|\nabla\xi|^2 \ge \omega_\varepsilon^{-1}|\omega|^2|\nabla\xi|^2 \ge 0$ on $\Omega_+(t)$, integrating \eqref{eq:eps-p1-step} over any $[t_1, t_2] \subset (t_0, T^*)$ and applying Fatou's lemma as $\varepsilon \downarrow 0$ bounds the integrated diffusive sink below by $\nu\int_{t_1}^{t_2}\int_{\Omega_+(t)}\phi|\omega||\nabla\xi|^2\dd x\dd t$. Expanding $\nabla\times(\phi\xi_\varepsilon) = \nabla\phi\times\xi_\varepsilon - \phi\omega_\varepsilon^{-2}(\nabla\omega_\varepsilon\times\omega) + \phi\omega_\varepsilon^{-1}(\nabla\times\omega)$, the integrand $(\omega\times v)\cdot\nabla\times(\phi\xi_\varepsilon)$ vanishes on $\{\omega = 0\}$, is dominated uniformly in $\varepsilon \in (0, 1]$ by $|v|\big(|\omega||\nabla\phi| + 3\phi|\nabla\omega|\big) \in L^1_{\mathrm{loc}}(\R^3 \times (t_0, T^*))$, and converges pointwise on $\Omega_+(t)$ as $\varepsilon \downarrow 0$ to
\[
\begin{aligned}
(\omega\times u_\perp)\cdot\Big(\nabla\phi\times\xi
  &- \phi|\omega|^{-1}(\nabla|\omega|\times\xi)
   + \phi|\omega|^{-1}(\nabla|\omega|\times\xi + |\omega|\nabla\times\xi)\Big) \\
&= -|\omega|(u_\perp\cdot\nabla\phi) + \phi|\omega|(u_\perp\cdot\kappa_\xi),
\end{aligned}
\]
where the two $\nabla|\omega|\times\xi$ terms cancel identically and $(\xi\times u_\perp)\cdot(\nabla\times\xi) = u_\perp\cdot\kappa_\xi$. Passing $\varepsilon \downarrow 0$ on $[t_1, t_2]$ by Dominated Convergence (noting $t \mapsto \int_{\R^3}\phi|\omega|\dd x$ is locally Lipschitz on $(t_0, T^*)$) yields \eqref{eq:global-p1-inequality}.
\end{proof}

\begin{proposition}[Derivative-Free Weighted Enstrophy Bound for Near-Beltrami Webs]
\label{prop:near-beltrami-enstrophy}
For every smooth solution to \eqref{eq:nse-vorticity} and every nonnegative weight $\phi \in C^\infty((t_0, T^*); C_c^\infty(\R^3))$,
\begin{equation}
\label{eq:p2-absorbed}
\begin{aligned}
\frac{1}{2}\frac{\dd}{\dd t}\int_{\R^3} \phi |\omega|^2 \dd x &+ \frac{\nu}{2}\int_{\Omega_+(t)} \phi\Big(\big|\nabla|\omega|\big|^2 + |\omega|^2|\nabla\xi|^2\Big)\dd x \\
&\le \int_{\R^3} |\omega|^2\!\left(\frac{1}{2}\partial_t\phi + \frac{\nu}{2}\Delta\phi\right)\!\dd x + \int_{\Omega_+(t)} |\omega|^2\!\left(u_\perp \cdot \nabla\phi + \frac{|u_\perp|^2}{\nu}\phi\right)\!\dd x.
\end{aligned}
\end{equation}
In particular, on any Class III region where $|\nabla\xi(x,t)| \ge c_\xi |x|^{-1}$ (which holds on $\mathcal{A}(t) \cap B_{R_0/2}(0)$ with $c_\xi = \frac{c_0}{2\sqrt{2}C_u}$ whenever $|\omega| \ge c_0|x|^{-2}$ and $|\nabla \times u_{\mathrm{BS},\perp}| \le \frac{1}{2}|\omega|$ by \eqref{eq:beltrami-twist-lower}), the bulk reaction term $\frac{|u_\perp|^2}{\nu}\phi|\omega|^2$ is strictly absorbed by the twist sink $\frac{\nu}{2}\phi|\omega|^2|\nabla\xi|^2$ whenever $|u_\perp(x,t)| < \frac{\nu c_\xi}{\sqrt{2}\,|x|}$, with \emph{zero} assumptions on $\nabla \cdot u_\perp$ (cf.~\cite{FG19}).
\end{proposition}

\begin{proof}
Since $|\nabla \times \omega|^2 = \frac{1}{2}\sum_{i,j=1}^3(\partial_i\omega_j - \partial_j\omega_i)^2 \le 2|\nabla\omega|^2$, Cauchy--Schwarz and Young's inequality give $|(\omega\times u_\perp)\cdot(\nabla\times\omega)| \le \sqrt{2}|\omega||u_\perp||\nabla\omega| \le \frac{\nu}{2}|\nabla\omega|^2 + \frac{|u_\perp|^2}{\nu}|\omega|^2$. Substituting this into \eqref{eq:global-p2-identity} and decomposing $|\nabla\omega|^2 = |\nabla|\omega||^2 + |\omega|^2|\nabla\xi|^2$ on $\Omega_+(t)$ yields \eqref{eq:p2-absorbed}.
\end{proof}

\begin{proposition}[Superharmonic Weight Classification and Spherical Geodesic Cancellation]
\label{prop:weight-classification}
For $\eta > 0$ and $\beta \in \R$, let $W_{\eta,\beta}(x) := (|x|^2 + \eta^2)^{\beta/2}$ on $\R^3$.
\begin{enumerate}
\item[(i)] \emph{(Exact Weight Laplacian and Scale-Invariant Window.)} Everywhere on $\R^3$,
\begin{equation}
\label{eq:lap-W-eta}
\Delta W_{\eta,\beta}(x) = \beta\big(|x|^2 + \eta^2\big)^{\frac{\beta}{2}-2}\Big((\beta + 1)|x|^2 + 3\eta^2\Big).
\end{equation}
Consequently, the diffusive weight term $-\frac{\nu}{p}|\omega|^p\Delta W_{\eta,\beta}$ on the dissipative side is nonnegative everywhere on $\R^3$ (i.e.~$-\Delta W_{\eta,\beta} \ge 0$ on $\R^3$) \emph{if and only if} $\beta \in [-1, 0]$. Along the Navier--Stokes scale-invariant locus $\beta = 2p - 3$, only the interval $p \in [1, 3/2]$ lies inside $[-1, 0]$:
\begin{itemize}
\item At scale-critical weighted enstrophy $(p = 2, \beta = 1)$, $\frac{\nu}{2}\Delta W_{\eta, 1}(x) \to +\frac{\nu}{|x|} > 0$ ($\eta \downarrow 0$) is strictly amplifying and saturates the sharp weighted Hardy constant $\int \frac{|\omega|^2}{|x|}\dd x \le \int |x|\,|\nabla\omega|^2\dd x$, leaving no diffusive margin after absorbing $\nabla\times\omega$ in \eqref{eq:p2-absorbed}.
\item At the unique lower endpoint $(p = 1, \beta = -1)$, the bulk compression coefficient $1 - \frac{1}{p} = 0$ in \eqref{eq:pointwise-Lp-hierarchy} vanishes identically and $-\nu\Delta W_{\eta,-1}(x) = +3\nu\eta^2(|x|^2+\eta^2)^{-5/2} > 0$ forms a strictly dissipative core sink.
\end{itemize}
\item[(ii)] \emph{(Spherical Radial-Curvature Cancellation at $(p=1, \beta=-1)$.)} In \eqref{eq:global-p1-inequality} with $\phi(x) = W_{\eta,-1}(x)\chi_R(x)$, on the asymptotic annulus $\eta \ll |x| < R/2$ where $\chi_R \equiv 1$ and $\nabla(|x|^{-1}) = -\hat{x}|x|^{-2}$ ($\hat{x} = x/|x|$), the net $u_\perp$-production integrand reduces to $-|\omega|\,u_\perp \cdot \mathbf{G}_0(x,t) + \mathcal{O}\big(\eta^2|x|^{-3}(|x|^{-1} + |\kappa_\xi|)|\omega||u_\perp|\big)$, where
\begin{equation}
\label{eq:G0-vector}
\begin{aligned}
\mathbf{G}_0(x,t) &:= P_{\xi^\perp}\!\left(\frac{\hat{x}}{|x|^2} + \frac{\kappa_\xi}{|x|}\right), \\
\hat{x} \cdot \left(\frac{\hat{x}}{|x|^2} + \frac{\kappa_\xi}{|x|}\right)
&= \frac{(\xi\cdot\hat{x})^2}{|x|^2} + \frac{\partial_\xi(\xi\cdot\hat{x})}{|x|}.
\end{aligned}
\end{equation}
In particular, on any purely spherical solenoidal vortex loop where $\xi \cdot \hat{x} \equiv 0$ ($\boldsymbol{\Omega}_{\mathrm{tan}} = e \times \nabla_{\Sph}\Psi_{\mathrm{swirl}}$ in Proposition~\ref{prop:solenoidal-char}), normal spherical curvature $-\hat{x}/|x|$ cancels $+\hat{x}/|x|^2$ identically, leaving $\mathbf{G}_0(x,t) = \frac{\kappa_g(x,t)}{|x|}(\hat{x}\times\xi)$ proportional to the 3D geodesic curvature $\kappa_g$ along $\partial B_{|x|}(0)$ and orthogonal to radial inflow/outflow ($\hat{x} \cdot \mathbf{G}_0 \equiv 0$).
\end{enumerate}
\end{proposition}

\begin{proof}
(i) Writing $r = |x|$, $\Delta W_{\eta,\beta} = r^{-2}\partial_r\big(r^2 \beta r(r^2+\eta^2)^{\beta/2-1}\big)$ simplifies directly to \eqref{eq:lap-W-eta}. If $\beta \in [-1, 0]$, then $\beta \le 0$ and $(\beta+1)r^2 + 3\eta^2 \ge 3\eta^2 > 0$, so $\Delta W_{\eta,\beta} \le 0$ everywhere on $\R^3$ (strictly negative for $\beta \in [-1, 0)$). Conversely, if $\beta > 0$, $\Delta W_{\eta,\beta} > 0$ everywhere; if $\beta < -1$, $(\beta+1)r^2 + 3\eta^2 < 0$ for all $r > \eta\sqrt{3/|\beta+1|}$, making $\Delta W_{\eta,\beta} > 0$ on the exterior. At $(p = 2, \beta = 1)$, passing $\eta \downarrow 0$ in $0 \le \int_{\R^3} W_{\eta, 1}(x)\,\big|\nabla\omega + \nabla\ln W_{\eta, 1}(x)\,\omega\big|^2\dd x$ gives $0 \le \int_{\R^3} |x|\,\big|\nabla\omega + \frac{\hat{x}}{|x|}\omega\big|^2\dd x = \int_{\R^3} |x|\,|\nabla\omega|^2\dd x - \int_{\R^3} \frac{|\omega|^2}{|x|}\dd x$ (using $\nabla\cdot\hat{x} = \frac{2}{|x|}$ in $\R^3$), i.e.~the sharp inequality $\int_{\R^3} \frac{|\omega|^2}{|x|}\dd x \le \int_{\R^3} |x|\,|\nabla\omega|^2\dd x$, so $+\frac{\nu}{2}\Delta(|x|)|\omega|^2 = +\frac{\nu}{|x|}|\omega|^2$ exceeds the remaining $\frac{\nu}{2}\int |x|\,|\nabla\omega|^2\dd x$ in \eqref{eq:p2-absorbed}.

(ii) Using $(\xi\cdot\nabla)\hat{x} = |x|^{-1}(\xi - (\xi\cdot\hat{x})\hat{x})$, differentiating $\xi\cdot\hat{x}$ along $\xi$ gives $\partial_\xi(\xi\cdot\hat{x}) = \kappa_\xi\cdot\hat{x} + |x|^{-1}(1 - (\xi\cdot\hat{x})^2)$, rearranging to \eqref{eq:G0-vector}. When $\xi\cdot\hat{x} \equiv 0$, every vortex line lies on $\partial B_{|x|}(0)$, whose 3D curvature vector decomposes into normal curvature $-\hat{x}/|x|$ and tangential geodesic curvature $\kappa_g(\hat{x}\times\xi)$, giving $\mathbf{G}_0 = \frac{\kappa_g}{|x|}(\hat{x}\times\xi)$ and $\hat{x}\cdot\mathbf{G}_0 \equiv 0$.
\end{proof}

\subsection{The Velocity-Reversal Parity No-Go Theorem for Static Energy Functionals}
\label{subsec:parity-nogo}

\begin{theorem}[Velocity-Reversal Parity No-Go Theorem for Static Energy Functionals]
\label{thm:parity-no-go}
Let $u \in C_c^\infty(\R^3; \R^3)$ be any smooth divergence-free velocity field with $\omega = \nabla \times u$, and define the solenoidal velocity-reversal map $u \mapsto \tilde{u} := -u$.
\begin{enumerate}
\item[(i)] \emph{(Exact Even--Odd Parity Split.)} Under $u \mapsto \tilde{u} = -u$, the fields $\tilde{\omega} = -\omega$, $\tilde{\xi} = -\xi$, and $\tilde{u}_\perp = -u_\perp$ are \emph{odd}, whereas $|\tilde{\omega}| = |\omega|$, $|\nabla\tilde{\omega}| = |\nabla\omega|$, $|\nabla\tilde{\xi}| = |\nabla\xi|$, curvature $\tilde{\kappa}_\xi = +\kappa_\xi$, twist $\tilde{\tau}_{\mathrm{tw}} = +\tau_{\mathrm{tw}}$, longitudinal speed $\tilde{h} = +h$, helicity density $\tilde{u}\cdot\tilde{\omega} = +(u\cdot\omega)$, and all 1D/3D sparseness scales of $\{|\tilde{\omega}| > \lambda\}$, $\{\tilde{\omega}\cdot\tilde{\xi}(x_0) > \lambda\} = \{\omega\cdot\xi(x_0) > \lambda\}$, and $\{\tilde{\omega}_i^\pm > \lambda\} = \{\omega_i^\mp > \lambda\}$ are \emph{strictly even} (up to permuting $\pm$ on coordinate projections). Conversely, for every $p \ge 1$ and every spatial weight $\phi(x) \ge 0$ depending only on $x$ and even geometric invariants of $\omega$, the nonlinear convective-stretching production functional
\begin{equation}
\label{eq:production-functional}
\mathcal{P}_{p,\phi}[u] := -\int_{\Omega_+} \phi\,|\omega|^{p-2}\omega \cdot \nabla \times (\omega \times u_\perp)\dd x
\end{equation}
is \emph{strictly odd} ($\mathcal{P}_{p,\phi}[-u] = -\mathcal{P}_{p,\phi}[u]$), while the gradient-and-twist viscous dissipation functional $\mathcal{D}_{p,\phi}[u] := \nu\int_{\Omega_+}\phi\big((p-1)|\omega|^{p-2}|\nabla|\omega||^2 + |\omega|^p|\nabla\xi|^2\big)\dd x$ (reducing to $\nu\int_{\R^3}\phi|\nabla\omega|^2\dd x$ at $p = 2$) is \emph{strictly even} ($\mathcal{D}_{p,\phi}[-u] = +\mathcal{D}_{p,\phi}[u]$).
\item[(ii)] \emph{(Explicit Nowhere-Vanishing Critical Non-Beltrami Helical Counterexample.)} For $\hat{x} = x/|x| = (\hat{x}_1,\allowbreak \hat{x}_2,\allowbreak \hat{x}_3) \in \Sph$, define the smooth degree-$0$ vector potential on $\R^3 \setminus \{0\}$:
\begin{equation}
\label{eq:explicit-helical-P}
\begin{aligned}
\mathbf{P}(\hat{x}) := \Big(&\hat{x}_2 \hat{x}_3 + \tfrac{3}{5}\hat{x}_2, \; -\hat{x}_1 \hat{x}_3 + \tfrac{4}{5}\hat{x}_3 + \tfrac{1}{2}(\hat{x}_1^2 - \hat{x}_2^2), \\
&\tfrac{6}{5}\hat{x}_1 \hat{x}_2 + \tfrac{7}{10}\hat{x}_1\Big),
\end{aligned}
\end{equation}
and set $u_{\mathrm{hom}}(x) := C_* \nabla \times \mathbf{P}(x/|x|)$ and $\omega_{\mathrm{hom}}(x) := \nabla \times u_{\mathrm{hom}}(x)$ ($C_* > 0$). Then $u_{\mathrm{hom}}$ and $\omega_{\mathrm{hom}}$ are divergence-free and homogeneous of degrees $-1$ and $-2$, respectively; $\omega_{\mathrm{hom}}$ is \emph{nowhere vanishing} on $\R^3 \setminus \{0\}$ ($0.13\,C_*|x|^{-2} \le |\omega_{\mathrm{hom}}(x)| \le 5.91\,C_*|x|^{-2}$), strongly non-Beltrami ($\fint_{\Sph}\frac{|u_{\mathrm{hom},\perp}|}{|u_{\mathrm{hom}}|}\dd\sigma > 0.83$), and critically twisted ($\big|\int_{\Sph}\omega_{\mathrm{hom}}\cdot(\nabla\times\omega_{\mathrm{hom}})\dd\sigma\big| > 28\,C_*^2$). Smoothly regularizing $\mathbf{P}$ inside $|x| \le l$ and outside $|x| \ge R_0$ yields a family $u_{l,R_0} \in C_c^\infty(\R^3)$ conforming to Definition~\ref{def:dynamic-buildup} and Class III geometry at a fixed time slice for which, on one choice of sign $\sigma \in \{+1, -1\}$ (both on globally positive logarithmic radial weights $\phi = W_{l, 2p-1}\chi_{\mathrm{out}}(2|\cdot|/R_0)$ and on annularly localized radial weights $\phi_{l, R_0}(x) = \psi(|x|/(2l))\chi_{\mathrm{out}}(2|x|/R_0)|x|^\beta$ at unweighted enstrophy $p = 2, \beta = 0$ and along the scale-invariant locus $\beta = 2p - 3$ for $p \in \{1, 3/2, 2\}$),
\begin{equation}
\label{eq:parity-blowup-ratio}
\begin{aligned}
\mathcal{P}_{p,\phi}[\sigma u_{l,R_0}] &> 0, \\
\frac{\mathcal{P}_{p,\phi}[\sigma u_{l,R_0}]}{\mathcal{D}_{p,\phi}[\sigma u_{l,R_0}]}
&= c_p\,\frac{C_*}{\nu}\big(1 + o_{l\to 0}(1)\big) \longrightarrow +\infty
\quad \text{as } \frac{C_*}{\nu} \to \infty.
\end{aligned}
\end{equation}
\end{enumerate}
\end{theorem}

\begin{proof}
(i) Under $u \mapsto -u$, $\tilde{\omega} = -\omega$ and $\tilde{\xi} = -\xi$, whence $\tilde{\kappa}_\xi = (-\xi\cdot\nabla)(-\xi) = +\kappa_\xi$, $\tilde{\tau}_{\mathrm{tw}} = (-\xi)\cdot(-\nabla\times\xi) = +\tau_{\mathrm{tw}}$, $\tilde{h} = (-u)\cdot(-\xi) = +h$, and $\tilde{u}_\perp = -u - (+h)(-\xi) = -u_\perp$. Consequently, the Lamb vector $\tilde{\mathbf{L}} = \tilde{\omega}\times\tilde{u}_\perp = (-\omega)\times(-u_\perp) = +\omega\times u_\perp$ is even, while $|\tilde{\omega}|^{p-2}\tilde{\omega} = -|\omega|^{p-2}\omega$ is odd, proving $\mathcal{P}_{p,\phi}[-u] = -\mathcal{P}_{p,\phi}[u]$ and $\mathcal{D}_{p,\phi}[-u] = +\mathcal{D}_{p,\phi}[u]$.

(ii) Because $\mathbf{P}(x/|x|)$ mixes $\ell = 1$ (odd) and $\ell = 2$ (even) spherical harmonics, spatial inversion $x \mapsto -x$ does not cancel spherical integrals of cubic expressions in $u_{\mathrm{hom}}$ and $\omega_{\mathrm{hom}}$. Direct evaluation on $\Sph$ confirms $\min_{\Sph}|\omega_{\mathrm{hom}}|/\allowbreak C_* \approx 0.1306 > 0.13 > 0$, $\max_{\Sph}|\omega_{\mathrm{hom}}|/\allowbreak C_* \approx 5.9055 < 5.91$, $\int_{\Sph} -(\omega_{\mathrm{hom}}\times u_{\mathrm{hom},\perp})\cdot(\nabla\times\omega_{\mathrm{hom}})\dd\sigma /\allowbreak C_*^3 \approx -27.52 \ne 0$, and $-\int_{\Sph}|\omega_{\mathrm{hom}}|^{p-2}\omega_{\mathrm{hom}}\cdot\allowbreak\nabla\times(\omega_{\mathrm{hom}}\times u_{\mathrm{hom}})\dd\sigma /\allowbreak C_*^{p+1} \approx +2.75,\allowbreak +6.73,\allowbreak +14.72 \ne 0$ at $p = 1, \frac{3}{2}, 2$. Setting $u_{l,R_0} := C_*\nabla\times\big(\chi_{\mathrm{in}}(|x|/l)\allowbreak\chi_{\mathrm{out}}(|x|/R_0)\allowbreak\mathbf{P}(x/|x|)\big)$ ($\chi_{\mathrm{in}} \equiv 1$ on $[1, \infty)$, $\chi_{\mathrm{out}} \equiv 1$ on $[0, 1]$) gives $u_{l,R_0} \equiv u_{\mathrm{hom}}$ on $\{l \le |x| \le R_0\}$. For $\phi = W_{l, 2p-1}\chi_{\mathrm{out}}(2|\cdot|/R_0)$ (where $\int_l^{R_0/2}\frac{\dd r}{r} = \log\frac{R_0}{2l} \to \infty$ dominates $B_l(0)$ independently of $\chi_{\mathrm{in}}$) and for $\phi_{l, R_0}(x) = \psi(|x|/(2l))\chi_{\mathrm{out}}(2|x|/R_0)|x|^\beta$ ($\psi \equiv 0$ on $[0, 1/2]$, $\psi \equiv 1$ on $[1, \infty)$, supported in $\{l \le |x| \le R_0/2\}$ where $u_{l,R_0} \equiv u_{\mathrm{hom}}$), $\mathcal{P}_{p,\phi}$ is homogeneous of degree $p+1$ in $C_*$ while $\mathcal{D}_{p,\phi} > 0$ is homogeneous of degree $p$ in $C_*$ and linear in $\nu$; choosing $\sigma \in \{\pm 1\}$ with $\sigma\mathcal{P}_{p,\phi}[u_{l,R_0}] > 0$ yields \eqref{eq:parity-blowup-ratio}.
\end{proof}

\begin{remark}[Static Kinematic Prototypes in Surviving Sub-Classes vs.~Dynamic Vulnerability]
\label{rem:static-prototypes-antitwist}
Understanding why static $L^p$ and single-ray estimates stall on Class III webs at $C_0/\nu \gg 1$ requires separating static kinematic admissibility from forward Navier--Stokes evolution. As shown in Theorem~\ref{thm:spherical-chirality-locking}(iii), the explicit potential $\mathbf{P}(\hat{x})$ in \eqref{eq:explicit-helical-P} carries shell helicity $\mathcal{H}_{\mathrm{shell}}(r) = \frac{56\pi}{25}C_*^2 r^{-3}$ and shell twist $\mathcal{T}_{\mathrm{shell}}(r) = \frac{224\pi}{25}C_*^2 r^{-5}$ ($r^2\mathcal{T}_{\mathrm{shell}}/\mathcal{H}_{\mathrm{shell}} = +4 > 0$); because $u\cdot\omega$ and $|\omega|^2\tau_{\mathrm{tw}}$ are both even under $u \mapsto -u$, both $+u_{\mathrm{hom}}$ and $-u_{\mathrm{hom}}$ are strictly co-chiral ($\eta_{\mathrm{hel}}^- = 0$) and dynamically excluded by Theorem~\ref{thm:alignment-pincer}(ii)(a). Nevertheless, genuine static time-slice prototypes exist inside \emph{both} surviving Class III sub-classes (Subsection~\ref{subsec:class-III-mechanics}): a mixed $(\ell=1, s_1=1.2; \ell=2, s_2=0.45)$ $(-1)$-homogeneous anti-chiral oblique web ($0.50\,C_* r^{-2} \le |\omega| \le 9.85\,C_* r^{-2}$, $r^3\mathcal{H}_{\mathrm{shell}} = -72.91\,C_*^2 < 0$, $r^5\mathcal{T}_{\mathrm{shell}} = +112.64\,C_*^2 > 0$, $\xi\cdot(\nabla\times u_{\mathrm{BS},\perp}) > |\omega|$ across $47.1\%$ of $\Sph$) and a pure-even-potential centrosymmetric achiral web $\mathbf{P}_{\mathrm{centro}}(-\hat{x}) = +\mathbf{P}_{\mathrm{centro}}(\hat{x})$ ($u(-x) = -u(x)$, $0.72\,C_* r^{-2} \le |\omega| \le 5.23\,C_* r^{-2}$, $\tau_{\mathrm{tw}} \in [-20.87, +20.87]\,r^{-1}$, $\mathcal{H}_{\mathrm{shell}} \equiv \mathcal{T}_{\mathrm{shell}} \equiv 0$). Core-regularized at $R = \sqrt{|x|^2 + 1}$, both achieve positive 3D peak stretching ($\alpha(x_*) = +0.4090$ at $|x_*| = 0.630$ and $\alpha(x_*) = +0.2535$ at $|x_*| = 0.594$) and severe 1-step straight-ray blocking up to scale $d$ ($\min_{e\in\Sph}\delta_1^+ = 0.850$ and $1.000$, and $0.950$ for a mirror-symmetric two-zone achiral web, vs.~$0.362$ for a Kida--Pelz Class I core \cite{Kid85,BP94,Pel01}), yet succumb forward in time to differential phase-winding (Proposition~\ref{prop:finite-reynolds-phase-locking}) and spontaneous core anti-twist \cite{BLW24}.
\end{remark}

\begin{figure}[htbp]
\centering
\noindent\resizebox{\textwidth}{!}{%
\begin{tikzpicture}[>=stealth]
  \begin{scope}[shift={(0, 0)}]
    \fill[softamber] (0.55, 0.35) rectangle (5.51, 2.45);
    \fill[softblue] (0.55, -1.05) rectangle (5.51, 0.35);
    \draw[dashed, coreblue] (0.55, 0.35) -- (5.51, 0.35);
    \draw[dashed, coreblue] (0.55, -1.05) -- (5.51, -1.05);
    \draw[->, darkgray] (0.55, -1.75) -- (5.72, -1.75) node[right, font=\scriptsize] {$p$};
    \draw[->, darkgray] (0.55, -1.75) -- (0.55, 2.62) node[above, font=\scriptsize] {$\beta$};
    \draw[thick, dashed, darkgray] (0.55, -1.61) -- (1.17, -1.05);
    \draw[line width=2.5pt, escapegreen] (1.17, -1.05) -- (2.72, 0.35);
    \draw[thick, dashed, lobecrimson] (2.72, 0.35) -- (5.05, 2.45);
    \fill[escapegreen] (1.17, -1.05) circle (2.6pt);
    \fill[coreblue] (2.72, 0.35) circle (2.6pt);
    \fill[lobecrimson] (4.27, 1.75) circle (2.6pt);
    \node[font=\scriptsize, darkgray, anchor=east] at (0.46, 1.75) {$+1$};
    \node[font=\scriptsize, darkgray, anchor=east] at (0.46, 0.35) {$0$};
    \node[font=\scriptsize, darkgray, anchor=east] at (0.46, -1.05) {$-1$};
    \node[font=\scriptsize, darkgray, anchor=north] at (1.17, -1.82) {$1$};
    \node[font=\scriptsize, darkgray, anchor=north] at (2.72, -1.82) {$\tfrac{3}{2}$};
    \node[font=\scriptsize, darkgray, anchor=north] at (4.27, -1.82) {$2$};
    \node[font=\scriptsize, coreblue] at (4.15, -0.38) {$-\Delta W_{\eta,\beta} \ge 0$};
    \node[font=\scriptsize, lobecrimson, align=center] at (2.10, 1.92) {$\Delta W_{\eta,\beta} > 0$\\(amplifying)};
    \node[font=\scriptsize, escapegreen, anchor=west] at (1.30, -1.32) {$(1,-1)$ Riesz};
    \node[font=\scriptsize, coreblue, anchor=south east] at (2.64, 0.45) {$(\tfrac{3}{2},0)$};
    \node[font=\scriptsize, lobecrimson, anchor=west] at (4.40, 1.56) {$(2,1)$};
    \node[font=\footnotesize, anchor=north, align=center] at (3.03, -2.42) {\textbf{(a)} Superharmonic strip\\vs.~$\beta = 2p - 3$ (Prop.~\ref{prop:weight-classification})};
  \end{scope}

  \begin{scope}[shift={(9.75, 0)}]
    \fill[softblue] (-2.95, -1.75) rectangle (2.95, 2.45);
    \draw[dashed, coreblue] (-2.95, -1.75) rectangle (2.95, 2.45);
    \draw[thick, coreblue] plot[domain=-1.35:1.25, samples=80, variable=\y] ({0.58*cos(180*\y)}, \y);
    \draw[thick, dashed, coreblue] plot[domain=-1.35:1.25, samples=80, variable=\y] ({-0.58*cos(180*\y)}, \y);
    \fill[black] (0.58, 0.00) circle (2.4pt);
    \draw[line width=1.8pt, coreblue, ->] (0.58, 0.00) -- (0.58, 1.02) node[above, font=\scriptsize] {$+\xi \; (u)$};
    \draw[line width=1.8pt, densely dashed, coreblue, ->] (0.58, 0.00) -- (0.58, -1.02) node[below, font=\scriptsize] {$-\xi \; (-u)$};
    \draw[line width=1.8pt, darkgray, ->] (0.58, 0.00) -- (-0.68, 0.00) node[left, font=\scriptsize] {$\tilde{\kappa}_\xi = +\kappa_\xi$};
    \draw[line width=2.0pt, escapegreen, ->] (0.58, 0.00) -- (-0.38, 0.68) node[above left, font=\scriptsize] {$+u_\perp$};
    \draw[line width=2.0pt, lobecrimson, ->] (0.58, 0.00) -- (1.54, -0.68) node[right, font=\scriptsize] {$-u_\perp$};
    \node[font=\scriptsize, darkgray, align=center] at (0.00, 2.02) {Even: $|\omega|,\,|\nabla\xi|,\,\tau_{\mathrm{tw}},\,u\cdot\omega$\\Odd: $u_\perp,\,\mathcal{P}_{p,\phi}[u]$};
    \node[font=\footnotesize, anchor=north, align=center] at (0.00, -2.42) {\textbf{(b)} Velocity-reversal parity\\$u \mapsto -u$ (Thm.~\ref{thm:parity-no-go})};
  \end{scope}
\end{tikzpicture}%
}
\caption{Static weighted $L^p$ structure and the parity obstruction. \textbf{(a)} Only $p \in [1, 3/2]$ along the scale-invariant line $\beta = 2p - 3$ lies in the globally superharmonic strip $\beta \in [-1, 0]$; scale-critical weighted enstrophy $(2, 1)$ falls in the amplifying zone $\Delta W_{\eta,\beta} > 0$. \textbf{(b)} Reversing $u \mapsto -u$ preserves $|\omega|$, $|\nabla\xi|$, curvature $\kappa_\xi$, twist $\tau_{\mathrm{tw}}$, helicity $u\cdot\omega$, and 1D/3D sparseness while flipping $u_\perp \mapsto -u_\perp$ and $\mathcal{P}_{p,\phi}[-u] = -\mathcal{P}_{p,\phi}[u]$.}
\label{fig:phase-parity}
\end{figure}

\subsection{Derivative-Free Localized Helicity Balance, Type II Exclusion, Pointwise Algebraic Bounds, and Self-Similar Shedding}
\label{subsec:localized-helicity}

\begin{lemma}[Derivative-Free Localized Helicity Identity in Fixed and Translating Frames]
\label{lem:localized-helicity}
Let $(u_{\mathrm{lab}}, p_{\mathrm{lab}})$ be a smooth strong solution on $\R^3 \times (0, T^*)$ ($T^* < \infty$), and in the translating frame $x = x_{\mathrm{lab}} - X(t)$ ($X \in W^{1,1}((t_0, T^*); \R^3)$) set $u(x,t) = u_{\mathrm{lab}}(x+X(t),t)$, $\omega = \nabla \times u$, and $p(x,t) = p_{\mathrm{lab}}(x+X(t),t)$. For every spatial cutoff $\chi \in C_c^\infty(\R^3)$, the intrinsic core helicity $\mathcal{H}_\chi(t) := \int_{\R^3} \chi(x)\,u(x,t)\cdot\omega(x,t)\dd x \in W^{1,1}_{\mathrm{loc}}(t_0, T^*)$ satisfies for a.e.~$t \in (t_0, T^*)$ the exact identity
\begin{equation}
\label{eq:deriv-free-helicity}
\begin{aligned}
\frac{\dd}{\dd t}\mathcal{H}_\chi(t) &+ 2\nu \int_{\Omega_+(t)} \chi(x)\,|\omega(x,t)|^2\,\tau_{\mathrm{tw}}(x,t)\dd x = \mathcal{R}_{\mathrm{cut}}(t), \\
\mathcal{R}_{\mathrm{cut}}(t) &:= \int_{\R^3} \Big[ (u\cdot\omega)\big((u - \dot{X}(t))\cdot\nabla\chi\big) + \big(p - \tfrac{1}{2}|u|^2\big)(\omega\cdot\nabla\chi) \\
&\qquad\quad + \nu\,\omega \cdot \nabla\times(u \times \nabla\chi) \Big]\dd x.
\end{aligned}
\end{equation}
\end{lemma}

\begin{proof}
In the laboratory frame, dotting $\partial_t u_{\mathrm{lab}} + \omega_{\mathrm{lab}}\times u_{\mathrm{lab}} + \nabla(p_{\mathrm{lab}} + \frac{1}{2}|u_{\mathrm{lab}}|^2) = -\nu\nabla\times\omega_{\mathrm{lab}}$ with $\omega_{\mathrm{lab}}$ and $\partial_t\omega_{\mathrm{lab}} + \nabla\times(\omega_{\mathrm{lab}}\times u_{\mathrm{lab}}) = -\nu\nabla\times(\nabla\times\omega_{\mathrm{lab}})$ with $u_{\mathrm{lab}}$, and applying $u_{\mathrm{lab}}\cdot\allowbreak\nabla\times(\nabla\times\omega_{\mathrm{lab}}) = \nabla\cdot((\nabla\times\omega_{\mathrm{lab}})\times u_{\mathrm{lab}}) + \omega_{\mathrm{lab}}\cdot(\nabla\times\omega_{\mathrm{lab}})$, yields the pointwise conservation law $\partial_t|_{x_{\mathrm{lab}}}(u_{\mathrm{lab}}\cdot\omega_{\mathrm{lab}}) + \nabla\cdot\mathbf{J}_{\mathrm{hel}} + 2\nu\omega_{\mathrm{lab}}\cdot(\nabla\times\omega_{\mathrm{lab}}) = 0$, where $\mathbf{J}_{\mathrm{hel}} := (u\cdot\omega)u + (p - \frac{1}{2}|u|^2)\omega + \nu(\nabla\times\omega)\times u$. Passing to $x = x_{\mathrm{lab}} - X(t)$ adds $-\nabla\cdot((u\cdot\omega)\dot{X}(t))$ to $\nabla\cdot\mathbf{J}_{\mathrm{hel}}$ for a.e.~$t \in (t_0, T^*)$. Multiplying by $\chi(x)$ and rewriting the viscous cutoff term via $((\nabla \times \omega) \times u)\cdot\nabla\chi = \nabla\cdot(\omega \times (u \times \nabla\chi)) + \omega \cdot \nabla\times(u \times \nabla\chi)$, integrating over $\R^3$ kills all divergence terms, and $\omega\cdot(\nabla\times\omega) = |\omega|^2\tau_{\mathrm{tw}}$ on $\Omega_+(t)$ establishes \eqref{eq:deriv-free-helicity}.
\end{proof}

\begin{lemma}[Uniform Outer-Shell Remainder and Logarithmic Core Storage Bounds]
\label{lem:helicity-bounds}
Assume Definition~\ref{def:dynamic-buildup} on $(t_0, T^*)$ ($T^* < \infty$) with $X \in W^{1,1}((t_0, T^*); \R^3)$ (in particular, $X(t) \equiv x_*$ in the fixed singular-point frame), and fix $\chi_{R_0} \in C_c^\infty(B_{R_0/2}(0))$ with $0 \le \chi_{R_0} \le 1$ and $\chi_{R_0} \equiv 1$ on $B_{R_0/4}(0)$. Then there exist finite constants $C_{\mathrm{cut}}, C_{\mathrm{mov}}, C_{\mathrm{in}} > 0$ (depending on $C_0, C_{\mathrm{ext}}, C_L, C_u, \nu, R_0$, but independent of $t$ and $l(t)$) such that for a.e.~$t \in (t_0, T^*)$ in \eqref{eq:R-cut-bound} and all $t \in (t_0, T^*)$ in \eqref{eq:H-storage-bound}:
\begin{align}
\label{eq:R-cut-bound}
|\mathcal{R}_{\mathrm{cut}}(t)| &\le C_{\mathrm{cut}} + C_{\mathrm{mov}}\,|\dot{X}(t)|, \qquad \int_{t_0}^{T^*} |\mathcal{R}_{\mathrm{cut}}(s)|\dd s < \infty, \\
\label{eq:H-storage-bound}
|\mathcal{H}_{\chi_{R_0}}(t)| &\le C_{\mathrm{in}} + 2\pi C_u C_0 \log\!\left(\frac{R_0^2}{l(t)^2}\right).
\end{align}
\end{lemma}

\begin{proof}
Since $\operatorname{supp}\nabla\chi_{R_0} \subset \mathcal{S}_{R_0} := \{R_0/4 \le |x| \le R_0/2\}$, on $\mathcal{S}_{R_0}$ we have $|\omega(x,t)| \le 16 C_0 R_0^{-2}$ and $|u(x,t)| \le 4 C_u R_0^{-1}$ uniformly in $t \in (t_0, T^*)$. Normalizing $p = (-\Delta)^{-1}\partial_i\partial_j(u_i u_j)$ (since $\int_{\R^3} c(t)(\omega\cdot\nabla\chi_{R_0})\dd x = 0$), real interpolation for Lorentz spaces \cite{BS88,ONe63} gives boundedness of $I_1 : L^{3/2,\infty}(\R^3) \to L^{3,\infty}(\R^3)$ and $R_i R_j : L^{3/2,\infty}(\R^3) \to L^{3/2,\infty}(\R^3)$; hence \eqref{eq:lorentz-bound} implies $\|u(\cdot, t)\|_{L^{3,\infty}(\R^3)} \lesssim C_L$ and $\|p(\cdot, t)\|_{L^{3/2,\infty}(\R^3)} \lesssim \|u \otimes u\|_{L^{3/2,\infty}(\R^3)} \lesssim C_L^2$, giving $\sup_{t \in (t_0, T^*)}\|p(\cdot, t)\|_{L^1(\mathcal{S}_{R_0})} < \infty$. Splitting $\omega = \omega\ind_{B_{R_0/8}} + \omega\ind_{\R^3\setminus B_{R_0/8}} =: \omega_1 + \omega_2$ bounds $|\nabla u_{\mathrm{BS}}(\omega_1)| \lesssim C_0 R_0^{-2}$ on $\mathcal{S}_{R_0}$, while $\|\omega_2(\cdot, t)\|_{L^\infty(\R^3)} \le \max(64 C_0 R_0^{-2}, C_{\mathrm{ext}})$ and Plancherel combined with \eqref{eq:lorentz-L2-Linfty} give $\sup_t \|\nabla u_{\mathrm{BS}}(\omega_2)\|_{L^2(\R^3)} \le \sup_t \|\omega_2\|_{L^2(\R^3)} < \infty$, yielding \eqref{eq:R-cut-bound}. Splitting $\int_{B_{R_0/2}} |u||\omega|\dd x$ into $|x| \le l(t)$ and $l(t) < |x| < R_0/2$ yields \eqref{eq:H-storage-bound}.
\end{proof}

We say that a Class III build-up on $(t_0, T^*)$ has \emph{dominant core twist chirality} with modulus $\mu_{\mathrm{tw}} > 0$ if there exist $t_1 \in (t_0, T^*)$, $C_{\mathrm{tw}} \ge 0$, and a fixed sign $\sigma_{\mathrm{tw}} \in \{+1, -1\}$ such that for all $t \in (t_1, T^*)$,
\begin{equation}
\label{eq:chiral-twist-hyp}
\sigma_{\mathrm{tw}} \int_{\Omega_+(t)} \chi_{R_0}(x)\,|\omega(x,t)|^2\,\tau_{\mathrm{tw}}(x,t)\dd x \ge \frac{\mu_{\mathrm{tw}}}{l(t)^2} - C_{\mathrm{tw}},
\end{equation}
and define the \emph{anti-chiral core helicity-storage coefficient}
\begin{equation}
\label{eq:eta-hel-minus}
\eta_{\mathrm{hel}}^- := \limsup_{t \uparrow T^*} \frac{\max\big(0, \, -\sigma_{\mathrm{tw}}\mathcal{H}_{\chi_{R_0}}(t)\big)}{\log\big(R_0^2 / l(t)^2\big)} \in \big[0, \, 2\pi C_u C_0\big]
\end{equation}
(where the upper bound $2\pi C_u C_0$ holds by \eqref{eq:H-storage-bound} whenever $\lim_{t \uparrow T^*} l(t) = 0$, hence at every singular time $T^*$ by Lemma~\ref{lem:leray-lower-bound}).

\begin{theorem}[Exclusion of Concentrating Type II Rates on Chiral Class III Webs]
\label{thm:type-II-exclusion}
Suppose a smooth solution on $(0, T^*)$ ($T^* < \infty$) conforming to Definition~\ref{def:dynamic-buildup} ($X \in W^{1,1}((t_0, T^*); \R^3)$) satisfies the dominant twist chirality condition \eqref{eq:chiral-twist-hyp} with $\mu_{\mathrm{tw}} > 0$ (for arbitrarily large $C_0/\nu \gg 1$ and arbitrarily large $|u_\perp|/\nu \gg 1$). Then for every $\varepsilon > 0$, there exist $t_\varepsilon \in (t_1, T^*)$ and $C_\varepsilon > 0$ such that for \emph{every} $t \in [t_\varepsilon, T^*)$ (without any monotonicity assumption on $l(t)$),
\begin{equation}
\label{eq:cumulative-l-bound}
\begin{aligned}
\int_{t_\varepsilon}^t \frac{\dd s}{l(s)^2}
&\le \frac{C_\varepsilon}{2\nu\mu_{\mathrm{tw}}} \\
&\quad + \frac{\eta_{\mathrm{hel}}^- + \varepsilon}{2\nu\mu_{\mathrm{tw}}}\,
   \log\!\left(\frac{(\eta_{\mathrm{hel}}^- + \varepsilon) R_0^2}{2\nu\mu_{\mathrm{tw}}(T^* - t)}\right).
\end{aligned}
\end{equation}
Consequently, \emph{every} concentrating Type II blow-up rate satisfying
\begin{equation}
\label{eq:type-II-def}
\limsup_{t \uparrow T^*} \frac{\int_{t_0}^t l(s)^{-2}\dd s}{\big|\log(T^* - t)\big|} = +\infty
\end{equation}
(including logarithmic Type II scales $l(t) \lesssim \sqrt{\nu(T^*-t)}\,|\log(T^*-t)|^{-\beta}$ for any $\beta > 0$ and algebraic Type II scales $l(t) \lesssim (T^*-t)^{\frac{1}{2}+\delta}$ for any $\delta > 0$) is \emph{unconditionally impossible}.
\end{theorem}

\begin{proof}
For any fixed $\varepsilon > 0$, \eqref{eq:eta-hel-minus} yields $t_\varepsilon \in (t_1, T^*)$ such that $\max\big(0, -\sigma_{\mathrm{tw}}\mathcal{H}_{\chi_{R_0}}(t)\big) \le (\eta_{\mathrm{hel}}^- + \varepsilon)\log(R_0^2/l(t)^2)$ on $[t_\varepsilon, T^*)$. Multiplying \eqref{eq:deriv-free-helicity} by $\sigma_{\mathrm{tw}}$, integrating over $[t_\varepsilon, t]$, and applying \eqref{eq:R-cut-bound} and \eqref{eq:chiral-twist-hyp} gives, for $Q(t) := \int_{t_\varepsilon}^t l(s)^{-2}\dd s \in C^1([t_\varepsilon, T^*))$ ($Q'(t) = l(t)^{-2} > 0$),
\begin{equation}
\label{eq:Q-ode}
a\,Q(t) \le C_\varepsilon + b\,\log\!\big(R_0^2 Q'(t)\big) \qquad \forall t \in [t_\varepsilon, T^*),
\end{equation}
where $a := 2\nu\mu_{\mathrm{tw}} > 0$, $b := \eta_{\mathrm{hel}}^- + \varepsilon > 0$, and $C_\varepsilon := |\mathcal{H}_{\chi_{R_0}}(t_\varepsilon)| + 2\nu C_{\mathrm{tw}}(T^* - t_\varepsilon) + \int_{t_\varepsilon}^{T^*} |\mathcal{R}_{\mathrm{cut}}(s)|\dd s < \infty$. Dividing \eqref{eq:Q-ode} by $b$, exponentiating, and multiplying by $e^{-(a/b)Q(t)}$ yields $e^{-C_\varepsilon / b} \le -\frac{b R_0^2}{a}\frac{\dd}{\dd t}\big(e^{-(a/b)Q(t)}\big)$; integrating from $t$ to $T_1 \uparrow T^*$ yields \eqref{eq:cumulative-l-bound}.
\end{proof}

\begin{corollary}[Pointwise Algebraic Blow-Up Bound and Log-Ces\`aro Type I Density]
\label{cor:pointwise-type-I-upgrade}
Under the hypotheses of Theorem~\ref{thm:type-II-exclusion}, set $\kappa_{\mathrm{dbl}} := \frac{c_{\mathrm{time}}(3/2)}{C_{\mathrm{core}}^2 C_L} > 0$, where $c_{\mathrm{time}}(3/2) > 0$ is the local mild/analyticity lifespan constant of Theorem~\ref{thm:bootstrap-closure} at $B = 3/2$.
\begin{enumerate}
\item[(i)] \emph{(Scale-Invariant Doubling Quantum and Pointwise Algebraic Upper Bound.)} Every amplitude-doubling interval $[t_a, t_b] \subset (t_0, T^*)$ satisfying $M(t_a) = \frac{1}{2}M(t_b)$ and $M(s) \ge \frac{1}{2}M(t_b)$ on $[t_a, t_b]$ expends at least $\int_{t_a}^{t_b} l(s)^{-2}\dd s \ge \kappa_{\mathrm{dbl}} > 0$. Consequently, setting $\beta_* := \frac{(\log 2)\,\eta_{\mathrm{hel}}^-}{2\nu\mu_{\mathrm{tw}}\,\kappa_{\mathrm{dbl}}}$, for every $\varepsilon' > 0$ there exist $t_{\varepsilon'} \in (t_1, T^*)$ and $C_{\varepsilon'}' > 0$ such that
\begin{equation}
\label{eq:pointwise-algebraic-M}
M(t) \le C_{\varepsilon'}'\,(T^* - t)^{-(\beta_* + \varepsilon')} \qquad \forall t \in [t_{\varepsilon'}, T^*)
\end{equation}
(and with $\varepsilon' = 0$, $M(t) \le C'(T^* - t)^{-\beta_*}$, whenever $\max(0, -\sigma_{\mathrm{tw}}\mathcal{H}_{\chi_{R_0}}(t)) \le \eta_{\mathrm{hel}}^-\log(R_0^2/l(t)^2) + \mathcal{O}(1)$).
\item[(ii)] \emph{(Logarithmic-Time Ces\`aro Type I Density.)} In self-similar logarithmic time $s_* := -\log(T^* - s)$ ($\dd s_* = \frac{\dd s}{T^* - s}$, $s_1 := -\log(T^* - t_1)$), \eqref{eq:cumulative-l-bound} implies $\limsup_{S_* \to \infty}\frac{1}{S_* - s_1}\int_{s_1}^{S_*} (T^* - s)l(s)^{-2}\dd s_* \le \frac{\eta_{\mathrm{hel}}^-}{2\nu\mu_{\mathrm{tw}}}$. Hence if $\eta_{\mathrm{hel}}^- > 0$, for every $\theta \in (0, 1)$ the set of logarithmic times $s_* \ge s_1$ satisfying the pointwise Type I bound
\begin{equation}
\label{eq:log-cesaro-type-I}
\big(T^* - s(s_*)\big)M\big(s(s_*)\big) \le \frac{C_{\mathrm{core}}^2\,\eta_{\mathrm{hel}}^-}{2\theta\,\mu_{\mathrm{tw}}}
\end{equation}
has lower (and therefore also upper) asymptotic Ces\`aro density at least $1 - \theta$.
\end{enumerate}
\end{corollary}

\begin{proof}
(i) Starting from any base time $t_a \in (t_0, T^*)$, the local mild/analyticity contraction of \cite{GK98,BFG18,Gru26c} at $B = 3/2$ bounds $M(s) \le \frac{3}{2}M(t_a)$ across $[t_a, t_a + \frac{c_{\mathrm{time}}(3/2)\nu}{C_L M(t_a)}]$. Thus whenever $M(t_*) = M_* > 2 M(t_\varepsilon)$ and $t_a := \sup\{s \in [t_\varepsilon, t_*) : M(s) = \frac{1}{2}M_*\}$, we have $t_* - t_a > \Delta t_a := \frac{2 c_{\mathrm{time}}(3/2)\nu}{C_L M_*}$ while $M(s) \ge \frac{1}{2}M_*$ on $[t_a, t_*]$. By \eqref{eq:inner-scale}, $\int_{t_a}^{t_*} l(s)^{-2}\dd s \ge \frac{M_*}{2 C_{\mathrm{core}}^2\nu}\Delta t_a = \kappa_{\mathrm{dbl}}$. Summing over $\lfloor \log_2(M(t)/M(t_\varepsilon))\rfloor$ disjoint doubling intervals in $[t_\varepsilon, t]$ and substituting \eqref{eq:cumulative-l-bound} yields \eqref{eq:pointwise-algebraic-M}. Part~(ii) follows by splitting $\int_{s_1}^{S_*}(T^* - s)l(s)^{-2}\dd s_* = \int_{t_1}^{t_\varepsilon} l(s)^{-2}\dd s + \int_{t_\varepsilon}^{T^* - e^{-S_*}} l(s)^{-2}\dd s$, sending $S_* \to \infty$ and then $\varepsilon \downarrow 0$, and applying Chebyshev's inequality to $f(s_*) := (T^* - s)l(s)^{-2} \ge \frac{(T^* - s)M(s)}{C_{\mathrm{core}}^2\nu}$.
\end{proof}

\begin{proposition}[Local Superhelicity Balance and Self-Similar Anti-Chiral Helicity Shedding]
\label{prop:superhelicity-shedding}
Let $(u_{\mathrm{lab}}, p_{\mathrm{lab}})$ satisfy Definition~\ref{def:dynamic-buildup} on $(t_0, T^*)$ ($T^* < \infty$), and write $\mathbf{J} := \nabla \times \omega$ ($\Delta\omega = -\nabla \times \mathbf{J}$) and $\omega \times u = \omega \times u_{\mathrm{BS},\perp} = -\nabla H_{\mathrm{Bern}} + \mathbf{L}_{\mathrm{BS},\mathrm{sol}}$ ($\nabla\cdot\mathbf{L}_{\mathrm{BS},\mathrm{sol}} = 0$).
\begin{enumerate}
\item[(i)] \emph{(Exact Local Superhelicity Balance.)} On $\R^3 \times (t_0, T^*)$ in the translating frame $x = x_{\mathrm{lab}} - X(t)$ ($X \in W^{1,1}((t_0, T^*); \R^3)$), the superhelicity density $\mathcal{S}_{\mathrm{tw}} := \omega \cdot (\nabla \times \omega)$ ($= |\omega|^2\tau_{\mathrm{tw}}$ on $\Omega_+(t)$) satisfies for a.e.~$t \in (t_0, T^*)$
\begin{equation}
\label{eq:local-superhelicity-pde}
\begin{aligned}
\partial_t \mathcal{S}_{\mathrm{tw}}
&+ \nabla \cdot \Big(\big(\nabla \times \mathbf{L}_{\mathrm{BS},\mathrm{sol}} + \nu\nabla \times \mathbf{J}\big)\times\omega - \mathcal{S}_{\mathrm{tw}}\,\dot{X}(t)\Big) \\
&+ 2\nu\,\mathbf{J}\cdot(\nabla \times \mathbf{J}) = -2\,\big(\nabla \times \mathbf{L}_{\mathrm{BS},\mathrm{sol}}\big)\cdot\mathbf{J}.
\end{aligned}
\end{equation}
\item[(ii)] \emph{(Self-Similar Outward Anti-Chiral Helicity Shedding.)} Suppose $c_{\mathrm{I}}\sqrt{\nu(T^* - t)} \le l(t) \le C_{\mathrm{I}}\sqrt{\nu(T^* - t)}$ with $|\dot{X}(t)| \le C_X l(t)^{-1}$ on $[t_1, T^*)$, and fix $\chi_0 \in C_c^\infty([0, 2))$ with $\chi_0 \equiv 1$ on $[0, 1]$ and $\chi_0' \le 0$. Setting $\chi_{R(t)}(x) := \chi_0(|x|/R(t))$ at radius $R(t) := K\sqrt{\nu(T^* - t)}$, suppose there exist $K_0 > 2 C_{\mathrm{I}}$ and $\mu_{\mathrm{tw}} > 0$ such that $\sigma_{\mathrm{tw}}\int_{\Omega_+(t)}\chi_{R(t)}|\omega|^2\tau_{\mathrm{tw}}\dd x \ge \mu_{\mathrm{tw}} l(t)^{-2} - C_{\mathrm{tw}}$ uniformly for $K \ge K_0$ and $t \in [t_1, T^*)$ with $4R(t_1) < R_0$. Then core helicity storage $|\mathcal{H}_{\chi_{R(t)}}(t)| \le C(K, c_{\mathrm{I}})C_u C_0 < \infty$ is uniformly bounded on $[t_1, T^*)$, the spatial cutoff flux satisfies $|\mathcal{R}_{\mathrm{spatial}, R(t)}(t)| \le C_{\mathrm{ext}}' + \frac{C(C_0, C_u, C_L, \nu)}{T^* - t}\big(K^{-2} + C_X(K c_{\mathrm{I}})^{-1}\big)$ (purely $C_{\mathrm{ext}}' + \mathcal{O}(K^{-2}(T^* - t)^{-1})$ when $X(t) \equiv x_*$), and for fixed $K \ge K_0$ sufficiently large (taking $t_1$ close enough to $T^*$ that $4R(t_1) < R_0$),
\begin{equation}
\label{eq:self-similar-shedding}
\begin{aligned}
-\sigma_{\mathrm{tw}}\int_{t_1}^T \Bigg(\int_{R(s) \le |x| \le 2R(s)}
&\frac{|x|}{R(s)}\,\big|\chi_0'(|x|/R(s))\big|\,(u\cdot\omega)(x,s)\dd x\Bigg)
\frac{\dd s}{2(T^* - s)} \\
&\ge \left(\frac{\mu_{\mathrm{tw}}}{C_{\mathrm{I}}^2}\right)\log\!\left(\frac{T^* - t_1}{T^* - T}\right) - \mathcal{O}_K(1)
\quad \forall T \in (t_1, T^*).
\end{aligned}
\end{equation}
\end{enumerate}
\end{proposition}

\begin{proof}
(i) Writing $\partial_t\omega = (\dot{X}(t)\cdot\nabla)\omega + \mathbf{W}$ with $\mathbf{W} := -\nabla \times \mathbf{L}_{\mathrm{BS},\mathrm{sol}} - \nu\nabla \times \mathbf{J}$ gives $\partial_t\mathbf{J} = (\dot{X}(t)\cdot\nabla)\mathbf{J} + \nabla \times \mathbf{W}$. Applying $\omega \cdot (\nabla \times \mathbf{W}) + \mathbf{W}\cdot\mathbf{J} = \nabla\cdot(\mathbf{W}\times\omega) + 2\mathbf{W}\cdot\mathbf{J}$ yields \eqref{eq:local-superhelicity-pde}.

(ii) Multiplying $\partial_t(u\cdot\omega) + \nabla\cdot(\mathbf{J}_{\mathrm{hel}} - (u\cdot\omega)\dot{X}(t)) + 2\nu\omega\cdot(\nabla\times\omega) = 0$ by $\sigma_{\mathrm{tw}}\chi_{R(t)}(x)$ and using $\partial_t[\chi_0(|x|/R(t))] = -\frac{|x|}{R(t)}|\chi_0'(|x|/R(t))|\allowbreak\frac{1}{2(T^* - t)}$ bounds all spatial cutoff fluxes on $\{R(t) \le |x| \le 2R(t)\} \subset B_{R_0/2}(0)$ (splitting $\omega$ across $\{R(t)/2 \le |y| \le 4R(t)\} \subset \mathcal{A}(t)$, $B_{R(t)/2}(0)$, $\{4R(t) < |y| < R_0\}$, and $\R^3 \setminus B_{R_0}(0)$) by $C_{\mathrm{ext}}' + \frac{C(C_0, C_u, C_L, \nu)}{T^* - t}\big(K^{-2} + C_X(K c_{\mathrm{I}})^{-1}\big)$ while $|\mathcal{H}_{\chi_{R(t)}}(t)| \lesssim C_u C_0(1 + \log(2K/c_{\mathrm{I}}))$; fixing $K \ge K_0$ large enough that $\frac{C(C_0, C_u, C_L, \nu)}{T^* - t}\big(K^{-2} + C_X(K c_{\mathrm{I}})^{-1}\big) \le \frac{\mu_{\mathrm{tw}}}{C_{\mathrm{I}}^2(T^* - t)}$, shrinking $T^* - t_1$ so $4R(t_1) < R_0$, and integrating over $[t_1, T]$ proves \eqref{eq:self-similar-shedding}.
\end{proof}

\subsection{The Two-Sided Alignment Pincer: Unconditional Exclusion of Co-Chiral and Helicity-Depleted Webs}
\label{subsec:alignment-pincer}

\begin{lemma}[Pointwise Leray Lower Bound on $l(s)^{-2}$]
\label{lem:leray-lower-bound}
Let $(u_{\mathrm{lab}}, p_{\mathrm{lab}})$ be a smooth strong solution on $\R^3 \times (0, T^*)$ ($T^* < \infty$) conforming to Definition~\ref{def:dynamic-buildup} that blows up at $T^*$. Then there exist a universal mild-solution constant $c_{\mathrm{Leray}} > 0$ and a time $t_* \in (t_0, T^*)$ such that $\lim_{s \uparrow T^*} l(s) = 0$ and
\begin{equation}
\label{eq:leray-l-lower}
\frac{1}{l(s)^2} \ge \frac{c_{\mathrm{Leray}}^2\,\nu}{4 C_u^2\,(T^* - s)} \qquad \forall s \in [t_*, T^*).
\end{equation}
\end{lemma}

\begin{proof}
By Leray's local $L^\infty$ mild-solution lifespan \cite{Ler34}, blow-up at $T^*$ forces $\|u(\cdot, s)\|_{L^\infty(\R^3)} \ge c_{\mathrm{Leray}}\nu^{1/2}(T^* - s)^{-1/2} \to \infty$ on $(0, T^*)$. Inside $B_{R_0/2}(0)$, $|u(x,s)| \le C_u l(s)^{-1}$ by \eqref{eq:core-velocity-bound}, while $\|u(\cdot, s)\|_{L^\infty(\R^3 \setminus B_{R_0/2})} \le \frac{\pi^2 C_0}{2R_0} + (6/\pi)^{1/3}C_{\mathrm{ext}} =: C_{\mathrm{ext}, u} < \infty$ by Lemma~\ref{lem:lorentz-biot-savart}(i)--(ii). Choosing $t_* \in (t_0, T^*)$ so $c_{\mathrm{Leray}}\nu^{1/2}(T^* - t_*)^{-1/2} \ge 2 C_{\mathrm{ext}, u}$ forces $\sup_{B_{R_0/2}(0)}|u(\cdot, s)| = \|u(\cdot, s)\|_{L^\infty(\R^3)}$ and yields \eqref{eq:leray-l-lower}.
\end{proof}

\begin{theorem}[Unconditional Exclusion of Co-Chiral and Helicity-Depleted Webs]
\label{thm:alignment-pincer}
Suppose a smooth solution on $(0, T^*)$ ($T^* < \infty$) conforming to Definition~\ref{def:dynamic-buildup} ($X \in W^{1,1}((t_0, T^*); \R^3)$) satisfies the dominant twist chirality condition \eqref{eq:chiral-twist-hyp} with $\mu_{\mathrm{tw}} > 0$ (for arbitrary $C_0/\nu \gg 1$).
\begin{enumerate}
\item[(i)] \emph{(Mandatory Anti-Chiral Helicity Floor.)} If $T^*$ is a singular time, the anti-chiral core helicity-storage coefficient \eqref{eq:eta-hel-minus} must satisfy the strict positive lower bound
\begin{equation}
\label{eq:eta-hel-floor}
\eta_{\mathrm{hel}}^- \ge \frac{c_{\mathrm{Leray}}^2\,\nu^2\,\mu_{\mathrm{tw}}}{2 C_u^2} > 0.
\end{equation}
\item[(ii)] \emph{(Unconditional Exclusion of Co-Chiral and Near-Orthogonal Webs.)} Consequently, finite-time blow-up at $T^*$ is \emph{unconditionally impossible} (across both Type I and Type II regimes, with no smallness on $C_0/\nu$ or $|u_\perp|/\nu$) in each of the following cases:
\begin{enumerate}
\item[(a)] \emph{Co-Chiral Helical Webs ($\eta_{\mathrm{hel}}^- = 0$):} Whenever core helicity does not turn asymptotically opposite in sign to twist, i.e.~$\sigma_{\mathrm{tw}}\mathcal{H}_{\chi_{R_0}}(t) \ge -o\big(\log(R_0^2/l(t)^2)\big)$ as $t \uparrow T^*$. By \eqref{eq:kinematic-curl-proj} ($|\omega| = h_{\mathrm{BS}}\tau_{\mathrm{tw}} + \xi\cdot(\nabla\times u_{\mathrm{BS},\perp})$), this holds automatically whenever $\sigma_{\mathrm{tw}}\tau_{\mathrm{tw}} > 0$ and $\xi \cdot (\nabla \times u_{\mathrm{BS},\perp}) \le |\omega|$ on $B_{R_0/4}(0) \cap \Omega_+(t)$.
\item[(b)] \emph{Helicity-Depleted / Asymptotically Orthogonal Webs:} Whenever $\eta_{\mathrm{hel}}^- < \frac{c_{\mathrm{Leray}}^2\nu^2\mu_{\mathrm{tw}}}{2 C_u^2}$---in particular, whenever velocity and vorticity become asymptotically orthogonal in the Berselli--C\'ordoba sense ($\lim_{r\to 0^+}\allowbreak \limsup_{t\uparrow T^*}\allowbreak \sup_{x \in B_r(0)\cap\Omega_+(t),\,|u(x,t)|>0}\allowbreak \frac{|u(x,t)\cdot\xi(x,t)|}{|u(x,t)|} = 0$, so $\eta_{\mathrm{hel}}^- = 0$ while $|u_{\mathrm{BS},\perp}| \sim |u| \sim C_u|x|^{-1} \gg \nu|x|^{-1}$ is maximal) \cite{BC09}.
\end{enumerate}
\end{enumerate}
\end{theorem}

\begin{proof}
Integrating \eqref{eq:leray-l-lower} over $[\max(t_*, t_\varepsilon), t]$ and comparing coefficients of $\log\frac{1}{T^* - t}$ against \eqref{eq:cumulative-l-bound} as $t \uparrow T^*$ and $\varepsilon \downarrow 0$ yields \eqref{eq:eta-hel-floor}, contradicting both (a) and (b).
\end{proof}

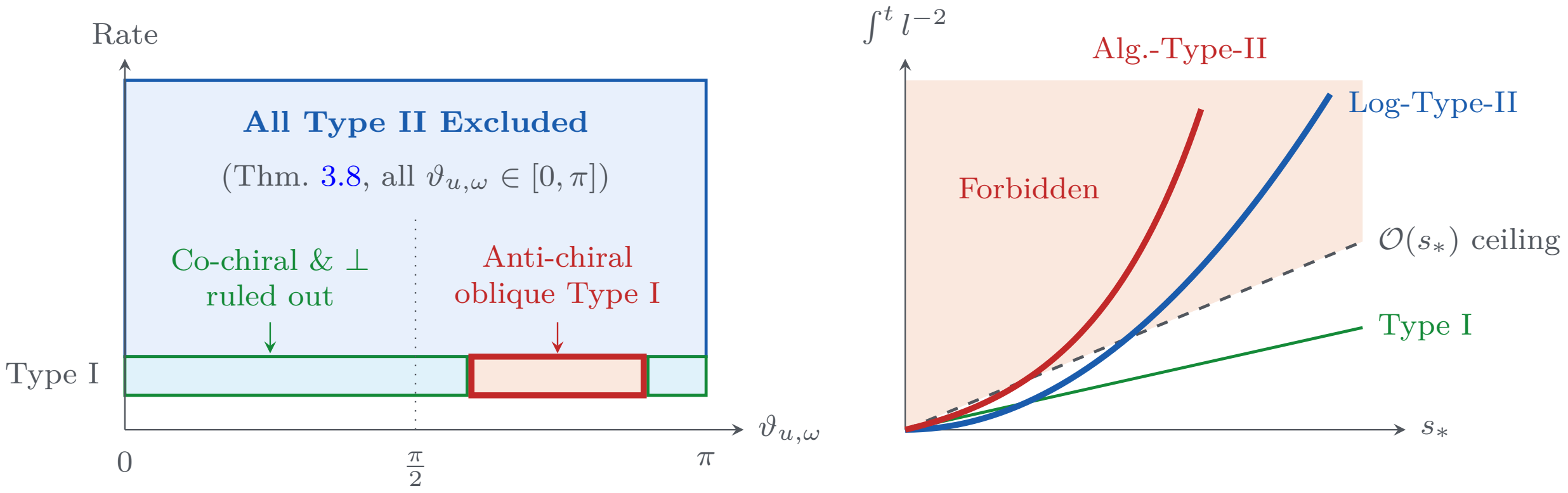
\begin{figure}[htbp]
\centering
\noindent\resizebox{\textwidth}{!}{%
\begin{tikzpicture}[>=stealth]
  \begin{scope}[shift={(0, 0)}]
    \fill[softblue] (0, 0.18) rectangle (5.40, 2.75);
    \draw[thick, coreblue] (0, 0.18) rectangle (5.40, 2.75);
    \fill[softcyan] (0, -0.18) rectangle (3.18, 0.18);
    \draw[thick, escapegreen] (0, -0.18) rectangle (3.18, 0.18);
    \fill[softcyan] (4.86, -0.18) rectangle (5.40, 0.18);
    \draw[thick, escapegreen] (4.86, -0.18) rectangle (5.40, 0.18);
    \fill[softamber] (3.22, -0.18) rectangle (4.82, 0.18);
    \draw[line width=1.6pt, lobecrimson] (3.22, -0.18) rectangle (4.82, 0.18);
    \draw[dotted, darkgray] (2.70, -0.50) -- (2.70, 1.52);
    \draw[->, darkgray] (0, -0.50) -- (5.75, -0.50) node[right, font=\scriptsize] {$\vartheta_{u,\omega}$};
    \draw[->, darkgray] (0, -0.50) -- (0, 2.95) node[above, font=\scriptsize] {Rate};
    \node[font=\scriptsize, darkgray, anchor=north] at (0, -0.57) {$0$};
    \node[font=\scriptsize, darkgray, anchor=north] at (2.70, -0.57) {$\tfrac{\pi}{2}$};
    \node[font=\scriptsize, darkgray, anchor=north] at (5.40, -0.57) {$\pi$};
    \node[font=\scriptsize, darkgray, anchor=east] at (-0.10, 0.00) {Type I};
    \node[font=\scriptsize, coreblue] at (2.70, 2.34) {\textbf{All Type II Excluded}};
    \node[font=\scriptsize, darkgray] at (2.70, 1.84) {(Thm.~\ref{thm:type-II-exclusion}, all $\vartheta_{u,\omega} \in [0,\pi]$)};
    \node[font=\scriptsize, escapegreen, align=center] at (1.35, 0.92) {Co-chiral \& $\perp$\\ruled out};
    \draw[->, thin, escapegreen] (1.35, 0.50) -- (1.35, 0.21);
    \node[font=\scriptsize, lobecrimson, align=center] at (4.02, 0.92) {Anti-chiral\\oblique Type I};
    \draw[->, thin, lobecrimson] (4.02, 0.50) -- (4.02, 0.21);
    \node[font=\footnotesize, anchor=north, align=center] at (2.70, -1.28) {\textbf{(a)} Chiral Class III elimination\\map ($\tau_{\mathrm{tw}} > 0$)};
  \end{scope}

  \begin{scope}[shift={(7.25, 0)}]
    \fill[softamber] (0, -0.50) -- (4.25, 1.25) -- (4.25, 2.75) -- (0, 2.75) -- cycle;
    \draw[->, darkgray] (0, -0.50) -- (4.65, -0.50) node[right, font=\scriptsize] {$s_*$};
    \draw[->, darkgray] (0, -0.50) -- (0, 2.95) node[above, font=\scriptsize] {$\int^t l^{-2}$};
    \draw[thick, dashed, darkgray] (0, -0.50) -- (4.25, 1.25) node[right, font=\scriptsize] {$\mathcal{O}(s_*)$ ceiling};
    \draw[thick, escapegreen] (0, -0.50) -- (4.25, 0.45) node[right, font=\scriptsize] {Type I};
    \draw[line width=1.6pt, coreblue] plot[domain=0:3.95, samples=50, variable=\x] (\x, {-0.50 + 0.20*\x*\x});
    \node[font=\scriptsize, coreblue, anchor=west] at (3.98, 2.52) {Log-Type-II};
    \draw[line width=1.6pt, lobecrimson] plot[domain=0:2.75, samples=50, variable=\x] (\x, {-0.50 + 0.258*(exp(0.92*\x) - 1)});
    \node[font=\scriptsize, lobecrimson, anchor=south] at (2.55, 2.76) {Alg.-Type-II};
    \node[font=\scriptsize, lobecrimson] at (1.15, 1.75) {Forbidden};
    \node[font=\footnotesize, anchor=north, align=center] at (2.45, -1.28) {\textbf{(b)} Storage ceiling vs.\\cumulative dissipation};
  \end{scope}
\end{tikzpicture}%
}
\caption{Dynamic chiral helicity-depletion pincer. \textbf{(a)} For right-handed twist ($\tau_{\mathrm{tw}} > 0$, alignment angle $\vartheta_{u,\omega} = \angle(u,\omega)$), all concentrating Type II rates ($\vartheta_{u,\omega} \in [0, \pi]$), the entire co-chiral hemisphere $[0, \pi/2]$ plus the orthogonal band near $\pi/2$ (Theorem~\ref{thm:alignment-pincer}), and the anti-parallel near-Beltrami collar near $\pi$ (Proposition~\ref{prop:near-beltrami-enstrophy}) are ruled out, leaving only anti-chiral oblique Type I ($\xi\cdot\nabla\times u_{\mathrm{BS},\perp} > |\omega|$). \textbf{(b)} Core anti-chiral helicity storage grows at most linearly in $s_* = \log\frac{1}{T^*-t}$, ruling out super-linear cumulative dissipation.}
\label{fig:chiral-pincer}
\end{figure}

\subsection{Hodge--Bernoulli Lamb-Curl Reduction, Velocity-Free Cross-Diffusion, and Mandatory Phase-Locking}
\label{subsec:hodge-bernoulli}

Decomposing the rotational Lamb vector $\mathbf{L} := \omega \times v = \omega \times u_\perp$ via the Helmholtz--Hodge / Leray projection into
\begin{equation}
\label{eq:lamb-hodge}
\omega \times u_\perp = -\nabla H_{\mathrm{Bern}} + \mathbf{L}_{\mathrm{sol}}, \qquad \nabla \cdot \mathbf{L}_{\mathrm{sol}} = 0,
\end{equation}
isolates curl-depleted Arnold--Bernoulli webs \cite{Arn65} and removes fluid advection entirely from the left-hand drift-diffusion operator.

\begin{proposition}[Twist-Sink Quenching of Curl-Depleted Arnold--Bernoulli Webs]
\label{prop:curl-depleted}
Let $(u_{\mathrm{lab}}, p_{\mathrm{lab}})$ be a smooth solution on $(0, T^*)$ conforming to Definition~\ref{def:dynamic-buildup}. By \eqref{eq:mag-curl-pde} and \eqref{eq:lamb-hodge}, on $\Omega_+(t)$ (for $X \in C^1$, or in the laboratory frame with $\mathbf{L}_{\mathrm{BS},\mathrm{sol}} = \mathbb{P}(\omega \times u)$) the vorticity magnitude satisfies the exact advection-free equation
\begin{equation}
\label{eq:mag-Lsol-pde}
\partial_t |\omega| - \nu \Delta |\omega| + \nu |\omega|\,|\nabla\xi|^2 = -\xi \cdot (\nabla \times \mathbf{L}_{\mathrm{sol}}),
\end{equation}
independently of $H_{\mathrm{Bern}}$ (and at any spatial critical point $\nabla|\omega| = 0$, $\xi\cdot(\nabla\times\mathbf{L}_{\mathrm{sol}}) = \xi\cdot(\nabla\times\mathbf{L}_{\mathrm{BS},\mathrm{sol}})$ without differentiating $X(t)$). In particular, suppose there exist $t_1 \in (t_0, T^*)$ and $\eta_L \in [0, 1)$ such that at active core peaks where $|\omega(x,t)| \ge \frac{1}{2}M(t)$, the Class III web satisfies $|\nabla\xi(x,t)| > 0$ and
\begin{equation}
\label{eq:curl-depletion-cond}
\big|\xi(x,t) \cdot \big(\nabla \times \mathbf{L}_{\mathrm{BS},\mathrm{sol}}(x,t)\big)\big| \le \eta_L\,\nu\,|\omega(x,t)|\,|\nabla\xi(x,t)|^2.
\end{equation}
Then $M(t) \le \max(M(t_1), 2 C_{\mathrm{ext}})$ for all $t \in [t_1, T^*)$, and $T^*$ is \emph{not} a singular time.
\end{proposition}

\begin{proof}
Suppose toward a contradiction that $M(t_2) > \max(M(t_1), 2 C_{\mathrm{ext}})$ at some $t_2 \in (t_1, T^*)$, and fix $M_0 \in \big(\max(M(t_1), 2 C_{\mathrm{ext}}), M(t_2)\big)$. At the first hitting time $t_{\mathrm{hit}} := \inf\{t \in [t_1, t_2] : M(t) = M_0\} \in (t_1, t_2]$, Definition~\ref{def:dynamic-buildup}(ii) ($\|\omega(\cdot, t_{\mathrm{hit}})\|_{L^\infty(\R^3 \setminus B_{R_0}(0))} \le C_{\mathrm{ext}} < \frac{1}{2}M_0$) ensures $M(t_{\mathrm{hit}}) = M_0$ is attained at an interior spatial maximum $x_* \in B_{R_0}(0)$. Evaluating \eqref{eq:mag-Lsol-pde} in the laboratory frame at $(x_{\mathrm{lab},*}, t_{\mathrm{hit}})$ ($x_{\mathrm{lab},*} := x_* + X(t_{\mathrm{hit}})$), where $\partial_{t,\mathrm{lab}}|\omega_{\mathrm{lab}}|(x_{\mathrm{lab},*}, t_{\mathrm{hit}}) \ge 0$ and $\Delta|\omega_{\mathrm{lab}}|(x_{\mathrm{lab},*}, t_{\mathrm{hit}}) \le 0$, \eqref{eq:curl-depletion-cond} yields $\partial_{t,\mathrm{lab}}|\omega_{\mathrm{lab}}|(x_{\mathrm{lab},*}, t_{\mathrm{hit}}) \le -(1-\eta_L)\nu M_0|\nabla\xi(x_*, t_{\mathrm{hit}})|^2 < 0$, a contradiction.
\end{proof}

\begin{proposition}[Velocity-Free Cross-Diffusion Drift, Solenoidal Locking, and Peak Bochner Identity]
\label{prop:velocity-free-bochner}
On $\Omega_+(t)$ (with $X \in C^1$, or in the fixed frame $X \equiv x_*$), split $\mathbf{C} := -\nabla \times \mathbf{L}_{\mathrm{sol}}$ ($\nabla\cdot\mathbf{C} \equiv 0$) orthogonally into longitudinal and transverse parts:
\begin{equation}
\label{eq:C-split-def}
\begin{aligned}
\mathbf{C} &= C_\parallel\,\xi + |\omega|\,\mathbf{C}_\perp, \qquad
C_\parallel := -\xi \cdot (\nabla \times \mathbf{L}_{\mathrm{sol}}), \\
\mathbf{C}_\perp &:= \frac{P_{\xi^\perp}\mathbf{C}}{|\omega|} = P_{\xi^\perp}\big((\xi \cdot \nabla)u_\perp\big) - (u_\perp \cdot \nabla)\xi.
\end{aligned}
\end{equation}
\begin{enumerate}
\item[(i)] \emph{(Velocity-Free Cross-Diffusion Operator and Unconditional Supersolutions.)} On $\mathcal{A}(t) \cap \Omega_+(t)$ ($|\omega| = \Phi|x|^{-2}$), \eqref{eq:dir-uperp-pde} and \eqref{eq:mag-Lsol-pde} form a coupled system with zero fluid velocity on the left-hand side:
\begin{equation}
\label{eq:Lvisc-system}
\begin{aligned}
\partial_t|\omega| - \nu\Delta|\omega| + \nu|\omega|\,|\nabla\xi|^2 &= C_\parallel, \\
\mathcal{L}_{\mathrm{visc}}\xi := \partial_t\xi + \left(\frac{4\nu x}{|x|^2} - 2\nu\nabla\ln\Phi\right)\cdot\nabla\xi - \nu\Delta\xi &= \mathbf{C}_\perp + \nu|\nabla\xi|^2\xi.
\end{aligned}
\end{equation}
For every $k \in (0, 3)$, $|x|^k$ satisfies $\mathcal{L}_{\mathrm{visc}}(|x|^k) = \nu k\big(3 - k - 2 r\partial_r\ln\Phi\big)|x|^{k-2} \ge 0$ whenever $(\partial_r\ln\Phi)_+ \le \frac{3-k}{2|x|}$, \emph{unconditionally} with respect to $C_0/\nu$.
\item[(ii)] \emph{(Solenoidal Vortex-Line Compatibility Law.)} Substituting $C_\parallel\xi = (C_\parallel/|\omega|)\omega$ with $\nabla\cdot\omega = 0$ into $\nabla\cdot\mathbf{C} \equiv 0$ yields the exact vortex-line locking identity
\begin{equation}
\label{eq:vortex-line-locking}
|\omega|\,\partial_\xi\!\left(\frac{C_\parallel}{|\omega|}\right) + \nabla \cdot \big(|\omega|\,\mathbf{C}_\perp\big) \equiv 0 \qquad \text{on } \Omega_+(t),
\end{equation}
while $C_\parallel(x_*, t) = +\alpha(x_*, t)|\omega(x_*, t)|$ at every spatial critical point $\nabla|\omega|(x_*, t) = 0$.
\item[(iii)] \emph{(Bundle-Shear Decomposition and Peak Bochner Identity.)} Decomposing $P_{\xi^\perp}(\nabla\xi)P_{\xi^\perp} : \xi^\perp \to \xi^\perp$ into its 2D trace ($-\partial_\xi\ln|\omega|$), 2D antisymmetric twist ($\tau_{\mathrm{tw}}$), and 2D trace-free symmetric bundle shear $\mathbf{S}_{\mathrm{bdl}}$ yields $|\nabla\xi|^2 = \frac{1}{2}(\partial_\xi\ln|\omega|)^2 + \frac{1}{2}\tau_{\mathrm{tw}}^2 + |\mathbf{S}_{\mathrm{bdl}}|_F^2 + |\kappa_\xi|^2$. At any spatial local maximum $x_*(t)$ of $|\omega(\cdot, t)|$ ($\nabla|\omega|(x_*) = 0$, $-D^2|\omega|(x_*) \ge 0$), differentiating \eqref{eq:Lvisc-system} yields the exact Peak Bochner Identity
\begin{equation}
\label{eq:peak-bochner-id}
\begin{aligned}
\frac{1}{2}\partial_t|\nabla\xi|^2(x_*) - \frac{\nu}{2}\Delta|\nabla\xi|^2(x_*)
&+ \frac{2\nu}{|\omega(x_*)|}\sum_{i=1}^3 \nabla\xi_i^\top\big(-D^2|\omega|(x_*)\big)\nabla\xi_i \\
&+ \nu\Big(|D^2_{\mathrm{tan}}\xi|^2 - 2\sigma_1^2\sigma_2^2\Big)(x_*) \\
&= \operatorname{tr}\!\big((\nabla\mathbf{C}_\perp)^\top\nabla\xi\big)(x_*),
\end{aligned}
\end{equation}
where $D^2_{\mathrm{tan}}\xi := P_{\xi^\perp} D^2\xi$ and $\sigma_1 \ge \sigma_2 \ge 0$ are the singular values of $\nabla\xi(x_*)$.
\end{enumerate}
\end{proposition}

\begin{proof}
Applying $P_{\xi^\perp}$ to $-\nabla \times (\omega \times u_\perp) = (\omega\cdot\nabla)u_\perp - (u_\perp\cdot\nabla)\omega - (\nabla\cdot u_\perp)\omega$ and dividing by $|\omega|$ gives $\mathbf{C}_\perp = P_{\xi^\perp}((\xi\cdot\nabla)u_\perp) - (u_\perp\cdot\nabla)\xi$, yielding \eqref{eq:Lvisc-system} and $\mathcal{L}_{\mathrm{visc}}(|x|^k) = \nu k(3 - k - 2 r\partial_r\ln\Phi)|x|^{k-2}$, while $\nabla\cdot((C_\parallel/|\omega|)\omega + |\omega|\mathbf{C}_\perp) = 0$ proves \eqref{eq:vortex-line-locking}. Differentiating $\partial_t\xi_i - 2\nu(\partial_m\ln|\omega|)\partial_m\xi_i - \nu\Delta\xi_i = C_{\perp,i} + \nu|\nabla\xi|^2\xi_i$ with respect to $x_k$, multiplying by $\partial_k\xi_i$, and evaluating at $\nabla|\omega|(x_*) = 0$ via $|D^2\xi|^2 = |D^2_{\mathrm{tan}}\xi|^2 + \sigma_1^4 + \sigma_2^4$ and $|\nabla\xi|^4 = (\sigma_1^2 + \sigma_2^2)^2$ proves \eqref{eq:peak-bochner-id}.
\end{proof}

\begin{proposition}[Two-Sided Phase-Winding Escape, Peak Twist Quenching, and Mandatory Phase-Locking]
\label{prop:finite-reynolds-phase-locking}
\label{rem:differential-winding}
Assume Definition~\ref{def:dynamic-buildup} in the core-dominated high-Reynolds regime $C_0/\nu \gg 1$ ($M(t) \asymp C_0 l(t)^{-2}$, $C_L \asymp C_u \asymp C_0$, $l_{\mathrm{visc}}(t) := \nu^{1/2}M(t)^{-1/2}$, and $l(t) \asymp (C_0/\nu)^{1/2}l_{\mathrm{visc}}(t)$).
\begin{enumerate}
\item[(i)] \emph{(Two-Sided Phase-Winding 1D Escape.)} Along a unit ray $x(\tau) = x_0 + \tau e$ ($\tau \in [0, r_*]$, $r_* := \frac{1}{2}\rho_{\mathrm{anal}}(s)$), suppose $\omega(x(\tau), s)\cdot\xi(x_0, s) \le |\omega(x(\tau), s)|\cos\theta(\tau)$ for $\theta \in C^1([0, r_*])$ with $\theta(0) = 0$ and $0 < \omega_{\min} \le \theta'(\tau) \le \Omega_{\max}$. Whenever $\omega_{\min} r_* \ge 4\pi$---equivalently, $l_{\mathrm{visc}}(s)\,\omega_{\min} \gtrsim (C_0/\nu)^{1/2}$ or $l(s)\,\omega_{\min} \gtrsim C_0/\nu$ by \eqref{eq:rho-anal-peak}---$\theta([0, r_*])$ traverses at least $\lfloor \frac{\omega_{\min} r_*}{2\pi}\rfloor \ge \frac{\omega_{\min} r_*}{2\pi} - 1$ negative half-cycles of length $\ge \pi/\Omega_{\max}$ each, giving
\begin{equation}
\label{eq:two-sided-phase-escape}
\begin{aligned}
\delta_1^+\big(e; x_0, r_*; S_{\alpha M(s)}^{\xi(x_0)}(s)\big)
&\le 1 - \frac{\omega_{\min}}{2\Omega_{\max}} + \frac{\pi}{\Omega_{\max} r_*} \\
&\le 1 - \frac{\omega_{\min}}{4\Omega_{\max}} < 1.
\end{aligned}
\end{equation}
\item[(ii)] \emph{(Pointwise Peak Twist-Sink Quenching vs.~Unarrested Type I Shear.)} At any global peak $x_*(t)$ ($|\omega(x_*, t)| = M(t) \asymp C_0 l(t)^{-2}$) with $|\nabla\omega| \lesssim M(t)|\nabla\xi(x_*, t)|$ on $B_{|\nabla\xi(x_*, t)|^{-1}}(x_*(t))$, cutting \eqref{eq:strain-p-v} at $|\nabla\xi(x_*, t)|^{-1} \le l(t)$ bounds $|S(x_*, t)| \le C_S' M(t)(1 + \log\Lambda(t))$ for $\Lambda(t) := l(t)|\nabla\xi(x_*, t)| \ge 1$, so $\nu|\omega||\nabla\xi|^2 > \alpha|\omega|$ forces $\partial_{t,\mathrm{lab}}|\omega_{\mathrm{lab}}|(x_{\mathrm{lab},*}, t) < 0$ (and $D^+ M(t) < 0$ when satisfied across $\operatorname{arg\,max}|\omega(\cdot, t)|$) once $l(t)|\nabla\xi(x_*, t)| \gtrsim (C_0/\nu)^{1/2}\allowbreak\log^{1/2}(C_0/\nu)$. Because unarrested differential transverse shear $\partial_r(r^{-1}|u_\perp|) \sim -2 C_u r^{-3}$ over $\Delta t \sim l(t)^2/\nu$ generates $l(t)|\partial_r\xi| \sim C_u/\nu \asymp (C_0/\nu)^1 \gg (C_0/\nu)^{1/2}\allowbreak\log^{1/2}(C_0/\nu)$, any surviving Class III Type I cascade must dynamically \emph{phase-lock} $\mathbf{C}_\perp$ up to $\mathcal{O}\big((C_0/\nu)^{1/2}\allowbreak\log^{1/2}(C_0/\nu)|x|^{-1}\big)$ in a co-rotating or time-periodic self-similar frame (Table~\ref{tab:finite-reynolds-gap}).
\end{enumerate}
\end{proposition}

\begin{proof}
Part~(i) follows directly by summing the $\lfloor \frac{\omega_{\min} r_*}{2\pi}\rfloor$ intervals $\theta^{-1}\big([2\pi(k-1) + \frac{\pi}{2}, 2\pi(k-1) + \frac{3\pi}{2}]\big)$ where $\cos\theta(\tau) \le 0$ and $\theta' \le \Omega_{\max}$. Part~(ii) follows by splitting \eqref{eq:strain-p-v} at $|\nabla\xi(x_*)|^{-1}$ and $2l(t)$ as in Proposition~\ref{prop:class-II} and comparing $\nu l(t)^{-2}\Lambda^2$ against $C_S' M(t)(1 + \log\Lambda)$ with $M(t)l(t)^2/\nu \asymp C_0/\nu$.
\end{proof}

\begin{table}[htbp]
\centering
\caption{Finite-Reynolds exponent gap on the Class III inner core ($C_0/\nu \gg 1$, Proposition~\ref{prop:finite-reynolds-phase-locking}).}
\label{tab:finite-reynolds-gap}
\vspace{4pt}
\footnotesize
\setlength{\tabcolsep}{4pt}
\renewcommand{\arraystretch}{1.28}
\begin{tabular}{|>{\raggedright\arraybackslash}p{3.0cm}|>{\raggedright\arraybackslash}p{4.0cm}|>{\raggedright\arraybackslash}p{3.4cm}|>{\raggedright\arraybackslash}p{3.9cm}|}
\hline
\textbf{Inner-Core Mechanism} & \textbf{Quantitative Condition} & \textbf{Scaling in $C_0/\nu \gg 1$} & \textbf{Analytical Consequence} \\
\hline
Two-Sided Phase-Winding 1D Escape & $\omega_{\min} r_* \ge 4\pi$ ($r_* = \tfrac{1}{2}\rho_{\mathrm{anal}}(s)$) with $\omega_{\min} \le \theta'(\tau) \le \Omega_{\max}$ & $l(s)\,\omega_{\min} \gtrsim (C_0/\nu)^1$ ($l_{\mathrm{visc}}\,\omega_{\min} \gtrsim (C_0/\nu)^{1/2}$) & $\delta_1^+ \le 1 - \tfrac{\omega_{\min}}{4\Omega_{\max}} < 1$; closes regularity via Thms.~\ref{thm:bootstrap-closure}(a), \ref{thm:hairbrush-bootstrap} \\
\hline
Pointwise Peak Twist-Sink Quenching & $\nu l(t)^{-2}\Lambda^2 > C_S' M(t)(1 + \log\Lambda)$ for $\Lambda := l(t)|\nabla\xi(x_*, t)|$ & $l(t)\,|\nabla\xi(x_*, t)| \gtrsim (C_0/\nu)^{1/2}\allowbreak\log^{1/2}(C_0/\nu)$ & Twist sink $\nu|\omega||\nabla\xi|^2$ overwhelms $\alpha|\omega|$, forcing $D^+ M(t) < 0$ \\
\hline
Unarrested Type I Differential Shear & Radial shear $\partial_r(r^{-1}|u_\perp|) \sim -2 C_u r^{-3}$ over $\Delta t \sim l(t)^2/\nu$ & $l(t)\,|\partial_r\xi| \sim C_u/\nu \asymp (C_0/\nu)^1$ ($l_{\mathrm{visc}}|\partial_r\xi| \asymp (C_0/\nu)^{1/2}$) & Exceeds twist-sink ceiling by $\gtrsim (C_0/\nu)^{1/2}(\log(C_0/\nu))^{-1/2}$ and reaches phase-winding scale \\
\hline
\end{tabular}
\end{table}

\begin{corollary}[Unbounded Dyadic Shell Cascade for Surviving Singularities]
\label{cor:annular-shell-cascade}
Let $u_{\mathrm{lab}}$ be a smooth strong solution on $\R^3 \times (0, T^*)$ conforming to Definition~\ref{def:dynamic-buildup} that develops a singularity at $(x_*, T^*)$. By Theorem~\ref{thm:active-shell-axisym}(i) (cf.~\cite{Ser12,BP20,BP21,Bar23}), for every $\rho_1 \in (0, R_0/4)$,
\begin{equation}
\label{eq:annular-L32-blowup}
\lim_{t \uparrow T^*} \mathcal{I}_{\rho_1}(t) = +\infty, \quad \mathcal{I}_{\rho_1}(t) := \int_{l(t) < |x| < 2\rho_1} |\omega(x,t)|^{3/2}\dd x,
\end{equation}
so the effective number of participating dyadic shells $N_{\mathrm{eff}}(t) := \frac{\mathcal{I}_{\rho_1}(t)}{4\pi(\log 2)C_0^{3/2}}$ satisfies $\lim_{t\uparrow T^*} N_{\mathrm{eff}}(t) = +\infty$, and every collection $S(t)$ of dyadic shells carrying $\ge \frac{1}{2}\mathcal{I}_{\rho_1}(t)$ has $\# S(t) \ge \frac{1}{2}N_{\mathrm{eff}}(t) \to +\infty$.
\end{corollary}

\begin{proof}
Since $\lim_{t\uparrow T^*} l(t) = 0$ (Lemma~\ref{lem:leray-lower-bound}) and $\int_{2\rho_1 \le |x| < R_0}|\omega(x,t)|^{3/2}\dd x \le 4\pi C_0^{3/2}\log\frac{R_0}{2\rho_1} < \infty$, Theorem~\ref{thm:active-shell-axisym}(i) yields \eqref{eq:annular-L32-blowup}, and $\int_{A_k(t)}|\omega|^{3/2}\dd x \le 4\pi(\log 2)C_0^{3/2}$ forces $\# S(t) \ge \frac{1}{2}N_{\mathrm{eff}}(t) \to +\infty$.
\end{proof}

\subsection{Internal Helicity-Flux Barriers on Mirror-Symmetric, Dihedral \texorpdfstring{$D_M$}{DM}, and Centrosymmetric Achiral Webs}
\label{subsec:achiral-flux}

\begin{proposition}[Mirror-Plane, Dihedral $D_M$, and Centrosymmetric Achiral Helicity-Flux Barriers]
\label{prop:achiral-flux-barriers}
Let $(u_{\mathrm{lab}}, p_{\mathrm{lab}})$ satisfy Definition~\ref{def:dynamic-buildup} on $(t_0, T^*)$ ($T^* < \infty$) with net achiral core cancellation $\mu_{\mathrm{tw}} = 0$.
\begin{enumerate}
\item[(i)] \emph{(Mirror-Symmetric Achiral Webs Across $P = \{x_1 = 0\}$.)} Under the $O(3)$-covariant Navier--Stokes reflection $u_1(-x_1, x_2, x_3, t) = -u_1(x_1, x_2, x_3, t)$ ($u_2, u_3, p, \omega_1$ even in $x_1$; $\omega_2, \omega_3$ odd in $x_1$; $\dot{X}_1(t) \equiv 0$), $u_1 \equiv \omega_2 \equiv \omega_3 \equiv u\cdot\omega \equiv \omega\cdot(\nabla\times\omega) \equiv 0$ identically on $P$, so convective helicity transport across $P$ vanishes identically and $\mathbf{J}_{\mathrm{hel}}\cdot e_1|_P = (p - \frac{1}{2}|u|^2)\omega_1 + \nu((\nabla\times\omega)\times u)\cdot e_1$. If $\omega_1|_P \equiv 0$, then $\boldsymbol{\omega}|_P \equiv \mathbf{0}$, so Cauchy's analyticity gradient bound keeps $|\omega(\cdot, s)| \le \alpha M(s)$ throughout $\{|x_1| \le \frac{1}{4B^2}\rho_{\mathrm{anal}}(s)\}$ and yields 1-step orthogonal $\delta$-escape within $c_P(\delta)\rho_{\mathrm{anal}}(s)$ ($c_P(\delta) := \min(\frac{1}{4}, \frac{1}{4B^2(1-\delta)})$) of $P$ (Theorem~\ref{thm:bootstrap-closure}) while inviscid cross-plane helicity flux vanishes (recovering Theorems~\ref{thm:type-II-exclusion} and \ref{thm:alignment-pincer} on $\{x_1 > 0\}$ when $\mathcal{O}(\nu)$ double-curl plane flux is sub-dominant). Sustaining a mirror-symmetric cascade near $P$ at $C_0/\nu \gg 1$ therefore requires active orthogonal reconnection $|\omega_1||_P \sim |x|^{-2}$ pumping $\mathcal{O}(C_L^2 C_0 l(t)^{-2})$ Bernoulli--pressure helicity flux across $P$.
\item[(ii)] \emph{(Dihedral $D_M$ Achiral Mirror-Reconnection Law.)} If $(u, p)$ is invariant under the dihedral group $D_M$ ($M \ge 3$) generated by $C_M$-rotations around $e_3$ and reflections across the $M$ meridional planes $\Pi_k := \{\phi = k\pi/M\}$ ($k = 0, \dots, M-1$), reflection oddness of $u\cdot\omega$ and $\omega\cdot(\nabla\times\omega)$ forces $\mathcal{H}_{\chi_{R_0}}(t) \equiv 0$ and $\int_{\Omega_+(t)}\chi_{R_0}|\omega|^2\tau_{\mathrm{tw}}\dd x \equiv 0$ ($\mu_{\mathrm{tw}} = 0$) identically for radial $\chi_{R_0}$. Yet on each of the $2M$ chiral sector wedges $\mathcal{W}_k := \{\frac{k\pi}{M} < \phi < \frac{(k+1)\pi}{M}\}$, convective helicity flux across $\partial\mathcal{W}_k = \Pi_k \cup \Pi_{k+1}$ vanishes identically ($u_\phi|_{\Pi_k} \equiv 0$, $\dot{X}\cdot e_\phi|_{\Pi_k} \equiv 0$, $\omega_r|_{\Pi_k} = \omega_z|_{\Pi_k} \equiv 0$): if each wedge carries chiral twist $\pm\int_{\mathcal{W}_k\cap\Omega_+(t)}\chi_{R_0}|\omega|^2\tau_{\mathrm{tw}}\dd x \ge \mu_{\mathrm{wedge}} l(t)^{-2}$ ($\mu_{\mathrm{wedge}} > 0$), blow-up is excluded on $\mathcal{W}_k$ by Theorems~\ref{thm:type-II-exclusion} and \ref{thm:alignment-pincer} (up to $\mathcal{O}(\nu)$ viscous plane terms) unless vortex lines \emph{reconnect orthogonally across $\Pi_k$} ($\omega_\phi|_{\Pi_k} \not\equiv 0$) to pump inviscid Bernoulli--pressure helicity flux $\int_{\Pi_k \cap B_{R_0/2}}(p - \frac{1}{2}|u|^2)\omega_\phi\dd\mathcal{H}^2 \sim \mathcal{O}(C_L^2 C_0 l(t)^{-2})$ across the meridional mirror planes.
\item[(iii)] \emph{(Centrosymmetric and General Two-Zone Achiral Webs.)} Under centrosymmetry $u(-x, t) = -u(x, t)$ ($\omega(-x, t) = +\omega(x, t)$ around $X(t) \equiv x_*$), oddness $\tau_{\mathrm{tw}}(-x, t) = -\tau_{\mathrm{tw}}(x, t)$ forces a compact antipodally symmetric zero-twist locus $\mathcal{N}_{\mathrm{tw}}(t) \cap \partial B_r(0) \ne \emptyset$ on every nowhere-vanishing shell $\partial B_r(0) \subset \Omega_+(t)$ while segregating odd poloidal from even toroidal harmonics ($\chi(-e, \tau, t) = -\chi(e, \tau, t)$; $F(-e, \tau, t) = +F(e, \tau, t)$). Testing the local helicity balance against a smooth zone cutoff $\psi_+(x, t) = \chi_{R_0}(x)\Theta_+(x, t)$ recovers Theorems~\ref{thm:type-II-exclusion} and \ref{thm:alignment-pincer} unless an $\mathcal{O}((C_0 C_u + C_L^2) C_0 l(t)^{-2}) \gg \nu l(t)^{-2}$ internal convective/Bernoulli/interface helicity flux crosses a collar of $\mathcal{N}_{\mathrm{tw}}(t) = \{\tau_{\mathrm{tw}} = 0\}$.
\end{enumerate}
\end{proposition}

\begin{proof}
Parts~(i) and (ii) follow by integrating $\partial_t(u\cdot\omega) + \nabla\cdot(\mathbf{J}_{\mathrm{hel}} - (u\cdot\omega)\dot{X}(t)) + 2\nu\omega\cdot(\nabla\times\omega) = 0$ against $\chi_{R_0}$ over $\{x_1 > 0\}$ and $\mathcal{W}_k$, respectively: reflection parity across $P$ or $\Pi_k$ kills normal relative velocity $(u - \dot{X})\cdot n \equiv 0$ and tangential vorticity components, reducing $\mathbf{J}_{\mathrm{hel}}\cdot n$ to $(p - \frac{1}{2}|u|^2)(\omega\cdot n) + \nu((\nabla\times\omega)\times u)\cdot n$, while $\boldsymbol{\omega}|_P \equiv \mathbf{0}$ and \eqref{eq:complex-tube-bound} give $|\omega(x, s)| \le \frac{2B M(s)}{\rho_{\mathrm{anal}}(s)}|x_1| \le \alpha M(s)$ for $|x_1| \le \frac{1}{4B^2}\rho_{\mathrm{anal}}(s)$. Part~(iii) follows from antipodal parity $\tau_{\mathrm{tw}}(-x, t) = -\tau_{\mathrm{tw}}(x, t)$ on $\partial B_r(0) \simeq \Sph$ and zone-selective cutoff testing.
\end{proof}

\subsection{Ancient Zoom-Limit Collapse, Perturbation Absorption, and Unified Structural Dichotomy}
\label{subsec:ancient-collapse}

\begin{proposition}[Collapse of Surviving Cascades and Stability Perturbations onto the Ancient $L^{3,\infty}$ Frontier]
\label{prop:class-III-ancient-collapse}
Let $(u_{\mathrm{lab}}, p_{\mathrm{lab}})$ be a smooth strong solution on $\R^3 \times (0, T^*)$ conforming to Definition~\ref{def:dynamic-buildup} that develops a singularity at $(x_*, T^*)$ along a surviving Class I or Class III cascade. Along running-supremum times $t_k \uparrow T^*$ ($M(t_k) = \max_{s \in [t_0, t_k]} M(s)$) with centers $P_k := X(t_k)$ and scales $\lambda_k := M(t_k)^{-1/2} \to 0^+$, the rescaled sequence $(U^{(k)}, \Omega^{(k)})$ of Theorem~\ref{thm:active-shell-axisym}(iii) converges subsequentially in $C^\infty_{\mathrm{loc}}(\R^3 \times (-\infty, 0])$ to a smooth, non-trivial ancient Navier--Stokes solution $(U^\infty, \Omega^\infty)$ satisfying \eqref{eq:ancient-frontier-properties} and \eqref{eq:universal-reynolds-floor} together with:
\begin{enumerate}
\item[(i)] \emph{Non-Axisymmetry and Diverging Backward $L^{3/2}$ Vorticity:} $(U^\infty, \Omega^\infty)$ breaks axial symmetry around every axis in $\R^3$ \cite{CSTY09,KNSS09} and satisfies $\lim_{s \to -\infty}\int_{\R^3}|\Omega^\infty(y, s)|^{3/2}\dd y = +\infty$ \cite[Thm.~4.1]{AB19} (hence $\equiv +\infty$ for all $s \le 0$ on backward self-similar or time-periodic profiles).
\item[(ii)] \emph{Hairbrush Rigidity and Supercritical Ancient Peak Lamb Curl:} $(U^\infty, \Omega^\infty)$ attains a global spacetime vorticity maximum $|\Omega^\infty(y_*, 0)| = 1$ inside $|y_*| \le \max(C_{\mathrm{core}}\nu^{1/2}, C_0^{1/2})$, cannot admit uniform 1-step or $k$-step Wolff-hairbrush escape inside $\frac{1}{2}\rho_{\mathrm{anal}}^\infty$ across $\{|\Omega^\infty(\cdot, 0)| \ge \frac{1}{B_k}\}$ along all escape-slice limits (Theorems~\ref{thm:bootstrap-closure} and \ref{thm:hairbrush-bootstrap}), and for $\mathbf{L}_{\mathrm{sol}}^\infty(\cdot, s) := \mathbb{P}(\Omega^\infty \times U^\infty)(\cdot, s) \in L^2(\R^3) \cap C^\infty(\R^3)$ enforces at $(y_*, 0)$
\begin{equation}
\label{eq:ancient-peak-lamb-curl}
-\xi^\infty(y_*, 0) \cdot \big(\nabla_y \times \mathbf{L}_{\mathrm{sol}}^\infty(y_*, 0)\big) \ge \nu\,\big|\nabla_y\xi^\infty(y_*, 0)\big|^2 > 0
\end{equation}
whenever $|\nabla_y\xi^\infty(y_*, 0)| > 0$.
\item[(iii)] \emph{Exact Absorption of Decaying Stability and Spatial-Cutoff Perturbations:} In particular, for any asymptotically discretely self-similar blow-up $u_{\mathrm{lab}}(x_{\mathrm{lab}}, t) = (T^* - t)^{-1/2}\big(U_{\mathrm{DSS}}(y, s) + \tilde{U}(y, s)\big)$ ($y = (x_{\mathrm{lab}} - x_*)/\sqrt{T^* - t}$, $s = -\log(T^* - t)$, $\inf_{s \in [0, 2\log\lambda]}\|\Omega_{\mathrm{DSS}}(\cdot, s)\|_{L^\infty} > 0$) with $\|\tilde{U}(\cdot, s)\|_{L^\infty \cap C^2_{\mathrm{loc}}} \to 0$ as $s \to +\infty$---including smooth compactly supported $\R^3$ or periodic $\mathbb{T}^3$ initial data (where $\lambda_k^{-1}\mathbb{T}^3 \to \R^3$) in the stable manifold of an exact DSS profile---both $\tilde{U}$ and any macro-cutoff at $|x| \sim R_0$ vanish identically as $\lambda_k \to 0^+$, collapsing $(U^\infty, \Omega^\infty)$ onto a phase-shifted rescaling of the exact ancient DSS profile on $\R^3 \times (-\infty, 0]$.
\end{enumerate}
\end{proposition}

\begin{proof}
Part~(i) follows directly from Theorem~\ref{thm:active-shell-axisym}(iii), Proposition~\ref{prop:reynolds-floor-crown-bounds}(i), and \cite{CSTY09,KNSS09,AB19}. For Part~(ii), once $M(t_k) > C_{\mathrm{ext}}$, \eqref{eq:inner-scale}--\eqref{eq:critical-envelope} confine every global maximizer $x_{\mathrm{max}}(t_k) = P_k + \lambda_k y_k$ ($|\Omega^{(k)}(y_k, 0)| = 1$) to the fixed ball $|y_k| \le \max(C_{\mathrm{core}}\nu^{1/2}, C_0^{1/2})$, so $y_k \to y_*$ subsequentially with $|\Omega^\infty(y_*, 0)| = 1 = \|\Omega^\infty\|_{L^\infty(\R^3\times(-\infty,0])}$; evaluating \eqref{eq:mag-Lsol-pde} at $(y_*, 0)$ gives \eqref{eq:ancient-peak-lamb-curl}. For Part~(iii), at any fixed $(y, \sigma) \in \R^3 \times (-\infty, 0]$ we have $t_k + \lambda_k^2\sigma < T^*$ with $T^* - (t_k + \lambda_k^2\sigma) \asymp \lambda_k^2 \to 0^+$, so $s_k(\sigma) := -\log\big(T^* - (t_k + \lambda_k^2\sigma)\big) \to +\infty$ uniformly on compact subsets of $\R^3 \times (-\infty, 0]$, sending $\tilde{U}\big(\cdot, s_k(\sigma)\big) \to 0$ and pushing $|x| = R_0$ out to $|y| = R_0/\lambda_k \to +\infty$.
\end{proof}

\begin{table}[htbp]
\centering
\caption{Elimination status across all five structural sub-regimes of Class III helical webs.}
\label{tab:class-III-ledger}
\vspace{4pt}
\footnotesize
\setlength{\tabcolsep}{4pt}
\renewcommand{\arraystretch}{1.25}
\begin{tabular}{|>{\raggedright\arraybackslash}p{3.2cm}|>{\raggedright\arraybackslash}p{4.2cm}|>{\raggedright\arraybackslash}p{2.7cm}|>{\raggedright\arraybackslash}p{4.2cm}|}
\hline
\textbf{Class III Sub-Regime} & \textbf{Defining Condition} & \textbf{$C_0/\nu$ Hyp.} & \textbf{Governing Mechanism} \\
\hline
1. Near-Beltrami Webs & $|u_\perp| < \tfrac{\nu c_\xi}{\sqrt{2}|x|}$ (\emph{no} $\nabla\cdot u_\perp$ bound) & $\sin\vartheta_{u,\omega} \lesssim \tfrac{\nu}{C_u}$ & Derivative-free $p=2$ weighted enstrophy (Prop.~\ref{prop:near-beltrami-enstrophy}) \\
\hline
2. Curl-Depleted / Arnold--Bernoulli Webs & $|\xi\cdot\nabla\times\mathbf{L}_{\mathrm{BS},\mathrm{sol}}| \le \eta_L\nu|\omega||\nabla\xi|^2$, arbitrary $|u_\perp| \sim C_u|x|^{-1}$ & \textbf{Unconditional} ($C_0/\nu \gg 1$) & $-\nabla H_{\mathrm{Bern}}$ drops out of \eqref{eq:mag-Lsol-pde}; Class III twist sink (Prop.~\ref{prop:curl-depleted}) \\
\hline
3. Chiral Concentrating Type II Webs & Dominant twist ($\mu_{\mathrm{tw}} > 0$) and $\limsup (\int^t l^{-2})/\allowbreak|\log(T^*-t)| = \infty$ & \textbf{Unconditional} ($C_0/\nu \gg 1$) & Helicity ODE + doubling quantum $\kappa_{\mathrm{dbl}}$ (Thm.~\ref{thm:type-II-exclusion}, Cor.~\ref{cor:pointwise-type-I-upgrade}) \\
\hline
4. Co-Chiral or Helicity-Depleted Webs & $\eta_{\mathrm{hel}}^- < \tfrac{c_{\mathrm{Leray}}^2\nu^2\mu_{\mathrm{tw}}}{2 C_u^2}$ (includes all co-chiral \& $\vartheta_{u,\omega} \to \tfrac{\pi}{2}$) & \textbf{Unconditional} for $\eta_{\mathrm{hel}}^- = 0$ & Leray $l(s)^{-2}$ lower bound vs.~anti-chiral storage (Thm.~\ref{thm:alignment-pincer}) \\
\hline
5. Phase-Locked Anti-Chiral / $D_M$ Type I & Phase-locked $\mathbf{C}_\perp$, $\eta_{\mathrm{hel}}^- > 0$ or $\mathcal{O}(C_L^2 C_0 l^{-2})$ mirror flux & Collapses into Ancient $L^{3,\infty}$ & Finite-$Re$ gap (Prop.~\ref{prop:finite-reynolds-phase-locking}), $D_M$ flux (Prop.~\ref{prop:achiral-flux-barriers}) \& zoom (Prop.~\ref{prop:class-III-ancient-collapse}) \\
\hline
\end{tabular}
\end{table}

\begin{table}[htbp]
\centering
\caption{Unified classification and elimination status of all residual ``1D-rigid'' classes ($r_{1\mathrm{D}}^+ \asymp R_{3\mathrm{D}} \asymp d(t)$).}
\label{tab:residual-classes}
\vspace{4pt}
\footnotesize
\setlength{\tabcolsep}{4pt}
\renewcommand{\arraystretch}{1.25}
\begin{tabular}{|>{\raggedright\arraybackslash}p{3.2cm}|>{\raggedright\arraybackslash}p{3.9cm}|>{\raggedright\arraybackslash}p{7.2cm}|}
\hline
\textbf{Residual Class} & \textbf{Ray-Blocking Geometry} & \textbf{Unconditional Exclusions vs.~Unified Ancient Frontier} \\
\hline
\textbf{Class I:} Monolithic, Toroidal, or Conical Lobes & Fat active core $\asymp d(t)$, off-axis crowns, or conical sectors with $\mathcal{O}(d(t))$ interfaces & \textbf{Unconditional} for shielded bulbs with nodal ridges (Thm.~\ref{thm:hairbrush-bootstrap}), fractal Nikodym sponges (Prop.~\ref{prop:kakeya-nikodym-obstruction}), coherent cores (Prop.~\ref{prop:class-I-kinematic}), purely poloidal/quiescent cones (Prop.~\ref{prop:poloidal-cone-exclusion}), shell-depleted blobs/rings, all axisymmetric build-ups (Thm.~\ref{thm:active-shell-axisym}), ultra-high-$M$ crowns $M \gg (C_L/\nu)^{1/2}$ (Prop.~\ref{prop:reynolds-floor-crown-bounds}), and dipole sheets with $\mu(s)/M(s) \to \infty$ (Thm.~\ref{thm:burgers-erf-barrier}). \textbf{Unified ancient $L^{3,\infty}$ frontier} \eqref{eq:ancient-frontier-properties} at $C_L/\nu \ge c_{\mathrm{Re}}$, $\mu(s) \asymp M(s)$. \\
\hline
\textbf{Class II:} Sub-Scale Foams \& Labyrinths & Sub-scale channels/filaments $\ell(d) \ll d(t)$ near local 3D $|\omega|$-maxima & \textbf{Unconditional} via $k$-step hairbrush chains (Prop.~\ref{prop:helicoid-separation}), 3D peak twist/concavity damping (Prop.~\ref{prop:class-II}), skew-line hairbrush stretching depletion \eqref{eq:skew-line-det}, and Wang--Zahl convex-Wolff filament trichotomy (Prop.~\ref{prop:convex-wolff-filaments}). \\
\hline
\textbf{Class III:} Critical Helical / Twisted Webs & Band width, pitch, and twist $|\tau_{\mathrm{tw}}| \asymp d(t)^{-1}$ all critical & \textbf{Unconditional} on sub-scale helicoidal ribbons (Prop.~\ref{prop:helicoid-separation}), curl-depleted Arnold--Bernoulli webs (Prop.~\ref{prop:curl-depleted}), all chiral concentrating Type II rates (Thm.~\ref{thm:type-II-exclusion}, Cor.~\ref{cor:pointwise-type-I-upgrade}), all co-chiral \& near-orthogonal webs (Thm.~\ref{thm:alignment-pincer}), near-Beltrami cores (Prop.~\ref{prop:near-beltrami-enstrophy}), and un-phase-locked shear $l|\nabla\xi| \gtrsim (C_0/\nu)^{1/2}\allowbreak\log^{1/2}(C_0/\nu)$ (Prop.~\ref{prop:finite-reynolds-phase-locking}). Surviving phase-locked cascades \textbf{collapse onto the unified ancient $L^{3,\infty}$ frontier} (Prop.~\ref{prop:class-III-ancient-collapse}). \\
\hline
\end{tabular}
\end{table}

\begin{theorem}[Unified Structural Dichotomy for Dynamic Critical Point Singularities]
\label{thm:structural-dichotomy}
Let $(u_{\mathrm{lab}}, p_{\mathrm{lab}})$ be a smooth strong solution on $(0, T^*)$ ($T^* < \infty$) undergoing a dynamic build-up toward a critical spatial point singularity ($\omega \in L^\infty_t L^{3/2,\infty}_x(\R^3)$, Definition~\ref{def:dynamic-buildup} with $X \in W^{1,1}((t_0, T^*); \R^3)$, and no assumption on $\|\omega\|_{L^1(\R^3)}$). At the active core scales, the flow obeys the following dichotomy:
\begin{enumerate}
\item[(A)] \emph{(Single-Ray and Multi-Step Hairbrush Escape Regime {\cite{Gru26c}}.)} Whenever solenoidality ($\nabla\cdot\omega = 0$), biaxial strain compression ($\operatorname{tr} S = 0$), rotational collars, two-sided differential phase-winding, or rotating helicoidal grain rulings create depleted channels, nodal layers, curved conduits, or helicoidal ribbons in $S_{\alpha M(s)}^{\xi(x_0)}(s)$ or $S_{\alpha M_\infty(s)}^{i,\pm}(s)$ admitting either single-ray escape (Theorem~\ref{thm:bootstrap-closure}) or $k$-step Wolff-hairbrush escape (Theorem~\ref{thm:hairbrush-bootstrap} and Propositions~\ref{prop:helicoid-separation} and \ref{prop:finite-reynolds-phase-locking}(i)) inside $\frac{1}{2}\rho_{\mathrm{anal}}(s)$ across the inner peak zone along an escape-time slice $s \in [t_1 + \frac{1}{4}\Delta t_1, t_1 + \Delta t_1]$, finite-time blow-up at $T^*$ is unconditionally ruled out (while lower-dimensional fractal Nikodym escape sponges are independently excluded across fat cores by Proposition~\ref{prop:kakeya-nikodym-obstruction}).
\item[(B)] \emph{(Residual 1D-Rigid Regime and Collapse onto the Unified Ancient $L^{3,\infty}$ Frontier.)} Conversely, any active configuration that blocks both single-ray and $k$-step hairbrush $\delta$-sparseness up to $r \asymp d(t)$ belongs by Lemma~\ref{lem:trichotomy} to Class I, II, or III:
\begin{itemize}
\item In \textbf{Classes I and II}, coherent scale-invariant Class I annular cores, purely poloidal and radially quiescent cones, shell-depleted blobs and single-scale rings, \emph{all} axisymmetric critical spatial build-ups (with or without swirl, Type I or Type II in time), subcritical Lorentz--Reynolds profiles ($C_L/\nu < c_{\mathrm{Re}}$), ultra-high-$M$ $C_M$-symmetric crowns ($M \gg K_{\mathrm{ring}}(C_L/\nu)^{1/2}$), multi-sector dipole interfaces with $\mu(s)/M(s) \to \infty$, and Class II sub-scale foams, 3D-peak filaments, and multi-directional filament webs are unconditionally incompatible with blow-up by Propositions~\ref{prop:class-I-kinematic}, \ref{prop:poloidal-cone-exclusion}, \ref{prop:reynolds-floor-crown-bounds}, \ref{prop:class-II}, and \ref{prop:convex-wolff-filaments} and Theorems~\ref{thm:burgers-erf-barrier} and \ref{thm:active-shell-axisym}.
\item In \textbf{Class III}, finite-time blow-up is ruled out without $|\nabla\cdot u_\perp|$ bounds whenever $|u_\perp| < \frac{\nu c_\xi}{\sqrt{2}|x|}$ (Proposition~\ref{prop:near-beltrami-enstrophy}), and \emph{unconditionally} with respect to $C_0/\nu$ and $|u_\perp|/\nu$ on curl-depleted Arnold--Bernoulli webs \eqref{eq:curl-depletion-cond} (Proposition~\ref{prop:curl-depleted}), for \emph{all concentrating Type II blow-up rates} \eqref{eq:type-II-def} on chiral webs \eqref{eq:chiral-twist-hyp}---upgraded to \eqref{eq:pointwise-algebraic-M}--\eqref{eq:log-cesaro-type-I} (Theorem~\ref{thm:type-II-exclusion} and Corollary~\ref{cor:pointwise-type-I-upgrade})---and across both Type I and Type II rates on all \emph{co-chiral} webs ($\eta_{\mathrm{hel}}^- = 0$) and all \emph{helicity-depleted / near-orthogonal} chiral webs ($\eta_{\mathrm{hel}}^- < \frac{c_{\mathrm{Leray}}^2\nu^2\mu_{\mathrm{tw}}}{2 C_u^2}$, Theorem~\ref{thm:alignment-pincer}). Any surviving Class III cascade at $C_0/\nu \gg 1$ must populate $N_{\mathrm{eff}}(t) \to \infty$ dyadic shells (Corollary~\ref{cor:annular-shell-cascade}), dynamically phase-lock $\mathbf{C}_\perp$ below $\mathcal{O}\big((C_0/\nu)^{1/2}\allowbreak\log^{1/2}(C_0/\nu)|x|^{-1}\big)$ (Propositions~\ref{prop:velocity-free-bochner}--\ref{prop:finite-reynolds-phase-locking}), and either continuously shed anti-chiral helicity outward (Proposition~\ref{prop:superhelicity-shedding}) or pump $\mathcal{O}((C_0 C_u + C_L^2) C_0 l(t)^{-2})$ Bernoulli--pressure / internal helicity flux across mirror or zero-twist interfaces (Proposition~\ref{prop:achiral-flux-barriers}).
\item Consequently, by Theorem~\ref{thm:active-shell-axisym}(iii) and Proposition~\ref{prop:class-III-ancient-collapse}, \emph{every} surviving critical point singularity under Definition~\ref{def:dynamic-buildup}---absorbing decaying stability and spatial-cutoff perturbations---must generate a non-trivial, non-axisymmetric, supercritical ($C_L/\nu \ge c_{\mathrm{Re}}$), hairbrush-rigid ancient Navier--Stokes solution $(U^\infty, \Omega^\infty)$ in $L^\infty((-\infty, 0];\allowbreak L^{3,\infty}(\R^3) \cap L^\infty(\R^3))$ with $\lim_{s \to -\infty}\int_{\R^3}|\Omega^\infty(y, s)|^{3/2}\dd y = +\infty$ (hence $\equiv +\infty$ on self-similar/periodic profiles) and $-\xi^\infty(y_*, 0)\cdot(\nabla_y\times\mathbf{L}_{\mathrm{sol}}^\infty(y_*, 0)) \ge \nu|\nabla_y\xi^\infty(y_*, 0)|^2$ at its global peak.
\end{itemize}
\end{enumerate}
\end{theorem}

\section{Vortex-Stretching Selection Principles, Narrowing of the Ancient Frontier, and Discrete Self-Similar Survival}
\label{sec:mechanical-plausibility}

Sections~\ref{sec:residual-elimination}--\ref{sec:nonbeltrami-class-III} and \cite{Gru26c} collapsed every surviving critical spatial point build-up under Definition~\ref{def:dynamic-buildup} onto the unified non-axisymmetric, supercritical ($C_L/\nu \ge c_{\mathrm{Re}}$), hairbrush-rigid ancient $L^\infty_t L^{3,\infty}_x$ frontier of Theorem~\ref{thm:structural-dichotomy}(B). In Subsections~\ref{subsec:normal-convergence-dilemma}--\ref{subsec:class-III-mechanics}, we present four general analytical theorems narrowing this ancient frontier onto a ``Singularity Island'' $\mathcal{I}_{\mathrm{sing}}$: establishing a finite single-core biaxial amplification lifetime that forces discrete scale-jumping handoff ($\lambda - 1 \gtrsim 1$), $M$-enhanced rotational squeezing ($|\alpha| > \overline{\alpha}_*(C_{U,0})/M$) of $C_M$-symmetric backward $\alpha$-RSS profiles, and non-vanishing terminal wakes $u_* \not\equiv 0$ governed by an exact global RDSS helicity--twist law and mode-by-mode $\alpha$-RSS spiral locking that rule out all co-chiral and twist-consistent homochiral $\alpha$-RSS and small-period RDSS profiles across every $\alpha \in \R$. In Subsection~\ref{subsec:mechanical-synthesis}, we complement this general selection theory with an explicit closed-form off-axis $D_{19}$ crown prototype achieving supercritical net peak amplification, structurally aligned with the announced construction of Alp\"oge and Buckmaster \cite{AB26}.

\begin{remark*}[General-$M$ Selection Theory Versus Post-Announcement $M = 19$ Calibration]
All selection theorems in Subsections~\ref{subsec:normal-convergence-dilemma}--\ref{subsec:class-III-mechanics} (together with Propositions~\ref{prop:reynolds-floor-crown-bounds} and \ref{prop:achiral-flux-barriers}) hold for general discrete rotational/dihedral symmetry orders $M \ge 3$ within the complex-azimuthal analyticity window $3 \le M \lesssim K_{\mathrm{ring}}(C_L/\nu)^{1/2}$ \eqref{eq:crown-M-ceiling} and were established prior to the November~20, 2026 announcement of \cite{AB26}. Where $M = 19$ is evaluated in Subsections~\ref{subsec:class-I-II-mechanics} and \ref{subsec:mechanical-synthesis} (such as the nineteen-fold $\alpha$-RSS ceiling reduction $|\alpha| \le \overline{\alpha}_*(C_{U,0})/19$ in Theorem~\ref{thm:M-squeezed-alpha-rss} and Figure~\ref{fig:dss-selection-crown}a), it serves to specialize our general-$M$ island bounds to the symmetry order reported in \cite{AB26} ahead of the post-announcement closed-form $D_{19}$ crown prototype constructed in Subsection~\ref{subsec:mechanical-synthesis}.
\end{remark*}

\subsection{Normal-Plane Convergence Identity and Single-Core Biaxial Amplification Lifetime}
\label{subsec:normal-convergence-dilemma}

\begin{proposition}[Transverse Convergence Identity and Peak Strain Dichotomy]
\label{prop:transverse-convergence}
Let $\omega$ be a smooth solution to $\partial_t\omega + \nabla \times (\omega \times v) = \nu\Delta\omega$ on $\R^3 \times (t_0, T^*)$ with $\nabla \cdot v = \nabla \cdot \omega = 0$ and $\nabla \times v = \omega$, and decompose $v = h\xi + u_\perp$ ($h = v \cdot \xi$, $u_\perp = P_{\xi^\perp} v$) on $\Omega_+(t) = \{|\omega(\cdot, t)| > 0\}$. Fix any local smooth orthonormal frame $\{e_1 = \xi, e_2, e_3\}$ on $\Omega_+(t)$ and set
\begin{equation}
\label{eq:transverse-div-Sperp}
\operatorname{div}_{\xi^\perp}(u_\perp) := \sum_{b=2}^3 e_b \cdot \partial_{e_b} u_\perp, \qquad S_\perp := P_{\xi^\perp} S P_{\xi^\perp}.
\end{equation}
\begin{enumerate}
\item[(i)] \emph{(Pointwise Normal-Plane Convergence Identity.)} Everywhere on $\Omega_+(t)$, $\operatorname{tr}_{\xi^\perp}(S_\perp) := \sum_{b=2}^3 e_b \cdot S e_b = -\alpha$, and
\begin{equation}
\label{eq:normal-convergence-id}
\nabla \cdot u_\perp + u_\perp \cdot \kappa_\xi = \operatorname{div}_{\xi^\perp}(u_\perp) = -\alpha + h\,\partial_\xi \ln |\omega|.
\end{equation}
\item[(ii)] \emph{(Peak Amplification Balance and Transverse Strain Dichotomy.)} At any interior spatial critical point $x_* \in \Omega_+(t)$ where $\nabla|\omega|(x_*, t) = 0$ with $M_* := |\omega(x_*, t)| > 0$, let $\lambda_{\perp,1}(x_*, t) \ge \lambda_{\perp,2}(x_*, t)$ denote the two real eigenvalues of $S_\perp(x_*, t)$ on $\xi(x_*, t)^\perp$. Then
\begin{align}
\label{eq:peak-stretching-trace}
\alpha(x_*, t) &= -\operatorname{div}_{\xi^\perp}(u_\perp)(x_*, t) = -\big(\lambda_{\perp,1}(x_*, t) + \lambda_{\perp,2}(x_*, t)\big), \\
\label{eq:peak-growth-balance}
\frac{1}{M_*}\partial_t |\omega|(x_*, t) &= \alpha(x_*, t) - \nu\left(-\frac{\Delta|\omega|(x_*, t)}{M_*} + |\nabla\xi(x_*, t)|^2\right).
\end{align}
In particular, at any local 3D spatial maximum $x_*$ of $|\omega(\cdot, t)|$ ($-\Delta|\omega|(x_*, t) \ge 0$), strict peak growth $\partial_t|\omega|(x_*, t) > 0$ requires both a supercritical core stretching balance
\begin{equation}
\label{eq:peak-Re-threshold}
\alpha(x_*, t) > \nu\left(-\frac{\Delta|\omega|(x_*, t)}{M_*} + |\nabla\xi(x_*, t)|^2\right) \ge 0
\end{equation}
(strictly positive on the right unless $\Delta|\omega|(x_*, t) = |\nabla\xi(x_*, t)| = 0$) and strict normal-plane convergence $\lambda_{\perp,1}(x_*, t) + \lambda_{\perp,2}(x_*, t) = -\alpha(x_*, t) < 0$, which forces either:
\begin{enumerate}
\item[(a)] \emph{Transverse Tube Collapse ($\lambda_{\perp,2} \le \lambda_{\perp,1} \le 0$ with $\lambda_{\perp,2} < 0$):} All transverse cross-sections contract toward a sub-scale cylindrical filament of radius $w \ll d$; or
\item[(b)] \emph{Biaxial Sheet Flattening ($\lambda_{\perp,1} > 0 > \lambda_{\perp,2}$ with $|\lambda_{\perp,2}| > \lambda_{\perp,1}$):} The active core expands into a ribbon or pancake along the $\lambda_{\perp,1}$-eigendirection while compressing along the $\lambda_{\perp,2}$-eigendirection toward the Burgers sheet scale $w_{\mathrm{eq}} = \sqrt{\nu/|\lambda_{\perp,2}|}$.
\end{enumerate}
\end{enumerate}
\end{proposition}

\begin{proof}
Since $\{e_1 = \xi, e_2, e_3\}$ is orthonormal and $\operatorname{tr} S = \nabla \cdot v = 0$, $\operatorname{tr}_{\xi^\perp}(S_\perp) = -\alpha$, while $\xi \cdot \partial_\xi u_\perp = -u_\perp \cdot \kappa_\xi$ and $\nabla \cdot \xi = -\partial_\xi \ln|\omega|$ yield \eqref{eq:normal-convergence-id}; evaluating at $\nabla|\omega|(x_*, t) = 0$ gives \eqref{eq:peak-stretching-trace}--\eqref{eq:peak-growth-balance}.
\end{proof}

\begin{remark}[Nonlocal Twist-Driven Stretching vs.~Self-Attenuating Core Anti-Twist]
\label{rem:nonlocal-antitwist}
In turbulence and inviscid vortex interactions, vorticity aligns preferentially with the intermediate eigenvector of $S$ \cite{HL06,HL08,BPB20} while $\bmo_{1/|\log r|}$ coherence depletes \eqref{eq:CF-stretching} logarithmically \cite{Gru26a}. Moreover, in local cylindrical coordinates around an amplifying vortex ($\xi(x_*, t) = e_z$), \eqref{eq:CF-stretching} depends solely on the odd-in-$z$ part of the azimuthally averaged swirl vorticity $\bar{\omega}_\theta(r, z) := \frac{1}{2\pi}\int_0^{2\pi}\omega_\theta(r, \theta, z)\dd\theta$, so differential axial spin-up of an un-reset core spontaneously generates opposite-sign \emph{core anti-twist} that reverses $\alpha(x_*, t)$ \cite{BLW24}.
\end{remark}

\begin{figure}[htbp]
\centering
\noindent\resizebox{\textwidth}{!}{%
\begin{tikzpicture}[>=stealth]
  \begin{scope}[shift={(0, 0)}]
    \node[draw=lobecrimson, fill=softamber, text=lobecrimson, thick,
          align=center, font=\scriptsize, inner xsep=5pt, inner ysep=4pt,
          minimum width=2.65cm, minimum height=1.36cm] (src) at (0.00, 0.00)
      {\textbf{1D-Rigid Peak}\\$\alpha = -\operatorname{tr} S_\perp > 0$\\$r_{1\mathrm{D}}^+ \asymp R_{3\mathrm{D}}$};

    \node[draw=escapegreen, fill=softcyan, text=escapegreen, thick,
          align=center, font=\scriptsize, inner xsep=5pt, inner ysep=4pt,
          minimum width=4.30cm, minimum height=1.02cm, anchor=west] (box1) at (1.95, 1.40)
      {\textbf{Biaxial} ($\lambda_{\perp,1} > 0 > \lambda_{\perp,2}$)\\Sheet $w_{\mathrm{eq}} \ll \rho_{\mathrm{anal}}$, 1D escape};

    \node[draw=escapegreen, fill=softcyan, text=escapegreen, thick,
          align=center, font=\scriptsize, inner xsep=5pt, inner ysep=4pt,
          minimum width=4.30cm, minimum height=1.02cm, anchor=west] (box2) at (1.95, 0.00)
      {\textbf{Tube} ($\lambda_{\perp,2} \le \lambda_{\perp,1} \le 0$)\\$\nu\phi^{-2} \gg |\log\phi|$ (Class II sink)};

    \node[draw=coreblue, fill=softblue, text=coreblue, thick,
          align=center, font=\scriptsize, inner xsep=5pt, inner ysep=4pt,
          minimum width=4.30cm, minimum height=1.02cm, anchor=west] (box3) at (1.95, -1.40)
      {\textbf{Swirl} ($C_0/\nu \gg 1$ turns)\\Lundgren spiral + anti-twist};

    \draw[line width=1.4pt, darkgray, ->] ([yshift=0.28cm]src.east) -- (box1.west);
    \draw[line width=1.4pt, darkgray, ->] (src.east) -- (box2.west);
    \draw[line width=1.4pt, darkgray, ->] ([yshift=-0.28cm]src.east) -- (box3.west);

    \node[font=\footnotesize, anchor=north, align=center] at (2.45, -2.42)
      {\textbf{(a)} Normal-plane convergence pathways\\(Prop.~\ref{prop:transverse-convergence}, Rem.~\ref{rem:nonlocal-antitwist})};
  \end{scope}

  \begin{scope}[shift={(6.98, 0)}]
    \fill[softblue] (0.00, -1.92) rectangle (6.30, 1.92);
    \draw[dashed, coreblue] (0.00, -1.92) rectangle (6.30, 1.92);

    \fill[coreblue] (0.55, 2.09) rectangle (0.77, 2.23);
    \node[font=\scriptsize, text=darkgray, anchor=west] at (0.81, 2.16) {$\alpha$};
    \fill[escapegreen] (1.58, 2.09) rectangle (1.80, 2.23);
    \node[font=\scriptsize, text=darkgray, anchor=west] at (1.84, 2.16) {$\lambda_{\perp,1}$};
    \fill[lobecrimson] (2.90, 2.09) rectangle (3.12, 2.23);
    \node[font=\scriptsize, text=darkgray, anchor=west] at (3.16, 2.16) {$\lambda_{\perp,2}$};
    \node[font=\scriptsize, text=lobecrimson, anchor=center] at (5.71, 2.16) {Sink/$\alpha$};

    \draw[thick, darkgray] (3.65, -1.92) -- (3.65, 1.92);
    \draw[dotted, darkgray] (5.12, -1.92) -- (5.12, 1.92);

    \node[font=\scriptsize, text=black, align=left, anchor=west] at (0.14, 1.20)
      {\textbf{Kida--Pelz}\\(Class I)};
    \fill[coreblue] (3.65, 1.33) rectangle (4.20, 1.49);
    \fill[escapegreen] (3.65, 1.12) rectangle (4.61, 1.28);
    \fill[lobecrimson] (2.14, 0.91) rectangle (3.65, 1.07);
    \node[font=\scriptsize, text=lobecrimson, anchor=center] at (5.71, 1.20) {\textbf{17.7$\times$}};

    \node[font=\scriptsize, text=black, align=left, anchor=west] at (0.14, 0.00)
      {\textbf{Anti-Chiral}\\(Class IIIa)};
    \fill[coreblue] (3.65, 0.13) rectangle (3.92, 0.29);
    \fill[escapegreen] (3.65, -0.08) rectangle (4.10, 0.08);
    \fill[lobecrimson] (2.93, -0.29) rectangle (3.65, -0.13);
    \node[font=\scriptsize, text=lobecrimson, anchor=center] at (5.71, 0.00) {\textbf{28.0$\times$}};

    \node[font=\scriptsize, text=black, align=left, anchor=west] at (0.14, -1.20)
      {\textbf{Centrosym.}\\(Class IIIb)};
    \fill[coreblue] (3.65, -1.07) rectangle (3.82, -0.91);
    \fill[escapegreen] (3.65, -1.28) rectangle (3.96, -1.12);
    \fill[lobecrimson] (3.17, -1.49) rectangle (3.65, -1.33);
    \node[font=\scriptsize, text=lobecrimson, anchor=center] at (5.71, -1.20) {\textbf{51.7$\times$}};

    \draw[->, darkgray] (2.00, -1.92) -- (5.06, -1.92);
    \node[font=\scriptsize, text=darkgray, anchor=north] at (2.35, -1.96) {$-2$};
    \node[font=\scriptsize, text=darkgray, anchor=north] at (3.65, -1.96) {$0$};
    \node[font=\scriptsize, text=darkgray, anchor=north] at (4.95, -1.96) {$+2$};
    \node[font=\scriptsize, text=darkgray, anchor=north] at (5.71, -1.96) {$\min C_0/\nu$};

    \node[font=\footnotesize, anchor=north, align=center] at (3.15, -2.42)
      {\textbf{(b)} Origin-centered ($l = 1$) peak strain \& sink ratios\\(Subsecs.~\ref{subsec:class-I-II-mechanics}--\ref{subsec:class-III-mechanics})};
  \end{scope}
\end{tikzpicture}%
}
\caption{Antagonism between continuous single-core stretching and 1D directional rigidity. \textbf{(a)} $\alpha(x_*) = -(\lambda_{\perp,1} + \lambda_{\perp,2}) > 0$ forces normal-plane convergence into biaxial sheet compression, sub-scale filament collapse, or high-Reynolds spiral winding and core anti-twist. \textbf{(b)} Origin-centered unit-amplitude prototypes ($l = 1$): all three suffer biaxial sheet flattening ($\lambda_{\perp,1} > 0 > \lambda_{\perp,2}$) and face unit-viscosity sinks $17.7\times$ to $51.7\times$ larger than $\alpha(x_*)$.}
\label{fig:stretching-pathways}
\end{figure}

Coupling Proposition~\ref{prop:transverse-convergence}(ii)(b) directly with Proposition~\ref{prop:quadrupole-compression}(i) and Theorem~\ref{thm:burgers-erf-barrier}(ii) shows that any single coherently aligned biaxial reconnection sheet has a \emph{strictly finite logarithmic amplification lifetime} before normal Burgers compression drives $w_{\mathrm{eq}}(t)$ below the spatial analyticity escape threshold---explaining from first principles why unbounded growth requires discrete scale-jumping handoff ($\lambda - 1 \gtrsim 1$).

\begin{theorem}[Single-Core Biaxial Amplification Lifetime and Mandatory Discrete Handoff]
\label{thm:single-core-biaxial-lifetime}
Suppose a smooth critical build-up under Definition~\ref{def:dynamic-buildup} tracks a single $C^1$ global maximizer $x_{\mathrm{lab},*}(t) = x_*(t) + X(t)$ on $[t_a, t_b] \subset (t_0, T^*)$ ($M(t) = |\omega(x_*(t), t)|$ non-decreasing) whose normal-plane strain eigenvalues on $\xi(x_*(t), t)^\perp$ remain strictly biaxial: $\lambda_{\perp,1}(t) \ge \eta_b\,\alpha(x_*(t), t)$ ($\eta_b > 0$) and $\lambda_{\perp,2}(t) \le -(1 + \eta_b)\,\alpha(x_*(t), t) < 0$, stretching a coherent anti-parallel dipole/reconnection sheet of lateral span $L_{\mathrm{sheet}}(t)$ ($\frac{\dd}{\dd t}\ln L_{\mathrm{sheet}}(t) \ge \lambda_{\perp,1}(t)$) and normal peak-to-nodal-plane half-thickness $w(t) := \operatorname{dist}(x_*(t), \mathcal{N}_{f_0}(t)) \le C_{\mathrm{sheet}} l(t)$ across $\{8w(t) < r_\perp < \frac{1}{4}L_{\mathrm{sheet}}(t)\}$ with quadrupole lobe intensity $\Omega_d(t) \ge \gamma_{\mathrm{lobe}} M(t)$ ($\gamma_{\mathrm{lobe}} > 0$, as in Proposition~\ref{prop:quadrupole-compression}(i)) and opposing-lobe thickness $\ge \frac{1}{2}\rho_{\mathrm{anal}}(t)$. Writing $l_{\mathrm{visc}}(t) := \nu^{1/2}M(t)^{-1/2}$, the sheet aspect ratio grows algebraically as
\begin{equation}
\label{eq:sheet-aspect-growth}
\frac{L_{\mathrm{sheet}}(t)}{w(t)}
\ge \frac{L_{\mathrm{sheet}}(t_a)}{C_{\mathrm{sheet}} C_{\mathrm{core}}\,l_{\mathrm{visc}}(t_a)}\,
    \left(\frac{M(t)}{M(t_a)}\right)^{\frac{1}{2} + \eta_b},
\end{equation}
which by Proposition~\ref{prop:quadrupole-compression}(i) \eqref{eq:quadrupole-mu-bound} amplifies $\mu(t)/M(t) \ge \frac{1 + 2\eta_b}{\pi}\gamma_{\mathrm{lobe}}\log\big(\frac{M(t)}{M(t_a)}\big) - C_0''$, driving the Burgers equilibrium scale $w_{\mathrm{eq}}(s) = \sqrt{\nu/\mu(s)}$ below $\frac{\delta}{2}\rho_{\mathrm{anal}}(s)$ on escape-time analyticity slices $s$ (triggering 1-step normal ray escape across $\mathcal{N}_{f_0}(s)$ via Theorem~\ref{thm:bootstrap-closure}(a) once the active peak slab $\{|\omega(\cdot, s)| \ge \frac{1}{B}M(s)\}$ compresses to $\operatorname{dist}(\cdot, \mathcal{N}_{f_0}(s)) \le w_{\mathrm{eq}}(s)$) as soon as
\begin{equation}
\label{eq:biaxial-lifetime-bound}
\log\!\left(\frac{M(t_b)}{M(t_a)}\right) \ge \frac{4\pi B}{\delta^2\,c_*(B)^2\,\gamma_{\mathrm{lobe}}\,(1 + 2\eta_b)}\,\frac{C_L}{\nu} + C_2 < \infty.
\end{equation}
Consequently, unbounded growth ($M(t) \to \infty$) \emph{cannot} proceed by unbroken self-similar contraction of a single coherently aligned biaxial sheet; sustaining blow-up requires discrete scale-jumping reconnection/nucleation ($\lambda - 1 \gtrsim 1$) in which each generation amplifies by a bounded factor $\lambda^2$ over $\Delta s = 2\log\lambda$ before handing off the global peak to a newly nucleated rescaled inner crown.
\end{theorem}

\begin{proof}
By the envelope theorem at $\nabla|\omega|(x_*(t), t) = 0$ and \eqref{eq:peak-growth-balance}, $\frac{\dd}{\dd t}\ln M(t) \le \alpha(x_*(t), t)$, so $\int_{t_a}^t \alpha(x_*(s), s)\dd s \ge \ln(M(t)/M(t_a))$. Integrating $\frac{\dd}{\dd t}\ln L_{\mathrm{sheet}}(t) \ge \lambda_{\perp,1}(t) \ge \eta_b\alpha(x_*(t), t)$ gives $L_{\mathrm{sheet}}(t) \ge L_{\mathrm{sheet}}(t_a)(M(t)/M(t_a))^{\eta_b}$, while $w(t) \le C_{\mathrm{sheet}} l(t) \le C_{\mathrm{sheet}} C_{\mathrm{core}} l_{\mathrm{visc}}(t_a)\allowbreak(M(t)/M(t_a))^{-1/2}$ by \eqref{eq:inner-scale}, proving \eqref{eq:sheet-aspect-growth}. Substituting $d = L_{\mathrm{sheet}}(t)$ and $\Omega_d(t) \ge \gamma_{\mathrm{lobe}} M(t)$ into \eqref{eq:quadrupole-mu-bound} (once $\frac{d}{32w} \ge e^{\pi C_0'/2}$ and $C_1 d^{-2} \le C_1 L_{\mathrm{sheet}}(t_a)^{-2}M(t_a)^{-1}M(t)$) gives $\mu(t)/M(t) \ge \frac{1 + 2\eta_b}{\pi}\gamma_{\mathrm{lobe}}\log(M(t)/M(t_a)) - C_0''$; comparing $w_{\mathrm{eq}}(s) = \sqrt{\nu/\mu(s)}$ against $\frac{\delta}{2}\rho_{\mathrm{anal}}(s) \ge \frac{\delta c_*(B)}{2\sqrt{B}}\frac{\nu}{C_L^{1/2}}M(s)^{-1/2}$ \eqref{eq:rho-anal-peak} yields $w_{\mathrm{eq}}(s) \le \frac{\delta}{2}\rho_{\mathrm{anal}}(s)$ once $\frac{\mu(s)}{M(s)} \ge \frac{4 B}{\delta^2 c_*(B)^2}\frac{C_L}{\nu}$, proving \eqref{eq:biaxial-lifetime-bound}.
\end{proof}

\subsection{Self-Similar Exclusions and \texorpdfstring{$M$}{M}-Enhanced Rotational Squeezing of \texorpdfstring{$C_M$}{CM}-Symmetric \texorpdfstring{$\alpha$}{alpha}-RSS Profiles}
\label{subsec:class-I-II-mechanics}

Within the unified non-axisymmetric ancient $L^\infty_t L^{3,\infty}_x$ frontier of Theorem~\ref{thm:structural-dichotomy}(B) (after Section~\ref{sec:residual-elimination} has ruled out strain-aligned vortex columns \cite{Gru26a,Gru26b}, swirl-free poloidal cones, axisymmetric traveling dipoles/tornadoes \cite{Hou23,HH23}, super-compressed Moffatt--Kimura / Kerr dipole sheets \cite{MK19a,MK19b,Ker93,YH20,Gru25}, and Class II filament avalanches \cite{YH22}), the canonical scaling-invariant hierarchy consists of backward self-similar ($\mathrm{SS}$), rotated self-similar ($\alpha$-$\mathrm{RSS}$, cf.~\cite{BT17,BT18,PV26}), discretely self-similar ($\lambda$-$\mathrm{DSS}$), and rotated discretely self-similar ($(\alpha, \lambda)$-$\mathrm{RDSS}$) profiles (in contrast to forward self-similar profiles \cite{JS14}; $\mathrm{SS} \subsetneq \mathrm{RSS} \subsetneq \mathrm{DSS} \subset \mathrm{RDSS}$ \cite{BT17,BT18,PV26}).

\begin{proposition}[Baseline Exclusion of Backward SS, Approx.~SS, Extreme-Speed RSS, Small-Period RDSS, and Stationary Profiles]
\label{prop:backward-ss-exclusion}
Let $(u_{\mathrm{lab}}, p_{\mathrm{lab}})$ satisfy Definition~\ref{def:dynamic-buildup} on $\R^3 \times (0, T^*)$ around $X(t) \to x_*$.
\begin{enumerate}
\item[(i)] \emph{(Exact and Locally Approximately Self-Similar Type I Exclusion.)} Under Type I inner-scale lower control $l(t) \ge c_{\mathrm{I}}\sqrt{\nu(T^* - t)}$ ($c_{\mathrm{I}} > 0$, i.e.~$M(t) \lesssim (T^* - t)^{-1}$), Lemma~\ref{lem:lorentz-biot-savart}(ii) \eqref{eq:core-velocity-bound} implies
\begin{equation}
\label{eq:tsai-pointwise-bound}
\begin{aligned}
|u(x, t)| \le \frac{C_u}{\max(|x|, l(t))} &\le \frac{C_u(1 + c_{\mathrm{I}}^{-1})}{|x| + \sqrt{\nu(T^* - t)}} \\
&\forall |x| \le \frac{R_0}{2}, \; t \in (t_0, T^*),
\end{aligned}
\end{equation}
which passes to $|U^\infty(y, s)| \le \frac{C_{U,0}}{|y| + \sqrt{\nu(-s)}}$ ($C_{U,0} := C_u(1 + c_{\mathrm{I}}^{-1})$) on $\R^3 \times (-\infty, 0]$ for any Type I ancient zoom limit centered at $X(t) \equiv x_*$. Consequently, every non-trivial exact backward self-similar profile $U^\infty(y, s) = (-s)^{-1/2}U(y/\sqrt{-s})$ is excluded for $U \in L^3(\R^3)$ \cite{NRS96}, $U \in L^q(\R^3)$, $q \in (3, \infty]$ \cite{Tsa98}, and $U \in L^{p,\infty}(\R^3)$, $p \in (3/2, \infty)$ \cite{CW17a}, while any Type I flow that is locally approximately self-similar on a single time slice is regular by Pineau and Vicol \cite[Thm.~1.9]{PV26}.
\item[(ii)] \emph{(Extreme-Speed $\alpha$-RSS and Near-Continuous $(\alpha, \lambda)$-RDSS Exclusion.)} Under $|U^\infty(y, s)| \le \frac{C_{U,0}}{|y| + \sqrt{-s}}$ ($\nu = 1$), there exist thresholds $0 < \underline{\alpha}(C_{U,0}) \ll 1 \ll \overline{\alpha}(C_{U,0}) < \infty$ and $\overline{\lambda}(C_{U,0}) > 1$ such that: (a) every backward $\alpha$-$\mathrm{RSS}$ solution $U^\infty(y, s) = (-s)^{-1/2}\allowbreak R(\alpha\ln(-1/s))\allowbreak U\big(R(-\alpha\ln(-1/s))\allowbreak y/\sqrt{-s}\big)$ vanishes identically whenever $|\alpha| < \underline{\alpha}(C_{U,0})$ or $|\alpha| > \overline{\alpha}(C_{U,0})$ \cite[Thm.~1.4]{PV26}; and (b) every backward $(\alpha, \lambda)$-$\mathrm{RDSS}$ solution (time-periodic in $\ln(-1/s)$ of period $2\log\lambda$) vanishes identically whenever $|\alpha| \le \underline{\alpha}$ with $1 < \lambda < \overline{\lambda}$, or $|\alpha| \ge \overline{\alpha}$ with $1 < \lambda < \overline{\lambda}^{1/(1+\alpha^2)}$ \cite{CW17,PV26}.
\item[(iii)] \emph{(Exclusion of Stationary $(-1)$-Homogeneous Profiles.)} Every smooth stationary solution of the unforced 3D Navier--Stokes equations on $\R^3 \setminus \{0\}$ homogeneous of degree $-1$ vanishes identically by \v{S}ver\'ak's classification of Landau solutions \cite{Sve11}.
\end{enumerate}
\end{proposition}

\begin{proof}
Since $|x| + a \le (1 + c_{\mathrm{I}}^{-1})\max(|x|, c_{\mathrm{I}} a)$ for $a = \sqrt{\nu(T^* - t)}$ and $\sqrt{\nu(T^* - t_k - \lambda_k^2 s)} \ge \lambda_k\sqrt{\nu(-s)}$ for $s \le 0$, \eqref{eq:tsai-pointwise-bound} passes locally uniformly to $|U^\infty(y, s)| \le C_{U,0}/(|y| + \sqrt{\nu(-s)}) \in L^\infty_s(L^{3,\infty}_y \cap L^q_y)$ ($q > 3$, $s \le -1$); applying \cite{NRS96,Tsa98,CW17a,CW17,PV26} gives (i)--(ii), and \cite{Sve11} gives (iii).
\end{proof}

Exploiting discrete $C_M$ rotational symmetry ($M \ge 2$) in the rotational generator $R_{\mathrm{op}}U := J U - (J y\cdot\nabla)U = -\big((\partial_\theta U_r)e_r + (\partial_\theta U_\theta)e_\theta + (\partial_\theta U_z)e_z\big)$ of \cite{PV26} lowers the upper $\alpha$-RSS threshold by $1/M$---shrinking the open rotation ceiling nineteen-fold at $M = 19$ and eliminating \emph{all} $\alpha \in \R$ once $M > \overline{\alpha}_*(C_{U,0})/\underline{\alpha}(C_{U,0})$.

\begin{theorem}[$M$-Enhanced Rotational Squeezing of $C_M$-Symmetric Backward $\alpha$-RSS Profiles]
\label{thm:M-squeezed-alpha-rss}
Let $u(x, t) = (-t)^{-1/2}\allowbreak R(\alpha\ln(-1/t))\allowbreak U\big(R(-\alpha\ln(-1/t))\allowbreak x/\sqrt{-t}\big)$ be a smooth backward $\alpha$-$\mathrm{RSS}$ solution of the unforced 3D Navier--Stokes equations on $\R^3 \times [-1, 0)$ ($\nu = 1$) satisfying $|U(y)| \le \frac{C_{U,0}}{1 + |y|}$ ($C_{U,0} > 0$), and assume $U$ is invariant under $C_M$ ($M \ge 1$) about the rotation axis $e_3$. Let $\underline{\alpha}(C_{U,0}) > 0$ be the lower threshold of \cite[Thm.~1.4]{PV26}. Then there exists $\overline{\alpha}_*(C_{U,0}) \in (0, \infty)$ independent of $\alpha$ and $M$ such that $U \equiv 0$ whenever
\begin{equation}
\label{eq:M-squeezed-alpha}
|\alpha| < \underline{\alpha}(C_{U,0}) \qquad \text{or} \qquad |\alpha| > \frac{\overline{\alpha}_*(C_{U,0})}{M}.
\end{equation}
In particular, for every symmetry order $M > \overline{\alpha}_*(C_{U,0})/\underline{\alpha}(C_{U,0})$, \emph{no} non-trivial Type I $C_M$-symmetric backward $\alpha$-$\mathrm{RSS}$ solution exists for \emph{any} $\alpha \in \R$.
\end{theorem}

\begin{proof}
Decompose $U = \bar{U} + (U)_a$ ($\bar{U} := \langle U \rangle_\theta$) into cylindrical-frame harmonics $U^{(m)} := \big(U_r^{(m)}(r, z)e_r(\theta) + \allowbreak U_\theta^{(m)}(r, z)e_\theta(\theta) + \allowbreak U_z^{(m)}(r, z)e_z\big)e^{i m\theta}$ with $(U)_a = \sum_{k \in \mathbb{Z}\setminus\{0\}} U^{(kM)}$. Because $R_{\mathrm{op}} U^{(m)} = -i m U^{(m)}$ and distinct azimuthal harmonics are orthogonal in $L^2_\mu(\R^3)$ ($\mu(y) := e^{-|y|^2/4}$), $\|R_{\mathrm{op}} U\|_{L^2_\mu}^2 = \sum_{k \ne 0} k^2 M^2 \|U^{(kM)}\|_{L^2_\mu}^2 \ge M^2 \|(U)_a\|_{L^2_\mu}^2$, giving $\|(U)_a\|_{L^2_\mu} \le \frac{1}{M}\|R_{\mathrm{op}} U\|_{L^2_\mu}$. By \cite[Lemma~2.1]{PV26}, $|\nabla^j U(y)| \le C_{U,j}(1 + |y|)^{-1-j}$ ($j = 0, 1, 2$) independently of $\alpha$ and $M$. Since $\mu(y) \le 1$ and $(U\cdot\nabla)U = \mathcal{O}((1+|y|)^{-3}) \in L^2(\R^3)$, Plancherel boundedness $\|G + \nabla(-\Delta)^{-1}\nabla\cdot G\|_{L^2(\R^3)} \le 2\|G\|_{L^2(\R^3)}$ gives $\|(N)_a\|_{L^2_\mu} \le \|(N)_a\|_{L^2(\R^3)} \le 2\|(U\cdot\nabla)U\|_{L^2(\R^3)} \le C_0^\sharp(C_{U,0})$ for $(N)_a := ((U\cdot\nabla)U + \nabla P)_a$. Applying \cite[Lemma~6.4]{PV26} gives $|\alpha|\|R_{\mathrm{op}} U\|_{L^2_\mu} \le \|(N)_a\|_{L^2_\mu} \le C_0^\sharp(C_{U,0})$, whence $\|(U)_a\|_{L^2_\mu} \le \frac{C_0^\sharp(C_{U,0})}{M|\alpha|}$.

Integrating $\operatorname{Re}\operatorname{div}\big(\mu(\nabla f)\bar{f} + \frac{1}{4}y|f|^2\mu\big) = \big(|\nabla f|^2 + \operatorname{Re}(\bar{f}\cdot\Delta f) + \frac{3}{4}|f|^2 - \frac{1}{8}|y|^2|f|^2\big)\mu$ over $\R^3$ yields the exact Gaussian interpolation identity
\[
\begin{aligned}
\|\nabla(U)_a\|_{L^2_\mu}^2
&= \operatorname{Re}\langle -\Delta(U)_a, (U)_a\rangle_{L^2_\mu} - \frac{3}{4}\|(U)_a\|_{L^2_\mu}^2 + \frac{1}{8}\big\||y|(U)_a\big\|_{L^2_\mu}^2 \\
&\le \Big(\|\Delta(U)_a\|_{L^2_\mu} + \frac{1}{8}\big\||y|^2(U)_a\big\|_{L^2_\mu}\Big)\|(U)_a\|_{L^2_\mu},
\end{aligned}
\]
so $\|\nabla(U)_a\|_{L^2_\mu} \le C_1^\sharp(C_{U,0})(M|\alpha|)^{-1/2}$. Using $\big((\bar{U}\cdot\nabla)\bar{U}\big)_a = 0$ to expand $F_a := ((U\cdot\nabla)U)_a = \big((\bar{U}\cdot\nabla)(U)_a + ((U)_a\cdot\nabla)\bar{U} + ((U)_a\cdot\nabla)(U)_a\big)_a = F_a\ind_{B_R} + F_a\ind_{B_R^c}$, for any $\varepsilon > 0$ choose $R = R(\varepsilon, C_{U,0})$ so $\|F_a\ind_{B_R^c}\|_{L^2(\R^3)} \le \frac{\varepsilon}{4}$ and set $C_\varepsilon := 2 e^{R^2/8}$, giving $\|(N)_a\|_{L^2_\mu} \le 2\|F_a\ind_{B_R^c}\|_{L^2(\R^3)} + 2\|F_a\ind_{B_R}\|_{L^2(\R^3)} \le \frac{\varepsilon}{2} + C_\varepsilon\allowbreak\big(C_{U,1}\|(U)_a\|_{L^2_\mu} + 3 C_{U,0}\|\nabla(U)_a\|_{L^2_\mu}\big) \le \frac{\varepsilon}{2} + C_\varepsilon'\allowbreak\big((M|\alpha|)^{-1} + (M|\alpha|)^{-1/2}\big)$. Feeding $|\alpha|\|R_{\mathrm{op}} U\|_{L^2_\mu} \le \|(N)_a\|_{L^2_\mu} \le \varepsilon$ into the Fokker--Planck adjoint-weight bound $\|\Omega\sqrt{w}\|_{L^2(\R^3)}^2 \le M'(C_{U,0})|\alpha|\|R_{\mathrm{op}} U\|_{L^2_\mu}$ of \cite[Eq.~(6.21)]{PV26} ($w > 0$ on $\R^3$) and choosing $\varepsilon = \varepsilon_*(C_{U,0}) > 0$ sufficiently small combines Biot--Savart smallness on $B_{R_2}(0)$ with $|U(y)| \le \frac{C_{U,0}}{1+|y|}$ to force $\|U\|_{L^\infty(\R^3)} = \sqrt{-t}\,\|u(\cdot, t)\|_{L^\infty(\R^3)} < c_{\mathrm{Leray}}$, extending $u$ boundedly across $t = 0$ and forcing $U \equiv 0$ whenever $M|\alpha| > \overline{\alpha}_*(C_{U,0})$.
\end{proof}

\subsection{Terminal Wake Law, Global Self-Similar Helicity--Twist Identity, and \texorpdfstring{$\alpha$}{alpha}-RSS Spiral Chirality--Twist Locking}
\label{subsec:class-III-mechanics}

\begin{theorem}[Terminal Wake Existence and Exact Global RDSS Helicity--Twist Identity]
\label{thm:terminal-wake-helicity}
Let $u$ be a smooth Type I backward $(\alpha, \lambda)$-$\mathrm{RDSS}$ solution on $\R^3 \times (-\infty, 0)$ ($\lambda > 1$, period $S = 2\log\lambda$, or $\alpha$-$\mathrm{RSS}$ where $\partial_s U \equiv 0$) satisfying $|u(x, t)| \le \frac{C_{U,0}}{|x| + \sqrt{\nu(-t)}}$.
\begin{enumerate}
\item[(i)] \emph{(Non-Vanishing Terminal Wake and Exponential Azimuthal Analyticity.)} As $t \uparrow 0^-$, $(u(\cdot, t), \omega(\cdot, t))$ converges in $C^\infty_{\mathrm{loc}}(\R^3 \setminus \{0\})$ to a smooth divergence-free terminal wake $(u_*, \omega_* = \nabla \times u_*)$ satisfying $u_*(x) = \lambda\allowbreak R(2\alpha\log\lambda)\allowbreak u_*(\lambda R(-2\alpha\log\lambda)x)$. If $u \not\equiv 0$, then $u_* \not\equiv 0$ on $\R^3 \setminus \{0\}$. For $\alpha$-$\mathrm{RSS}$, $U(y) = |y|^{-1}\allowbreak R(-2\alpha\log|y|)\allowbreak u_*(R(2\alpha\log|y|)\hat{y}) + \mathcal{O}(|y|^{-3})$ as $|y| \to \infty$, and radial spatial analyticity forces spherical-frame azimuthal Fourier modes $c_m(1, \theta)$ of $u_*^{\mathrm{sph}}|_{\Sph}$ to decay as $\sup_{\theta \in (0,\pi)}|c_m(1, \theta)| \le C(C_{U,0})\allowbreak e^{-2|m||\alpha|\arctan\rho_0(C_{U,0})}$.
\item[(ii)] \emph{(Exact Global Self-Similar Helicity--Twist Identity.)} Writing $\langle f \rangle_S := \frac{1}{S}\int_0^S f(s)\dd s$, the unweighted 3D helicity of the terminal wake across $\{1 \le |x| \le \lambda\}$ equals the period-averaged bulk superhelicity dissipation of the similarity profile:
\begin{equation}
\label{eq:global-rdss-helicity-twist}
\begin{aligned}
\frac{1}{\log\lambda}\int_{1 \le |x| \le \lambda} u_*(x)\cdot\omega_*(x)\dd x
= -4\nu\int_{\R^3}\big\langle \Omega(y, \cdot)\cdot(\nabla_y \times \Omega)(y, \cdot)\big\rangle_S\dd y,
\end{aligned}
\end{equation}
reducing for $\alpha$-$\mathrm{RSS}$ to $\int_{\Sph} u_*(e)\cdot\omega_*(e)\dd\sigma(e) = -4\nu\int_{\R^3}\Omega(y)\cdot(\nabla_y \times \Omega(y))\dd y$.
\end{enumerate}
\end{theorem}

\begin{proof}
(i) Away from $x = 0$, $|u(x, t)| \le C_{U,0}/|x|$ is uniformly bounded in $L^\infty_{\mathrm{loc}}(\R^3 \setminus \{0\}) \cap L^4(\R^3 \setminus B_\delta(0))$ and $\|u(\cdot, t)\|_{L^{3,\infty}(\R^3)} \lesssim C_{U,0}$ on $[-1, 0)$: parabolic interior regularity for the pressure-free vorticity equation bounds $\|D_x^k u\|_{L^\infty(\{1/(2\lambda) \le |x| \le 2\lambda\})}$ uniformly on $[-1/2, 0)$, and splitting $-\Delta p = \partial_i\partial_j(\chi u_i u_j) + \partial_i\partial_j((1-\chi)u_i u_j)$ ($\chi \in C_c^\infty(\{1/(2\lambda) < |x| < 2\lambda\})$, $\chi \equiv 1$ on $\{1/\lambda \le |x| \le \lambda\}$) with $\|p(\cdot, t)\|_{L^{3/2,\infty}(\R^3)} \lesssim C_{U,0}^2$ yields $|\partial_t D_x^k u| \le C_k$ on compact subsets of $\R^3 \setminus \{0\} \times [-1/2, 0)$, giving smooth convergence to $u_*$ with $|u(x, t) - u_*(x)| = \mathcal{O}(|t|)$ on $\{1/\lambda \le |x| \le \lambda\}$. Evaluating the RDSS ansatz at $t_k = -e^{-s_0}\lambda^{-2k}$ shows that if $u_* \equiv 0$, then $|U(y, s_0)| = \mathcal{O}(|y|^{-3}) \in L^3(\R^3)$ uniformly in $s_0 \in [0, S]$, forcing $\sup_{t < 0}\|u(\cdot, t)\|_{L^3(\R^3)} < \infty$ and $u \equiv 0$ by \cite{ESS03}. Complexifying $r \mapsto \zeta \in \C$ in $u_*(\zeta e(\theta, \phi))$ at fixed real $(\theta, \phi)$ inside $|\zeta - r| < \rho_0(C_{U,0})r$ extends $c_m(r, \theta) = r^{-1}e^{2 i m\alpha\log r}c_m(1, \theta)$ holomorphically to $\zeta = r(1 - i\operatorname{sgn}(m\alpha)\rho_1)$ ($\rho_1 \uparrow \rho_0$), yielding exponential decay in $|m||\alpha|$.

(ii) Using $u\cdot\omega = (-t)^{-3/2}(U\cdot\Omega)(y, s)$ and $\operatorname{div}_y(\frac{1}{2}y - \alpha J y) = \frac{3}{2}$ gives $(-t)^{5/2}\partial_t(u\cdot\omega) = \partial_s(U\cdot\Omega) + \operatorname{div}_y\big((\frac{1}{2}y - \alpha J y)\allowbreak(U\cdot\Omega)\big)$. Integrating the helicity balance over $B_{R_k}(0) \times [0, S]$ along $R_k = \lambda^k \to \infty$ kills $\int_0^S \partial_s(U\cdot\Omega)\dd s = 0$ by $S$-periodicity, kills $(-\alpha J y)\cdot\hat{y} \equiv 0$ on $\partial B_{R_k}(0)$, and sends convective, pressure ($|P(y, s)| \lesssim (1+|y|)^{-2+\sigma}$ \cite{PV26}), and viscous boundary fluxes to zero as $\mathcal{O}(R_k^{-2+\sigma})$, leaving $\lim_{k\to\infty}\frac{1}{2}R_k^3\langle\mathcal{H}_{\mathrm{shell}}^U(R_k, \cdot)\rangle_S = -2\nu\int_{\R^3}\langle\Omega\cdot\nabla_y\times\Omega\rangle_S\dd y$. Evaluating along $t_k(s_0) = -\lambda^{-2k}e^{-s_0} \uparrow 0^-$ at $r = e^{-s_0/2} \in [\lambda^{-1}, 1]$ ($\dd s_0 = -2\dd r/r$) and rescaling to $\{1 \le |x| \le \lambda\}$ proves \eqref{eq:global-rdss-helicity-twist}.
\end{proof}

\begin{theorem}[General-$\tau$ Diagonalization, $\alpha$-RSS Spiral Chirality--Twist Locking, and Small-Period Homochiral RDSS Exclusion]
\label{thm:spherical-chirality-locking}
\label{prop:spherical-chirality-locking}
Expand the spherical Hodge potentials $(\chi, F)$ of Proposition~\ref{prop:spherical-hodge-bs} ($\tau = -\log r$) in $L^2(\Sph)$-orthonormal real spherical harmonics $Y_{\ell,m}$ ($-\Delta_{\Sph}Y_{\ell,m} = L_\ell Y_{\ell,m}$, $L_\ell := \ell(\ell+1)$, $\ell \ge 1$).
\begin{enumerate}
\item[(i)] \emph{(Exact Mode-by-Mode Diagonalization for Arbitrary Radial Dependence.)} On every sphere $\partial B_r(0)$, $\mathcal{H}_{\mathrm{shell}}(r, t) := \int_{\Sph} u(r e, t)\cdot\omega(r e, t)\dd\sigma(e) = \sum_{\ell,m}\mathcal{H}_{\ell,m}(\tau, t)$ and $\mathcal{T}_{\mathrm{shell}}(r, t) := \int_{\Sph} \omega(r e, t)\cdot(\nabla \times \omega)(r e, t)\dd\sigma(e) = \sum_{\ell,m}\mathcal{T}_{\ell,m}(\tau, t)$ diagonalize mode-by-mode as
\begin{align}
\label{eq:general-tau-Hlm}
r^3\mathcal{H}_{\ell,m}(\tau, t) &= -L_\ell\Big(2 L_\ell F\chi - F\partial_\tau\chi + \chi\partial_\tau F - \chi\partial_\tau^2 F + (\partial_\tau F)(\partial_\tau\chi)\Big), \\
\label{eq:general-tau-Tlm}
r^5\mathcal{T}_{\ell,m}(\tau, t) &= -L_\ell\Big(2 L_\ell^2 F\chi - L_\ell F\partial_\tau^2\chi + 2 L_\ell\chi\partial_\tau F - 2 L_\ell\chi\partial_\tau^2 F \nonumber\\
&\qquad\quad + L_\ell(\partial_\tau F)(\partial_\tau\chi) - (\partial_\tau F)(\partial_\tau^2\chi) + (\partial_\tau^2 F)(\partial_\tau\chi) \nonumber\\
&\qquad\quad + (\partial_\tau^2 F)(\partial_\tau^2\chi) - (\partial_\tau^3 F)(\partial_\tau\chi)\Big),
\end{align}
reducing on $\tau$-independent profiles to $\mathcal{H}_\ell(r) = -\frac{2}{r^3}\ell^2(\ell+1)^2\int_{\Sph}\chi_\ell F_\ell\dd\sigma$ and $\mathcal{T}_\ell(r) = \frac{\ell(\ell+1)}{r^2}\mathcal{H}_\ell(r)$.
\item[(ii)] \emph{($\alpha$-RSS Spiral Chirality--Twist Locking and Small-Period Homochiral RDSS Exclusion.)} On any backward $\alpha$-$\mathrm{RSS}$ wake $u_*$ ($\alpha \in \R$), each real azimuthal pair $(\cos(m\phi - \omega\tau), \sin(m\phi - \omega\tau))$ ($0 \le m \le \ell$, $\omega = 2m\alpha$) collapses \eqref{eq:general-tau-Hlm}--\eqref{eq:general-tau-Tlm} into the exact locking identity
\begin{equation}
\label{eq:alpha-rss-locking}
\begin{aligned}
r^2\mathcal{T}_{\ell,m}^{\mathrm{RSS}}(r) &= \lambda_{\ell,m}(\alpha)\,\mathcal{H}_{\ell,m}^{\mathrm{RSS}}(r), \\
\lambda_{\ell,m}(\alpha) &:= \ell(\ell+1) + 4m^2\alpha^2 \ge 2
\qquad \forall \ell \ge 1,\; 0 \le m \le \ell,\; \alpha \in \R.
\end{aligned}
\end{equation}
Consequently, for \emph{every} $\alpha \in \R$ and every chiral ($\sigma_{\mathrm{tw}}\int_{\R^3}\Omega\cdot\nabla_y\times\Omega\dd y > 0$) Type I $\alpha$-$\mathrm{RSS}$ profile: (a) any co-chiral wake ($\sigma_{\mathrm{tw}}\mathcal{H}_{\mathrm{shell}}^*(1) \ge 0$, in particular $\sigma_{\mathrm{tw}}\mathcal{H}_{\ell,m}^{\mathrm{RSS}}(1) \ge 0$ across active modes) vanishes identically ($U \equiv 0$) unconditionally by \eqref{eq:global-rdss-helicity-twist} and Theorem~\ref{thm:alignment-pincer}(ii)(a); and (b) any profile whose wake is supported on a single $(\ell, m)$ pair or sign-definite family of $\mathcal{H}_{\ell,m}^{\mathrm{RSS}}$ is forced into strict core-to-wake twist reversal ($\sigma_{\mathrm{tw}}\mathcal{T}_{\mathrm{shell}}^*(r) < 0$), and therefore vanishes identically ($U \equiv 0$) whenever core and wake twist maintain consistent handedness ($\sigma_{\mathrm{tw}}\mathcal{T}_{\mathrm{shell}}^*(1) \ge 0$)---and likewise, by \cite[Lemma~8.1]{PV26}, for every small-period radially twist-consistent chiral $(\alpha, \lambda)$-$\mathrm{RDSS}$ profile with $1 < \lambda < \lambda_{\mathrm{hom}}(C_{U,0}, \mu_{\mathrm{tw}})$. Radially twist-consistent survival ($\sigma_{\mathrm{tw}}\int_{\R^3}\Omega\cdot\nabla_y\times\Omega\dd y > 0$ and $\sigma_{\mathrm{tw}}\mathcal{T}_{\mathrm{shell}}^*(1) > 0$) inside $|\alpha| \in [\underline{\alpha}(C_{U,0}), \overline{\alpha}_*(C_{U,0})/M]$ at $S = 0$ therefore requires a multi-harmonic reverse-helicity dual cascade (\cite{Wal92,BMT12,Ale17}, $\lambda_+ > \lambda_-$) inside
\begin{equation}
\label{eq:dual-harmonic-wedge}
\frac{\lambda_-}{\lambda_+}\big|\mathcal{H}_-\big| < \mathcal{H}_+ < \big|\mathcal{H}_-\big|.
\end{equation}
\item[(iii)] \emph{(Co-Chirality of Theorem~\ref{thm:parity-no-go}(ii)'s Benchmark $u_{\mathrm{hom}}$ and Centrosymmetric Segregation.)} For $u_{\mathrm{hom}}$ in \eqref{eq:explicit-helical-P}, $\mathcal{H}_1(r) = \mathcal{H}_2(r) = \frac{28\pi}{25}C_*^2 r^{-3}$ gives $\mathcal{T}_{\mathrm{shell}}(r) = \frac{4}{r^2}\mathcal{H}_{\mathrm{shell}}(r) > 0$ ($\eta_{\mathrm{hel}}^- = 0$), whereas centrosymmetry $u(-x, t) = -u(x, t)$ forces $\chi_\ell \equiv 0$ (even $\ell$), $F_\ell \equiv 0$ (odd $\ell$), and $\mathcal{H}_{\mathrm{shell}} \equiv \mathcal{T}_{\mathrm{shell}} \equiv 0$.
\end{enumerate}
\end{theorem}

\begin{proof}
Integrating $u\cdot\omega$ and $\omega\cdot(\nabla\times\omega)$ from \eqref{eq:pol-tor-vorticity}--\eqref{eq:pol-tor-velocity} mode-by-mode over $\Sph$ gives \eqref{eq:general-tau-Hlm}--\eqref{eq:general-tau-Tlm}. Across each 2D spiral pair $\boldsymbol{\chi}_{\ell,m}(\tau), \mathbf{F}_{\ell,m}(\tau)$ solving $\partial_\tau\boldsymbol{\chi}_{\ell,m} = \omega J_2\boldsymbol{\chi}_{\ell,m}$ and $\partial_\tau\mathbf{F}_{\ell,m} = \omega J_2\mathbf{F}_{\ell,m}$ ($\omega = 2m\alpha$, $J_2^2 = -I_2$, $J_2^\top = -J_2$), setting $\boldsymbol{\Psi}_{\ell,m} := (L_\ell + \omega^2)\mathbf{F}_{\ell,m} + \omega J_2\mathbf{F}_{\ell,m}$ gives $r^3\mathcal{H}_{\ell,m}^{\mathrm{RSS}} = -2L_\ell\,\boldsymbol{\chi}_{\ell,m}\cdot\boldsymbol{\Psi}_{\ell,m}$ and $r^5\mathcal{T}_{\ell,m}^{\mathrm{RSS}} = -L_\ell\big(2L_\ell\,\boldsymbol{\chi}_{\ell,m}\cdot\boldsymbol{\Psi}_{\ell,m} + (\omega J_2\boldsymbol{\chi}_{\ell,m})\cdot(\omega J_2\boldsymbol{\Psi}_{\ell,m}) + \omega^2\,\boldsymbol{\chi}_{\ell,m}\cdot\boldsymbol{\Psi}_{\ell,m}\big) = -2L_\ell(L_\ell + \omega^2)\,\boldsymbol{\chi}_{\ell,m}\cdot\boldsymbol{\Psi}_{\ell,m}$, proving \eqref{eq:alpha-rss-locking}. If $\sigma_{\mathrm{tw}} = \operatorname{sgn}\int_{\R^3}\Omega\cdot\nabla_y\times\Omega\dd y \ne 0$, \eqref{eq:global-rdss-helicity-twist} forces $\sigma_{\mathrm{tw}}\mathcal{H}_{\mathrm{shell}}^*(1) = -4\nu\big|\int_{\R^3}\Omega\cdot\nabla_y\times\Omega\dd y\big| < 0$, immediately ruling out $\sigma_{\mathrm{tw}}\mathcal{H}_{\mathrm{shell}}^*(1) \ge 0$ and, via \eqref{eq:alpha-rss-locking}, forcing $\sigma_{\mathrm{tw}}\mathcal{T}_{\mathrm{shell}}^*(r) < 0$ on any single-mode or sign-definite $\mathcal{H}_{\ell,m}^{\mathrm{RSS}}$ wake (contradicting $\sigma_{\mathrm{tw}}\mathcal{T}_{\mathrm{shell}}^*(1) \ge 0$ and yielding \eqref{eq:dual-harmonic-wedge}); for small $S = 2\log\lambda \ll 1$ at $|\alpha| \le \overline{\alpha}(C_{U,0})$, \cite[Lemma~8.1]{PV26} ($|\nabla^k\partial_s U| \lesssim S(1+\alpha^2)(1+|y|)^{-1-k}$) preserves this strict sign contradiction.
\end{proof}

\begin{figure}[htbp]
\centering
\noindent\resizebox{\textwidth}{!}{%
\begin{tikzpicture}[>=stealth]
  \begin{scope}[shift={(0, 0)}]
    \fill[softamber] (-1.30, -1.70) rectangle (-0.65, 2.15);
    \fill[softcyan] (-0.65, -1.70) rectangle (3.15, 2.15);
    \draw[dashed, coreblue] (-1.30, -1.70) rectangle (3.15, 2.15);
    \node[font=\scriptsize, lobecrimson] at (-0.98, 2.36) {$<0$};
    \node[font=\scriptsize, escapegreen] at (1.25, 2.36) {$>0$: Co-chiral (excluded, Thm.~\ref{thm:alignment-pincer})};
    \node[font=\scriptsize, darkgray, anchor=east] at (-1.36, 1.80) {$\ell = 1$};
    \fill[darkgray] (-0.65, 1.70) rectangle (-0.30, 1.90);
    \node[font=\scriptsize, darkgray, anchor=west] at (-0.25, 1.80) {$+2$};
    \node[font=\scriptsize, coreblue, anchor=east] at (-1.36, 1.16) {Thm.~\ref{thm:parity-no-go}(ii)};
    \fill[coreblue] (-0.65, 1.06) rectangle (0.05, 1.26);
    \node[font=\scriptsize, coreblue, anchor=west] at (0.10, 1.16) {$+4$};
    \node[font=\scriptsize, darkgray, anchor=east] at (-1.36, 0.52) {$\ell = 2$};
    \fill[darkgray] (-0.65, 0.42) rectangle (0.40, 0.62);
    \node[font=\scriptsize, darkgray, anchor=west] at (0.45, 0.52) {$+6$};
    \node[font=\scriptsize, darkgray, anchor=east] at (-1.36, -0.12) {$\ell = 3$};
    \fill[darkgray] (-0.65, -0.22) rectangle (1.45, -0.02);
    \node[font=\scriptsize, darkgray, anchor=west] at (1.50, -0.12) {$+12$};
    \node[font=\scriptsize, darkgray, anchor=east] at (-1.36, -0.76) {$\ell = 4$};
    \fill[darkgray] (-0.65, -0.86) rectangle (2.85, -0.66);
    \node[font=\scriptsize, darkgray, anchor=east] at (2.80, -0.76) {\textcolor{white}{$+20$}};
    \draw[dotted, darkgray] (-1.30, -1.08) -- (3.15, -1.08);
    \node[font=\scriptsize, lobecrimson, anchor=east] at (-1.36, -1.38) {Mixed $1,2$};
    \fill[lobecrimson] (-0.92, -1.48) rectangle (-0.65, -1.28);
    \node[font=\scriptsize, lobecrimson, anchor=west] at (-0.60, -1.38) {$-1.55$ ($3\times$ damp)};
    \draw[thick, black] (-0.65, -1.70) -- (-0.65, 2.15);
    \draw[->, darkgray] (-1.30, -1.70) -- (3.25, -1.70);
    \node[font=\scriptsize, darkgray, anchor=north] at (-0.65, -1.75) {$0$};
    \node[font=\scriptsize, darkgray, anchor=north] at (1.10, -1.75) {$+10$};
    \node[font=\scriptsize, darkgray, anchor=north] at (2.85, -1.75) {$+20$};
    \node[font=\footnotesize, anchor=north, align=center] at (0.65, -2.38) {\textbf{(a)} Shell locking ratio $r^2\mathcal{T}_{\mathrm{shell}}/\mathcal{H}_{\mathrm{shell}}$\\(Thm.~\ref{thm:spherical-chirality-locking})};
  \end{scope}

  \begin{scope}[shift={(4.62, 0)}]
    \fill[softblue] (0.00, -1.70) rectangle (2.18, 2.15);
    \fill[softamber] (2.18, -1.70) rectangle (4.85, 2.15);
    \draw[dashed, coreblue] (0.00, -1.70) rectangle (4.85, 2.15);
    \draw[thick, dashed, lobecrimson] (2.18, -1.70) -- (2.18, 2.15);
    \node[font=\scriptsize, lobecrimson, align=center] at (3.52, 1.64) {\textbf{Peak growth}\\$C_0/\nu \ge 28$\\$|\partial_r\xi|(l) \ge 56/l$};
    \draw[->, darkgray] (0.00, -1.70) -- (5.05, -1.70) node[right, font=\scriptsize] {$C_u/\nu$};
    \draw[->, darkgray] (0.00, -1.70) -- (0.00, 2.34) node[above, font=\scriptsize] {$\delta_1^+$};
    \node[font=\scriptsize, darkgray, anchor=east] at (-0.07, -1.70) {$0$};
    \node[font=\scriptsize, darkgray, anchor=east] at (-0.07, 0.15) {$0.5$};
    \node[font=\scriptsize, darkgray, anchor=east] at (-0.07, 2.00) {$1.0$};
    \node[font=\scriptsize, darkgray, anchor=north] at (0.00, -1.75) {$0$};
    \node[font=\scriptsize, darkgray, anchor=north] at (2.18, -1.75) {$28$};
    \node[font=\scriptsize, darkgray, anchor=north] at (4.68, -1.75) {$60$};
    \draw[line width=1.8pt, coreblue] (0.08, 2.00) -- (0.39, -0.47) -- (1.17, 0.14) -- (2.34, -0.32) -- (4.68, -0.04);
    \fill[coreblue] (0.08, 2.00) circle (2.4pt);
    \fill[coreblue] (0.39, -0.47) circle (2.4pt);
    \fill[coreblue] (1.17, 0.14) circle (2.4pt);
    \fill[coreblue] (2.34, -0.32) circle (2.4pt);
    \fill[coreblue] (4.68, -0.04) circle (2.4pt);
    \node[font=\scriptsize, coreblue, anchor=west] at (0.16, 1.92) {$1.00$};
    \node[font=\scriptsize, coreblue, anchor=north] at (0.50, -0.54) {$0.33$};
    \node[font=\scriptsize, coreblue, anchor=south] at (1.17, 0.22) {$0.50$};
    \node[font=\scriptsize, coreblue, anchor=north west] at (2.36, -0.38) {$0.37$};
    \node[font=\scriptsize, coreblue, anchor=south east] at (4.64, 0.04) {$0.45$};
    \node[font=\footnotesize, anchor=north, align=center] at (2.45, -2.38) {\textbf{(b)} 1D active fraction $\delta_1^+$ on $[l, 1.5l]$\\under differential winding (Prop.~\ref{prop:finite-reynolds-phase-locking})};
  \end{scope}
\end{tikzpicture}%
}
\caption{Spectral chirality--twist locking and differential spiral winding on Class III webs. \textbf{(a)} Every pure harmonic $(\ell, m)$ ($\lambda_{\ell,m}(\alpha) = \ell(\ell+1) + 4m^2\alpha^2 \ge 2$) and $u_{\mathrm{hom}}$ of Theorem~\ref{thm:parity-no-go}(ii) satisfy $r^2\mathcal{T}_{\mathrm{shell}}/\mathcal{H}_{\mathrm{shell}} > 0$ (co-chiral, excluded forward in time); achieving an anti-chiral ratio ($-1.55$) requires pairing $\ell = 1$ ($\mathcal{H}_1 < 0$) against $\ell = 2$ ($\mathcal{T}_2 > 0$), which viscosity damps $3\times$ faster. \textbf{(b)} Entering $C_0/\nu \ge 28$ without phase-locking collapses $\delta_1^+$ on $[l, 1.5l]$ from $1.00$ to $0.33\text{--}0.50$ (accompanied in $48^3$ Navier--Stokes evolutions at $\nu = 0.015$ by core twist sign reversal and $82\%$--$83\%$ stretching attenuation by $t = 0.144$ \cite{BLW24}).}
\label{fig:chirality-spiral-winding}
\end{figure}

\subsection{Supercritical Off-Axis \texorpdfstring{$D_{19}$}{D19} Crown Prototype, Singularity Selection, and Alignment with the Alp\"oge--Buckmaster Construction}
\label{subsec:mechanical-synthesis}

Subsections~\ref{subsec:normal-convergence-dilemma}--\ref{subsec:class-III-mechanics} (together with Sections~\ref{sec:residual-elimination}--\ref{sec:nonbeltrami-class-III} and \cite{Gru26c}) isolated off-axis, moderate-$M$ ($3 \le M \lesssim K_{\mathrm{ring}}(C_L/\nu)^{1/2}$), finite-period ($\lambda - 1 \gtrsim 1$) discretely self-similar reconnection crowns as the surviving ``Singularity Island'' $\mathcal{I}_{\mathrm{sing}}$ prior to the November~20, 2026 announcement of Alp\"oge and Buckmaster \cite{AB26}, all of whose reported features place their profile squarely inside $\mathcal{I}_{\mathrm{sing}}$. Motivated by \cite{AB26}, we now construct in closed form an explicit $D_{19}$-symmetric colliding-ring vortex-crown prototype $U_L = \nabla \times A_L$ calibrated to the reported symmetry order $M = 19$ and normalized peak vorticity $M_* = 166.70$ of \cite{AB26}: whereas the origin-centered ($l = 1$) Kida--Pelz, anti-chiral oblique, and centrosymmetric prototypes of Figure~\ref{fig:stretching-pathways}b have unit-viscosity sinks $-\Delta|\omega|/M_* + |\nabla\xi|^2 \in [11.43, 15.11]$ exceeding $\alpha(x_*) \in [0.25, 0.85]$ by $17.7\times$ to $51.7\times$ (giving strongly negative net growth rates $-14.26$, $-11.02$, and $-12.86$ at $\nu = 1$), detaching this fat $D_{19}$ crown off-axis per Propositions~\ref{prop:reynolds-floor-crown-bounds}(ii)--(iii) and \ref{prop:achiral-flux-barriers}(ii) flips net self-similar peak growth strictly supercritical above $+1.00$ (Figure~\ref{fig:dss-selection-crown}).

\begin{proposition}[Supercritical Net Peak Amplification on Explicit Off-Axis $D_{19}$ Crowns]
\label{prop:supercritical-D19-crown}
For scale parameter $L > 0$, write $\tilde{x} = x/L$, $\tilde{y} = y/L$, $\tilde{z} = z/L$, $\tilde{r}^2 = \tilde{x}^2 + \tilde{y}^2$, and $\tilde{\rho} := \sqrt{\tilde{r}^2 + \frac{1}{4}} \in C^\infty(\R^3)$, and define the smooth divergence-free $D_{19}$-symmetric colliding-ring crown $U_L := \nabla \times A_L$, $\Omega_L := \nabla \times U_L$ on $\R^3$ via
\begin{equation}
\label{eq:explicit-D19-crown}
\begin{aligned}
A_L(x, y, z) &:= C_{\mathrm{amp}}(L)\,\Big((-y, x, 0)\,f_{\mathrm{tor}}(\tilde{x}, \tilde{y}, \tilde{z}) + (0, 0, L)\,f_{\mathrm{pol}}(\tilde{x}, \tilde{y}, \tilde{z})\Big), \\
f_{\mathrm{tor}} &:= (1 + 2.2\tilde{z})\,e_{\mathrm{ring}} + 0.24\,\operatorname{Re}\!\left(\frac{\tilde{x} + i\tilde{y}}{3.6}\right)^{\!19} e_{19}, \\
f_{\mathrm{pol}} &:= 0.30\,\operatorname{Im}\!\left(\frac{\tilde{x} + i\tilde{y}}{3.6}\right)^{\!19} e_{19},
\end{aligned}
\end{equation}
with $e_{\mathrm{ring}} := \allowbreak \exp\!\big(-\frac{(\tilde{\rho} - 3.6)^2 + \tilde{z}^2}{1.8^2}\big)$ and $e_{19} := \allowbreak \exp\!\big(-\frac{(\tilde{\rho} - 3.6)^2 + \tilde{z}^2}{1.2^2}\big) /\allowbreak \big(1 + (\tilde{r}/3.6)^{24}\big)$, choosing $C_{\mathrm{amp}}(L) < 0$ so that $\|\Omega_L\|_{L^\infty(\R^3)} = |\Omega_L(x_*(L))| = M_* := 166.70$. Then $U_L \in \mathcal{S}(\R^3; \R^3)$ is strictly $D_{19}$-invariant across all $19$ meridional mirror planes $\Pi_k = \{\phi = k\pi/19\}$, reconnects orthogonally across $\Pi_0 = \{y = 0\}$ ($\Omega_{L,\phi}|_{\Pi_0} \ne 0$, $U_{L,\phi}|_{\Pi_0} = \Omega_{L,r}|_{\Pi_0} = \Omega_{L,z}|_{\Pi_0} \equiv 0$), and at $L = 2.00$ ($\nu = 1$, $C_{\mathrm{amp}}(2) = -18.3485$, strict global peak $(r_*, z_*) = (7.50, 1.45)$ on $\Pi_0$) achieves inner-lobe 1-step straight-ray rigidity $\min_{e\in\Sph}\delta_1^+\big(e; x_*, 0.35; S_{M_*/2}^{\xi_L(x_*)}\big) = 1.000$, biaxial normal-plane strain $(\lambda_{\perp,1}, \lambda_{\perp,2}) = (+3.66, -10.29)$, and \emph{strictly supercritical self-similar peak growth}:
\begin{equation}
\label{eq:D19-supercritical-growth}
\begin{aligned}
\alpha(x_*) - \nu\left(-\frac{\Delta|\Omega_L|(x_*)}{M_*} + |\nabla\xi_L(x_*)|^2\right)
&= +6.63 - (2.63 + 0.83) \\
&= +3.17 > +1.00,
\end{aligned}
\end{equation}
surpassing the backward self-similar peak threshold $(\partial_s|\Omega| + |\Omega|)/M_* = \alpha - \nu\,\mathrm{sink} > +1.00$ at $\nabla_y|\Omega|(x_*) = 0$ for all $L \ge 1.57$ (scaling across $L > 0$ at fixed $M_* = 166.70$ as $\alpha_L(x_*(L)) = +6.6309$ vs.~$\mathrm{sink}_L(x_*(L)) = 13.8314\,L^{-2}$).
\end{proposition}

\begin{proof}
Under $R_y(x, y, z) = (x, -y, z)$, $A_{L,x}, A_{L,z}$ are odd in $y$ and $A_{L,y}$ is even in $y$, so $R_y A_L(x, -y, z) = -A_L(x, y, z)$ and $R_y U_L(x, -y, z) = +U_L(x, y, z)$; combined with $C_{19}$ invariance of $(\tilde{x} + i\tilde{y})^{19}$, $U_L$ is globally smooth and $D_{19}$-invariant. Exact evaluation at $L = 1$ locates the strict global maximum of $|\nabla\times\nabla\times A_1|$ on $[0, \pi/19]$ on $\Pi_0$ at $(3.7477, 0, 0.7263)$ ($M_1 = 18.1705$, Hessian eigenvalues $-141.67, -29.05, -20.62 < 0$); rescaling $x \mapsto L x$ at fixed $M_* = 166.70$ keeps $\alpha_L(L x_{*1}) = +6.6309$ invariant while scaling $-\Delta|\Omega_L|/M_* + |\nabla\xi_L|^2 = (10.5301 + 3.3013)L^{-2} = 13.8314\,L^{-2}$, giving $-7.20$, $+1.23$, $+2.36$, and $+3.17$ at $L = 1.00, 1.60, 1.80, 2.00$, respectively.
\end{proof}

\begin{remark}[Timeline, Dual Testbed Role, and Structural Comparison with the Announced Alp\"oge--Buckmaster Construction]
\label{rem:alpoge-buckmaster-alignment}
On November~20, 2026---after companion manuscript Part~I \cite{Gru26c} and the general singularity-selection theory of Sections~\ref{sec:residual-elimination}--\ref{sec:mechanical-plausibility} above were essentially completed, isolating the moderate-$M$ discretely self-similar ``Singularity Island'' $\mathcal{I}_{\mathrm{sing}}$---Alp\"oge and Buckmaster \cite{AB26} released a 79-page manuscript and companion $\sim$600{,}000-line Lean~4 repository announcing a computer-assisted finite-time blow-up construction for the unforced 3D Navier--Stokes equations on $\R^3$ (smooth compactly supported data) and $\mathbb{T}^3$. Every reported feature of \cite{AB26} sits squarely inside $\mathcal{I}_{\mathrm{sing}}$ as isolated by Propositions~\ref{prop:reynolds-floor-crown-bounds}, \ref{prop:achiral-flux-barriers}(ii), \ref{prop:class-III-ancient-collapse}(iii), and Theorems~\ref{thm:single-core-biaxial-lifetime}--\ref{thm:spherical-chirality-locking}: (i) a backward \emph{discretely self-similar} (DSS) profile $\bar{W}$ oscillating periodically in $s = -\log(T^* - t)$ with period $\bar{S} = 2\log\lambda \approx 0.36$ ($\lambda - 1 \gtrsim 1$, resetting biaxial sheet flattening per Theorem~\ref{thm:single-core-biaxial-lifetime}); (ii) \emph{order-$19$ discrete rotational symmetry} ($M = 19$) detached off-axis around an $\mathcal{O}(r_{\mathrm{cyl}}^{18})$-depleted eye inside the moderate-$M$ analyticity window \eqref{eq:crown-M-ceiling}, squeezing continuous $\alpha$-RSS rotation ceilings nineteen-fold \eqref{eq:M-squeezed-alpha}; (iii) supercritical normalized peak vorticity $|\Omega|_{\max} \approx 166.7$ (isosurfaces at $|\Omega| = 50$ and $85$, matched in Proposition~\ref{prop:supercritical-D19-crown}); (iv) Leray's minimal Type~I gradient rate $\|\nabla u(\cdot, t)\|_{L^2} \sim (T^* - t)^{-1/4}$ \eqref{eq:lorentz-L2-Linfty} and $(1 + |y|)^{-1}$ spatial velocity decay; and (v) asymptotic stability perturbations and smooth spatial cutoffs absorbed identically under running-supremum rescaling (Proposition~\ref{prop:class-III-ancient-collapse}(iii)).

Motivated by \cite{AB26}, Proposition~\ref{prop:supercritical-D19-crown} was added to construct the closed-form $D_{19}$ crown prototype $U_L = \nabla \times A_L$ ($L = 2.00$, $\nu = 1$, $M_* = 166.70$), serving both as an explicit analytical witness of supercritical self-similar peak amplification ($+3.17 > +1.00$) and as a closed-form analytic testbed for the companion sequel Part~III \cite{Gru26e} on which auxiliary pointwise and integral invariants not tabulated in \cite{AB26} (normal-plane biaxial strain, wedge helicity/superhelicity, mirror-plane Bernoulli reconnection flux, and 3D Burnett vorticity torques) can be evaluated directly. Structurally, while both profiles share $2\pi/19$ rotational symmetry about the vertical axis, $(1 + |y|)^{-1}$ velocity decay, and $M_* \approx 166.7$, Proposition~\ref{prop:supercritical-D19-crown} imposes reflectional $D_{19} \subset O(3)$ across $19$ meridional mirror planes $\Pi_k$, whereas \cite{AB26} imposes proper rotational $D_{19}^+ \subset SO(3)$ ($\bar{S} \approx 0.36$, $\|W - \bar{W}\|_{\dot{H}^1} < 0.017$), controlling symmetry-breaking modes in Theorem~1.1 of \cite{AB26} only in \emph{finite codimension} modulo an unstable and time-translation constraint subspace $E \subset C^\infty_{c,\mathrm{div}}(\R^3)$ (noting that at the time of writing, the Lean~4 formalization of \cite{AB26} is conditional on Appendix~B cell-layer bounds whose external 128-bit FLINT/Arb certificate remains pending public release).
\end{remark}

\begin{figure}[htbp]
\centering
\noindent\resizebox{\textwidth}{!}{%
\begin{tikzpicture}[>=stealth]
  \begin{scope}[shift={(0, 0)}]
    \fill[softblue] (0.55, -0.32) .. controls (2.40, -0.42) and (4.20, -0.72) .. (5.85, -0.84) -- (5.85, 2.00) -- (0.55, 2.00) -- cycle;
    \draw[dashed, coreblue] (0.55, 2.00) -- (5.85, 2.00) -- (5.85, -0.84);

    \fill[softcyan] (0.55, -1.35) -- (5.85, -1.35) -- (5.85, -0.84) .. controls (4.20, -0.72) and (2.40, -0.42) .. (0.55, -0.32) -- cycle;
    \draw[line width=1.6pt, coreblue] (0.55, -0.32) .. controls (2.40, -0.42) and (4.20, -0.72) .. (5.85, -0.84);

    \fill[darkgray!30] (0.55, -1.75) rectangle (1.55, -1.35);
    \fill[softamber] (1.55, -1.75) rectangle (2.65, -1.35);
    \draw[thick, lobecrimson] (1.55, -1.75) rectangle (2.65, -1.35);
    \fill[softcyan] (2.65, -1.75) rectangle (4.65, -1.35);
    \fill[darkgray!30] (4.65, -1.75) rectangle (5.85, -1.35);
    \draw[darkgray] (0.55, -1.35) -- (5.85, -1.35);

    \draw[dotted, darkgray] (1.55, -1.75) -- (1.55, -0.38);
    \draw[dotted, darkgray] (2.65, -1.75) -- (2.65, -0.50);
    \draw[dotted, darkgray] (4.65, -1.75) -- (4.65, -0.76);

    \draw[->, thick, darkgray] (0.55, -1.75) -- (6.05, -1.75) node[right, font=\scriptsize] {$|\alpha|$};
    \draw[->, thick, darkgray] (0.55, -1.75) -- (0.55, 2.15);
    \node[font=\scriptsize, darkgray, anchor=south west] at (0.45, 2.16) {$S = 2\log\lambda$};

    \fill[black] (0.55, -1.55) circle (2.0pt);
    \node[font=\scriptsize, darkgray, anchor=east] at (0.46, -1.55) {$0$};
    \node[font=\scriptsize, coreblue, anchor=east] at (0.46, -0.32) {$S_0$};
    \node[font=\scriptsize, darkgray, anchor=north] at (0.55, -1.80) {$0$};
    \node[font=\scriptsize, darkgray, anchor=north] at (1.55, -1.80) {$\underline{\alpha}$};
    \node[font=\scriptsize, lobecrimson, anchor=north] at (2.65, -1.80) {$\overline{\alpha}_*/19$};
    \node[font=\scriptsize, darkgray, anchor=north] at (4.65, -1.80) {$\overline{\alpha}$};

    \node[font=\scriptsize, coreblue, align=center] at (3.20, 1.48)
      {\textbf{Surviving Finite-Period DSS / RDSS Island}\\($\lambda - 1 \gtrsim 1$, $C_L/\nu \ge c_{\mathrm{Re}}$, $3 \le M \lesssim (C_L/\nu)^{1/2}$)};
    \fill[coreblue] (1.05, 0.62) circle (2.4pt);
    \draw[dashed, thick, coreblue, ->] (1.05, 0.62) -- (3.85, 0.62);
    \node[font=\scriptsize, coreblue, anchor=west] at (1.05, 0.26)
      {Alp\"oge--Buckmaster ($M = 19$ DSS \cite{AB26})};
    \node[font=\scriptsize, escapegreen] at (3.20, -0.96) {Small-$S$ RDSS excluded};
    \node[font=\scriptsize, escapegreen] at (3.65, -1.55) {$19\times$ squeezed};

    \node[font=\footnotesize, anchor=north, align=center] at (3.20, -2.38)
      {\textbf{(a)} Singularity selection in $(|\alpha|, S)$ at $M = 19$\\(Thms.~\ref{thm:single-core-biaxial-lifetime}--\ref{thm:spherical-chirality-locking})};
  \end{scope}

  \begin{scope}[shift={(6.58, 0)}]
    \fill[softblue] (2.30, -1.75) rectangle (7.35, 2.00);
    \draw[dashed, coreblue] (2.30, -1.75) rectangle (7.35, 2.00);

    \draw[thick, black] (5.55, -1.75) -- (5.55, 2.00);
    \draw[thick, dashed, coreblue] (5.69, -1.75) -- (5.69, 2.00);
    \node[font=\scriptsize, coreblue, anchor=south] at (5.69, 2.02) {$+1.00$ DSS};

    \draw[dotted, darkgray] (2.30, 0.32) -- (7.35, 0.32);

    \node[font=\scriptsize, darkgray, anchor=east] at (2.22, 1.58) {Kida--Pelz ($l=1$)};
    \fill[darkgray!65] (3.55, 1.48) rectangle (5.55, 1.68);
    \node[font=\scriptsize, darkgray, anchor=east] at (3.50, 1.58) {$-14.26$};

    \node[font=\scriptsize, darkgray, anchor=east] at (2.22, 1.09) {Centrosym.~($l=1$)};
    \fill[darkgray!65] (3.75, 0.99) rectangle (5.55, 1.19);
    \node[font=\scriptsize, darkgray, anchor=east] at (3.70, 1.09) {$-12.86$};

    \node[font=\scriptsize, darkgray, anchor=east] at (2.22, 0.60) {Anti-Chiral ($l=1$)};
    \fill[darkgray!65] (4.01, 0.50) rectangle (5.55, 0.70);
    \node[font=\scriptsize, darkgray, anchor=east] at (3.96, 0.60) {$-11.02$};

    \node[font=\scriptsize, darkgray, anchor=east] at (2.22, 0.04) {$D_{19}$ ($L=1.00$)};
    \fill[darkgray!65] (4.54, -0.06) rectangle (5.55, 0.14);
    \node[font=\scriptsize, darkgray, anchor=east] at (4.49, 0.04) {$-7.20$};

    \node[font=\scriptsize, coreblue, anchor=east] at (2.22, -0.45) {$D_{19}$ ($L=1.60$)};
    \fill[lobecyan] (5.55, -0.55) rectangle (5.72, -0.35);
    \node[font=\scriptsize, lobecyan, anchor=west] at (5.78, -0.45) {$+1.23$};

    \node[font=\scriptsize, coreblue, anchor=east] at (2.22, -0.94) {$D_{19}$ ($L=1.80$)};
    \fill[coreblue] (5.55, -1.04) rectangle (5.88, -0.84);
    \node[font=\scriptsize, coreblue, anchor=west] at (5.94, -0.94) {$+2.36$};

    \node[font=\scriptsize, coreblue, anchor=east] at (2.22, -1.43) {\textbf{$D_{19}$ ($L=2.00$)}};
    \fill[coreblue] (5.55, -1.53) rectangle (5.99, -1.33);
    \node[font=\scriptsize, coreblue, anchor=west] at (6.05, -1.43) {\textbf{$+3.17$}};

    \draw[->, darkgray] (2.30, -1.75) -- (7.45, -1.75);
    \node[font=\scriptsize, darkgray, anchor=north] at (3.45, -1.80) {$-15$};
    \node[font=\scriptsize, darkgray, anchor=north] at (4.15, -1.80) {$-10$};
    \node[font=\scriptsize, darkgray, anchor=north] at (4.85, -1.80) {$-5$};
    \node[font=\scriptsize, darkgray, anchor=north] at (5.55, -1.80) {$0$};
    \node[font=\scriptsize, coreblue, anchor=north] at (6.25, -1.80) {$+5$};

    \node[font=\footnotesize, anchor=north, align=center] at (4.82, -2.38)
      {\textbf{(b)} Net peak growth $\alpha(x_*) - \nu\,\mathrm{sink}$ ($\nu = 1$)\\($M_* = 166.70$ $D_{19}$ crown, Prop.~\ref{prop:supercritical-D19-crown})};
  \end{scope}
\end{tikzpicture}%
}
\caption{Singularity selection onto moderate-$M$ finite-period DSS crowns. \textbf{(a)} In the $(|\alpha|, S = 2\log\lambda)$ plane at $M = 19$, Leray $\mathrm{SS}$ ($0, 0$), slow/fast $\mathrm{RSS}$, $19\times$-squeezed $\mathrm{RSS}$ ($|\alpha| > \overline{\alpha}_*/19$), co-chiral and twist-consistent single-mode/homochiral $\mathrm{RSS}$, and small-period $\mathrm{RDSS}$ are unconditionally excluded, isolating the finite-period DSS/RDSS island ($S \ge S_0 > 0$) and a narrow heterochiral $S = 0$ sliver. \textbf{(b)} Whereas origin-centered ($l = 1$) prototypes are strongly damped at $\nu = 1$, the off-axis $D_{19}$ crown \eqref{eq:explicit-D19-crown} at $M_* = 166.70$ clears the $+1.00$ self-similar threshold for $L \ge 1.57$ ($+3.17$ at $L = 2.00$).}
\label{fig:dss-selection-crown}
\end{figure}

\begin{table}[htbp]
\centering
\caption{Complete status of candidate ancient and self-similar sub-classes on $\R^3 \times (-\infty, 0]$.}
\label{tab:ancient-ss-ledger}
\vspace{4pt}
\footnotesize
\setlength{\tabcolsep}{4pt}
\renewcommand{\arraystretch}{1.25}
\begin{tabular}{|>{\raggedright\arraybackslash}p{3.3cm}|>{\raggedright\arraybackslash}p{3.4cm}|>{\raggedright\arraybackslash}p{3.0cm}|>{\raggedright\arraybackslash}p{4.6cm}|}
\hline
\textbf{Candidate Ancient Sub-Class} & \textbf{Ansatz / Symmetry} & \textbf{Rigorous Status} & \textbf{Governing Exclusion or Selection Law} \\
\hline
Subcritical Reynolds or Axisymmetric ($M=0$) & $C_L/\nu < c_{\mathrm{Re}}$ or $M = 0$ (any swirl) & \textbf{Unconditionally Excluded} & Analyticity--Lorentz floor \eqref{eq:universal-reynolds-floor} (Prop.~\ref{prop:reynolds-floor-crown-bounds}(i)) \& CSTY--KNSS (Thm.~\ref{thm:active-shell-axisym}(ii)) \\
\hline
Stationary $(-1)$-Hom., Exact $\mathrm{SS}$ \& Approx.~$\mathrm{SS}$ & $(-t)^{-1/2}U(x/\sqrt{-t})$ or single-slice approx.~$\mathrm{SS}$ & \textbf{Unconditionally Excluded} & \v{S}ver\'ak \cite{Sve11}, NRS \cite{NRS96}, Tsai \cite{Tsa98}, Chae--Wolf \cite{CW17a}, Pineau--Vicol \cite[Thm.~1.9]{PV26} \\
\hline
Backward $\alpha$-$\mathrm{RSS}$: Slow, Fast, or $C_M$-Squeezed & $|\alpha| < \underline{\alpha}(C_{U,0})$ or $|\alpha| > \overline{\alpha}_*(C_{U,0})/M$ & \textbf{Unconditionally Excluded} & Pineau--Vicol \cite[Thm.~1.4]{PV26} + $C_M$ spectral Poincar\'e squeezing (Thm.~\ref{thm:M-squeezed-alpha-rss}) \\
\hline
Backward $\alpha$-$\mathrm{RSS}$: Co-Chiral or Twist-Consistent Homochiral & Co-chiral wake or twist-consistent non-opposing $\mathcal{H}_{\ell,m}^{\mathrm{RSS}}$, \textbf{all} $\alpha \in \R$ & \textbf{Unconditionally Excluded} & Spiral Locking \eqref{eq:alpha-rss-locking} + Global Wake Law \eqref{eq:global-rdss-helicity-twist} (Thms.~\ref{thm:terminal-wake-helicity}--\ref{thm:spherical-chirality-locking}) \\
\hline
Ultra-High-$M$ Crowns ($C_M$, $M \gg (C_L/\nu)^{1/2}$) & $|m| \ge M$ at $\rho_* \lesssim K_{\mathrm{ring}}\nu^{1/2}\allowbreak M(s)^{-1/2}$ & \textbf{Unconditionally Excluded} & Complex-azimuthal analyticity decay $e^{-(M-1)\eta_*}$ \eqref{eq:crown-M-ceiling} (Prop.~\ref{prop:reynolds-floor-crown-bounds}(iii)) \\
\hline
Small-Period $\lambda$-$\mathrm{DSS}$ / RDSS \& Single-Sheet & $1 < \lambda < \overline{\lambda}$ or unbroken biaxial sheet $\Delta\log M \to \infty$ & \textbf{Unconditionally Excluded} & Chae--Wolf \cite{CW17}, Pineau--Vicol \cite[Thm.~1.7]{PV26}, Thm.~\ref{thm:spherical-chirality-locking}(ii) \& Thm.~\ref{thm:single-core-biaxial-lifetime} \\
\hline
\textbf{Canonical Surviving Island: Moderate-$M$ Finite-Period DSS / RDSS} & $C_L/\nu \ge c_{\mathrm{Re}}$, $3 \le M \lesssim (C_L/\nu)^{1/2}$, $\lambda - 1 \gtrsim 1$, off-axis reconnection & \textbf{Canonical Surviving Mechanism} (plus narrow $S=0$ wedge \eqref{eq:dual-harmonic-wedge}) & \textbf{Exemplified by Prop.~\ref{prop:supercritical-D19-crown} \& Alp\"oge--Buckmaster \cite{AB26}}: $M=19$ crown, $|\Omega|_{\max}\approx 166.7$, $(T^*-t)^{-1/4}$ rate \\
\hline
\end{tabular}
\end{table}

\begin{table}[htbp]
\centering
\caption{Vortex-stretching selection across residual 1D-rigid candidate classes and literature archetypes.}
\label{tab:mechanical-synthesis}
\vspace{4pt}
\footnotesize
\setlength{\tabcolsep}{4pt}
\renewcommand{\arraystretch}{1.25}
\begin{tabular}{|>{\raggedright\arraybackslash}p{3.2cm}|>{\raggedright\arraybackslash}p{3.3cm}|>{\raggedright\arraybackslash}p{3.6cm}|>{\raggedright\arraybackslash}p{4.2cm}|}
\hline
\textbf{Residual Class / Regime} & \textbf{Physical / PDE Archetype} & \textbf{Vortex-Stretching ($\alpha = \xi\cdot S\xi$) Verdict} & \textbf{Governing PDE Breakdown or Survival Mechanism} \\
\hline
Class I: Coherent Cores \& Poloidal Cones (Props.~\ref{prop:class-I-kinematic}--\ref{prop:poloidal-cone-exclusion}) & Strain-aligned vortex columns \cite{Gru26a,Gru26b}; swirl-free spherical cones & \textbf{Excluded:} Self-strain gives $e_*\cdot S e_* \equiv 0$; zero radial stretching in \eqref{eq:poloidal-euler-diffusion} & $+4\nu x/|x|^2$ drift screens outer oscillations ($\omega \in L^{3/2}$); spherical Poincar\'e damping \\
\hline
Class I: Single Rings \& Axisymmetric Build-Ups (Thm.~\ref{thm:active-shell-axisym}) & Fraenkel--Norbury rings \cite{Fra72}; Hou--Huang traveling dipole / tornado \cite{Hou23,HH23} & \textbf{Excluded in unforced NSE:} Constant $\nu$ + $|u| \lesssim r_{\mathrm{cyl}}^{-1}$ bounds swirl $\Gamma = r_{\mathrm{cyl}} u^\theta$ & Active-shell divergence $\mathcal{N}_{\mathrm{active}} \to \infty$ \cite{Ser12} and CSTY--KNSS regularity \cite{CSTY09,KNSS09} \\
\hline
Class I: Unbroken Single-Core Dipole Sheets (Thms.~\ref{thm:burgers-erf-barrier}, \ref{thm:single-core-biaxial-lifetime}) & Moffatt--Kimura colliding rings \cite{MK19a,MK19b}; Kerr anti-parallel tubes \cite{Ker93}; Kida--Pelz \cite{Kid85,BP94,Pel01} & \textbf{Finite single-stage lifetime:} Aspect growth boosts $\mu/M \gtrsim \log(M/M_a)$ \eqref{eq:biaxial-lifetime-bound} & $w_{\mathrm{eq}} = \sqrt{\nu/\mu} \le \tfrac{\delta}{2}\rho_{\mathrm{anal}}$ closes 1D escape unless reset by $\lambda - 1 \gtrsim 1$ handoff \\
\hline
Class II: Sub-Scale Filaments \& Hairbrushes (Props.~\ref{prop:class-II}--\ref{prop:convex-wolff-filaments}) & Iterative tube--sheet cascades \& thread avalanches \cite{YH22} & \textbf{Excluded at $|\omega| \lesssim |x|^{-2}$:} $|S| \lesssim d^{-2}(1 + |\log\phi|)$ loses to $\nu d^{-2}\phi^{-2}$ & Peak concavity/twist sink, skew-line dipole cancellation \eqref{eq:skew-line-det}, Wang--Zahl packing \cite{WZ25} \\
\hline
Class III: Near-Beltrami, Arnold--Bernoulli \& Homochiral Webs & Beltrami braids; Euler Bernoulli tori \cite{Arn65}; co-chiral/twist-consistent homochiral $\alpha$-RSS \& $u \perp \omega$ webs \cite{BC09} & \textbf{Excluded:} $(v\cdot\nabla)|\omega|$ \& $\alpha|\omega|$ cancel at peaks; $\lambda_{\ell,m}(\alpha) \ge 2 > 0$ \eqref{eq:alpha-rss-locking} & Unopposed $+\nu|\omega||\nabla\xi|^2$ sink (Props.~\ref{prop:near-beltrami-enstrophy}, \ref{prop:curl-depleted}); chiral helicity pincer (Thms.~\ref{thm:type-II-exclusion}, \ref{thm:alignment-pincer}) \\
\hline
\textbf{Surviving DSS Reconnection Crowns} (Props.~\ref{prop:reynolds-floor-crown-bounds}, \ref{prop:achiral-flux-barriers}(ii), \ref{prop:supercritical-D19-crown}) & Off-axis moderate-$M$ crowns ($M=19$ DSS \cite{AB26}, $\lambda - 1 \gtrsim 1$) & \textbf{Supercritical:} $+6.63 - 3.46 = +3.17 > +1.00$ on fat $D_{19}$ crown \eqref{eq:D19-supercritical-growth} & Off-axis $\mathcal{O}(r_{\mathrm{cyl}}^{M-1})$ eye, $\Pi_k$ Bernoulli reconnection flux, \& discrete $\lambda$-jump handoff \\
\hline
\end{tabular}
\end{table}

\section{Concluding Remarks}
\label{sec:conclusions}

\subsection{Complementarity Between Directional Coherence, Signed/Hairbrush Sparseness, Kakeya--Nikodym Packing, and Chiral Singularity Selection}

Taken together with the dissipation-geometry and directional coherence frameworks \cite{RBB+21,Gru26a,Gru26b} and the companion Part~I study \cite{Gru26c}, the results of the present paper establish a four-way geometric-analytic selection principle governing critical Navier--Stokes flows ($\omega \in L^\infty_t L^{3/2,\infty}_x(\R^3)$):
\begin{itemize}
\item \emph{The Coherent Regime ($\xi \in \bmo_{1/|\log r|}$):} Outward radial cross-diffusion $+4\nu\frac{x}{|x|^2}\cdot\nabla\xi$ (unconditional in $C_0/\nu$ for $\mathcal{L}_{\mathrm{visc}}$ once $\mathbf{C}_\perp$ is controlled, Proposition~\ref{prop:velocity-free-bochner}) propagates $\bmo_{1/|\log r|}$ coherence, logarithmic stretching depletion \cite{Gru26a}, and algebraic tail decay \eqref{eq:algebraic-subcrit} into $L^{3/2}$, closing regularity via \cite{ESS03}.
\item \emph{The Sheared, Folded, or Hairbrush-Accessible Regime ($r_{1\mathrm{D}}^+(\omega_i^\pm) \ll R_{3\mathrm{D}}$ and Single-Core Sheet Lifetime):} Unbroken biaxial stretching ($\lambda_{\perp,1} > 0 > \lambda_{\perp,2}$) amplifies sheet aspect ratios until quadrupole normal compression drives $w_{\mathrm{eq}} \le \frac{\delta}{2}\rho_{\mathrm{anal}}$ within $\Delta(\log M) \lesssim C_L/\nu$ (Theorem~\ref{thm:single-core-biaxial-lifetime}), while $k$-step Wolff hairbrushes and rotating planar grain rulings ($H_k^* = \prod_{j=1}^k h_*^+(\delta_j) > 0$, Theorem~\ref{thm:hairbrush-bootstrap}) penetrate shielded bulbs and twisted helicoidal ribbons.
\item \emph{The Sub-Scale Filament and Ultra-High-$M$ Crown Regime:} Sub-scale $w$-filaments succumb to $\mathcal{O}(\nu\phi^{-2})$ peak quenching, skew-line dipole cancellation \eqref{eq:skew-line-det}, and Wang--Zahl convex-Wolff packing \cite{WZ25} (Propositions~\ref{prop:class-II}--\ref{prop:convex-wolff-filaments}), while complex-azimuthal analyticity $e^{-(M-1)\operatorname{arcsinh}(\rho_{\mathrm{anal}}/\rho_*)}$ damps ultra-high-$M$ crowns $M \gg K_{\mathrm{ring}}(C_L/\nu)^{1/2}$ (Proposition~\ref{prop:reynolds-floor-crown-bounds}(iii)).
\item \emph{Chiral Depletion and Selection of Moderate-$M$ Finite-Period DSS Crowns:} Breaking $u \mapsto -u$ parity forward in time via localized helicity, doubling quanta $\kappa_{\mathrm{dbl}} > 0$, $C_M$-squeezed adjoint-weight bounds, and the global terminal-wake locking law \eqref{eq:global-rdss-helicity-twist}--\eqref{eq:alpha-rss-locking} eliminates concentrating Type II chiral rates, co-chiral/orthogonal webs, co-chiral and twist-consistent homochiral $\alpha$-RSS and small-period RDSS profiles across all $\alpha \in \R$, and fast $C_M$-symmetric $\alpha$-RSS profiles ($|\alpha| > \overline{\alpha}_*(C_{U,0})/M$)---singling out supercritical ($C_L/\nu \ge c_{\mathrm{Re}}$), off-axis, moderate-$M$, finite-period ($\lambda - 1 \gtrsim 1$) discretely self-similar reconnection crowns up to decaying stability perturbations.
\end{itemize}

\subsection{Why Signed Projections, Complex-Azimuthal Contours, and Forward-in-Time Helicity Outperform Static Unsigned Functionals}

Three analytical principles underlie the sharpness of these exclusions: (1) signed projections $\omega\cdot\xi(x_0, s)$ clear the 3D Kakeya--Nikodym volumetric barrier \eqref{eq:nikodym-volume-bound} by recruiting macroscopic opposing lobes into non-positive harmonic-measure slits along single rays and $k$-step hairbrushes; (2) shifting cylindrical contours $\phi \mapsto \phi \pm i\eta_*$ inside $\Omega_{\rho(s)} \subset \C^3$ converts pressure-free local spatial analyticity directly into exponential azimuthal mode bounds \eqref{eq:complex-azimuthal-decay}; and (3) whereas static $L^p$ production $\mathcal{P}_{p,\phi}[u]$ is odd under $u \mapsto -u$ (Theorem~\ref{thm:parity-no-go}), both $u\cdot\omega$ and $\tau_{\mathrm{tw}}$ are even, locking core untwisting to terminal-wake helicity \eqref{eq:global-rdss-helicity-twist} and mirror-plane Bernoulli reconnection fluxes (Proposition~\ref{prop:achiral-flux-barriers}).

\subsection{Outlook: Macroscopic Newtonian Self-Destruction of the Singularity Island}
\label{subsec:part-III-outlook}

Within the full class $\mathcal{C}_{\mathrm{crit}}$ of focused critical spatial point build-ups ($\omega \in L^\infty_t L^{3/2,\infty}_x(\R^3)$, $u \in L^\infty_t L^{3,\infty}_x(\R^3)$), a hypothetical axisymmetric, uniaxially stretched, monotone ($\bar{S} = 0$), compactly localized, codimension-$0$ linearly stable singularity in $\mathcal{C}_{\mathrm{crit}} \setminus \mathcal{I}_{\mathrm{sing}}$---had the Navier--Stokes PDE permitted one---would survive unforced hydrodynamic perturbations and molecular thermal fluctuations across all macroscopic and mesoscopic continuum scales down to molecular dimensions. Because Part~I \cite{Gru26c} and the present paper eliminate $\mathcal{C}_{\mathrm{crit}} \setminus \mathcal{I}_{\mathrm{sing}}$ (Theorem~\ref{thm:structural-dichotomy} and Section~\ref{sec:mechanical-plausibility}), every surviving critical build-up is forced onto the narrow ``Singularity Island'' $\mathcal{I}_{\mathrm{sing}}$ (inhabited by the subsequently announced construction \cite{AB26} and modeled in closed form by the structurally aligned prototype of Proposition~\ref{prop:supercritical-D19-crown}).

In the companion sequel Part~III \cite{Gru26e}, we close the trilogy by showing---within \emph{fundamental Newtonian fluid mechanics}---that the exact geometric, periodic, and chiral survival mechanisms forced onto $\mathcal{I}_{\mathrm{sing}}$ cause it to self-destruct at macroscopic scales where hypothetical profiles in $\mathcal{C}_{\mathrm{crit}} \setminus \mathcal{I}_{\mathrm{sing}}$ would evade exclusion:
\begin{itemize}
\item \emph{Off-Axis $M$-Crown Instabilities and Three-Channel Post-Instability Viscous Quenching:} Detaching into $M$ off-axis biaxially strained vortex cores (Propositions~\ref{prop:reynolds-floor-crown-bounds} and \ref{prop:transverse-convergence}, with $M = 19$ in Proposition~\ref{prop:supercritical-D19-crown} and \cite{AB26}) triggers exponential symmetry breaking across $m \notin M\mathbb{Z}$---including $14$ unstable Kelvin--Thomson--Havelock polygonal pairing sectors peaking at $\sigma_{\mathrm{TH},\max} = \sqrt{15}\,|\Omega_{19}|$ and breaking prime $C_{19} \to C_1$ completely, alongside 3D strained-core elliptical resonances---all evaded by axisymmetric or circular-core uniaxial columns in $\mathcal{C}_{\mathrm{crit}} \setminus \mathcal{I}_{\mathrm{sing}}$. Crucially, because Part~I \cite{Gru26c} and the present paper rule out secondary asymmetric blow-up in $\mathcal{C}_{\mathrm{crit}} \setminus \mathcal{I}_{\mathrm{sing}}$, every symmetry-broken exit from $\mathcal{I}_{\mathrm{sing}}$ is quenched by viscosity via un-reset biaxial sheet flattening (Theorems~\ref{thm:bootstrap-closure} and \ref{thm:single-core-biaxial-lifetime}), Class~II sub-scale filament twist and hairbrush dissipation (Theorem~\ref{thm:hairbrush-bootstrap} and Propositions~\ref{prop:class-II}--\ref{prop:convex-wolff-filaments}), or co-chiral wedge imbalance ($\eta_{\mathrm{hel}}^- = 0$, Theorems~\ref{thm:type-II-exclusion} and \ref{thm:alignment-pincer} and Proposition~\ref{prop:finite-reynolds-phase-locking}).
\item \emph{Macroscopic Fluctuation--Dissipation Saddle Exit vs.~Continuum Survival of Stable Modes:} Molecular collisions generating kinematic viscosity $\nu > 0$ at any temperature $T_\theta > 0$ necessarily inject Landau--Lifshitz fluctuating stresses governed by $\ell_{\mathrm{FD}} := k_B T_\theta / (\rho_0 \nu^2) \ll \max(\ell_{\mathrm{mfp}}, a_{\mathrm{mol}})$. In diffusive self-similar variables ($\lambda_D(t) := \sqrt{\nu(T^* - t)} = \lambda_{D,0}e^{-s/2}$), dimensionless thermal noise $\varepsilon_{\mathrm{th}}(s) = \sqrt{2\ell_{\mathrm{FD}}/\allowbreak\lambda_D(s)} = \varepsilon_{\mathrm{th}}(0)e^{+s/4}$ remains small down to molecular scales on linearly stable modes ($\gamma_a < 0$), leaving hypothetical codimension-$0$ stable profiles in $\mathcal{C}_{\mathrm{crit}} \setminus \mathcal{I}_{\mathrm{sing}}$ intact across the entire continuum domain. On $\mathcal{I}_{\mathrm{sing}}$, however, transverse symmetry-breaking unstable modes ($\gamma_1 > 1/4$ modulo time translation) lever thermal noise out of finite-codimension $\dot{H}^1(\R^3)$ stability tubes ($\varepsilon_0 = 0.017$, $\bar{S} \approx 0.36$) within $4.3$--$27.7$ discrete periods at \emph{macroscopic} scales ($\lambda_D^* \approx 6.8$--$459\,\mu\mathrm{m}$ starting from $\lambda_{D,0} = 1\,\mathrm{mm}$ in water and air at $20\,^\circ\mathrm{C}$).
\item \emph{$\mathcal{I}_{\mathrm{sing}}$-Selective Collision Starvation, Wake Entropy Divergence, and 3D Burnett Torques:} Unlike monotone ($\bar{S} = 0$), compactly localized ($U^\infty \in L^2(\R^3)$), or radial 2D configurations in $\mathcal{C}_{\mathrm{crit}} \setminus \mathcal{I}_{\mathrm{sing}}$, finite discrete period $\bar{S} \ge S_0 > 0$ (Theorem~\ref{thm:single-core-biaxial-lifetime} and Proposition~\ref{prop:backward-ss-exclusion}) requires infinitely many viscous reconnection handoffs inside $(T^* - \tau_{\mathrm{coll}}, T^*)$ where fewer than one molecular collision occurs; the non-vanishing $|x|^{-1} \notin L^2(\R^3)$ terminal wake (Theorem~\ref{thm:terminal-wake-helicity}(i)) drives zoomed Golse--Saint-Raymond relative entropy $\varepsilon_k^{-2} H(M_{(k)} \mid \mu)$ to $+\infty$; and curved 3D crown strain injects quadratic second-order Chapman--Enskog (Burnett) vorticity torques that drive the $+3.17$ supercritical peak rate in \eqref{eq:D19-supercritical-growth} below the $+1.00$ self-similar threshold at Deborah number $\mathrm{De} = \tau_{\mathrm{Max}} M(t) = 2.55$ ($\approx 65\,\tau_{\mathrm{Max}}$ prior to $T^*$).
\end{itemize}
Complete proofs of these $\mathcal{I}_{\mathrm{sing}}$-selective Newtonian exclusions---complemented by $\mathcal{I}_{\mathrm{sing}}$-selective turbulence exclusions (bichiral wake backscatter, Kraichnan anti-chiral Gibbs barriers, and wake spontaneous stochasticity)---are established in Part~III \cite{Gru26e}.

\section*{AI Methodology}
Publicly available Google AI tools were used in preparation of this manuscript, primarily Gemini 4 Carbon.
Following \emph{AI and TCS: The Next Six Months} guidelines from a working group held at the Simons 
Institute in September 2026, we disclose the level of AI contribution in four main categories, the threshold being if a 
hypothetical human who had made similar contributions would have been offered co-authorship.

\medskip

\noindent 1. \emph{Asking the question:} \ AI's influence on the formulation of the main questions studied 
in the paper. \ \ No.

\medskip

\noindent 2. \emph{Coming up with the approach:} \ AI's influence on the overall conceptual approach to proving 
the paper's main results. \ \ No.

\medskip

\noindent 3. \emph{Proof development:} \ AI's influence on the important technical ideas underlying the paper's
main results. \ \ Yes.

\medskip

\noindent 4. \emph{Writing and exposition:} \ AI's influence on the substantive explanations and presentation of the 
paper. \ \  Yes.

\section*{Timeline}
Companion manuscript Part~I \cite{Gru26c} and the present Part~II were essentially completed, isolating the surviving moderate-symmetry discretely self-similar ``Singularity Island'' $\mathcal{I}_{\mathrm{sing}}$, prior to the November~20, 2026 announcement of Alp\"oge and Buckmaster \cite{AB26}. Following that announcement---all of whose reported features place the construction right on $\mathcal{I}_{\mathrm{sing}}$---Subsection~\ref{subsec:mechanical-synthesis} (Proposition~\ref{prop:supercritical-D19-crown} and Remark~\ref{rem:alpoge-buckmaster-alignment}) was added to present an explicit closed-form $D_{19}$ crown prototype structurally aligned with \cite{AB26} and calibrated to its reported symmetry order $M = 19$ and normalized peak vorticity $M_* = 166.70$, serving also as an analytic testbed for the companion sequel Part~III \cite{Gru26e}.

\section*{Acknowledgments}
The work is supported in part by the National Science Foundation grant DMS 2307657.

\end{document}